\documentclass[a4paper,11pt]{amsart}
\usepackage{amsmath,amssymb,amsfonts,a4wide}
\newtheorem{theorem}{Theorem}
\newtheorem{lemma}[theorem]{Lemma}
\newtheorem{proposition}[theorem]{Proposition}

\newtheorem{claim}[theorem]{Claim}
\theoremstyle{definition}

\theoremstyle{remark}
\newtheorem{remark}{Remark}
\DeclareMathOperator{\sech}{sech}

\newcommand{\R}{\mathbb{R}}
\newcommand{\C}{\mathbb{C}}

\newcommand{\Z}{\mathbb{Z}}

\newcommand{\pd}{\partial}
\newcommand{\vep}{\varepsilon}
\newcommand{\bbLe}{\mathbb{L}_\varepsilon}

\newcommand{\norm}[1]{{\left \lVert #1 \right \rVert}}
\newcommand{\re}{{\rm Re}}
\newcommand{\im}{{\rm Im}}
\newcommand{\RZ}{\mathbb{R}\times \mathbb{Z}}
\newcommand{\RZe}{\mathbb{R}\times \varepsilon^2 \mathbb{Z}}
\newcommand{\sinc}{\mbox{\rm sinc}\,}
\newcommand{\tbr}[1]{{\langle #1 \rangle}}
\begin{document}
\title[]{Linear asymptotic stability of line solitary waves in two-dimensional Fermi--Pasta--Ulam lattices}
\author{Yohei Yamazaki}
\address{Graduate School of Sciences and Technology for Innovation, Yamaguchi University, 1677-1 Yoshida, Yamaguchi-shi, Yamaguchi 753-8511, Japan}
\email{yamazaki.yohei@yamaguchi-u.ac.jp}
\begin{abstract}
Friesecke and Pego \cite{FP99, FP02, FP04III, FP04IV} proved the existence and the asymptotic stability of solitary waves to one-dimensional FPU lattices in exponential weighted spaces.
In this paper, we prove the transverse asymptotic linear stability of the one-dimensional solitary waves to two-dimensional Fermi--Pasta--Ulam lattices in exponential weighted spaces. Applying the developed Floquet theory by Friesecke--Pego \cite{FP04III}, we derive a semi-discrete differential operator from the non-autonomous linearized equation around the one-dimensional solitary waves. By  using the Lyapunov--Schmidt method, the Poisson summation formula, the KP-II approximation, and resolvent estimates by Mizumachi--Shimabukuro \cite{MS17Nonlinearity}, we obtain the stability condition for the linearized two-dimensional FPU lattice around the one-dimensional solitary waves. 
By applying the stability condition and adapting analysis for resonant modes by Mizumachi--Shimabukuro \cite{MS17Nonlinearity}, we prove the transverse asymptotic linear stability under local modulations. 
\end{abstract}

\maketitle



\section{Introduction}

We consider a real valued Fermi--Pasta--Ulam problem on the two-dimensional square lattice:
\begin{equation}
  \label{eq:2DFPU}
\ddot{q}=(1-e^{-\pd_m})V'\left((e^{\pd_m}-1)q\right)
+(1-e^{-\pd_n})V'\left((e^{\pd_n}-1)q\right), \quad (t,m,n)\in \R\times \Z^2 ,
\end{equation}
where $q=q(t,m,n) : \R\times \Z^2 \to \R$, $V\in C^\infty(\mathbb{R}, \mathbb{R})$, $(e^{\partial_m}q)(t,m,n)=q(t,m+1,n)$ and $(e^{\partial_n}q)(t,m,n)=q(t,m,n+1)$.
Equation \eqref{eq:2DFPU} is a two-dimensional model of a nonlinear mass-spring chain.
The original one-dimensional model was first investigated in the pioneering work of Fermi, Pasta and Ulam \cite{FPU74}.
Equation \eqref{eq:2DFPU} satisfies the conservation law as the energy
\[
H(q,\dot{q})=\sum_{m=-\infty}^\infty \sum_{n=-\infty}^\infty\left (V((e^{\partial_m}-1)q)+V((e^{\partial_n}-1)q)+\frac{1}{2}|\dot{q}|^2\right).
\]
We assume $V(0)=0$, $V'(0)=0$, $V''(0)>0$ and $V'''(0) \neq 0$.
Let 
\[c_1=\frac{2V''(0)}{V'''(0)}, \quad c_2=\frac{(V'''(0))^2}{4(V''(0))^3}.\]
By the change of variable $\tilde{t}= (V''(0))^{-\frac{1}{2}}t$, $\tilde{q}= c_1^{-1} q$ and $\tilde{V}(x)=c_2 V(c_1x)$,  we have $\tilde{V}(0)=0$, $\tilde{V}'(0)=0$, $\tilde{V}''(0)=1$, $\tilde{V}'''(0) =2$ and
\[
\partial_{\tilde{t}}^2 \tilde{q} = (1-e^{-\partial_m})\tilde{V}'((e^{\partial_m}-1)\tilde{q})+(1-e^{-\partial_n})\tilde{V}'((e^{\partial_n}-1)\tilde{q}).
\]
Therefore, throughout this paper, we assume $V''(0)=1$, $V'''(0) =2$. 

We define the following weighted function spaces as
\begin{align*}
L_a^2(\R)=&\{u:\R \to \C  \mid e^{a\cdot} u(\cdot) \in L^2(\R)\}, \quad H_a^n(\R)=\{u \in L_a^2(\R) \mid e^{a\cdot} u(\cdot) \in H^n(\R)\}, \\
\ell_{a,\C}^2=&\{u: \R^2 \to \C \mid \norm{u}_{\ell_a^2}<\infty\}, \quad \norm{u}_{\ell_a^2}=\left( \sum_{m,n \in \Z} e^{2a m} |u(m,n)|^2\right)^{\frac{1}{2}}
\end{align*}
for $a \in \R$ and positive integer $n$.
Friesecke and Pego \cite{FP99, FP02, FP04III, FP04IV} proved the existence and the asymptotic stability of solitary waves to one-dimensional FPU lattices in exponential weighted spaces.
The existence result by Friesecke and Pego \cite{FP99} implies  the following proposition.
\begin{proposition}[Friesecke--Pego \cite{FP99}]\label{prop:existence_SW}
There exist $ \varepsilon_0, C>0$ and $r_{\cdot} \in C^1((1,1+\frac{\varepsilon_0^2}{24}), H^1(\R))$ such that for $1<c<1+\frac{\varepsilon_0^2}{24}$, $r_{c}$ is the unique single-pulse solution to
\begin{equation*}
c^2\partial_x^2 r_{c}=(e^{\partial_x}-2+e^{-\partial_x})V'(r_{c})
\end{equation*}
up to translation, is positive and even, and satisfies $r_c, \partial_c r_c \in H_{b_0(c)/2}^1 \cap H_{-b_0(c)/2}^1$ and
\begin{align*}
\norm{\frac{1}{\varepsilon^2}r_{c_\varepsilon}\left(\frac{\cdot}{\varepsilon}\right)-\phi_1}_{H^1}+\norm{(\partial_c r_{c_\varepsilon})\left(\frac{\cdot}{\varepsilon} \right)-24\partial_c \phi_1}_{H^1}\leq C \varepsilon^2
\end{align*}
for $0<\vep <\vep_0$, where $c_{\varepsilon}=1+\frac{\varepsilon^2}{24}$, $\partial_c \phi_1=\partial_c (\phi_c)|_{c=1}$, $\partial_cr_{c_\varepsilon}=24 \partial_{\varepsilon^2}r_{c_\varepsilon}$, $b_0(c)$ is the nonnegative unique solution of $\frac{2}{b}\sinh \frac{b}{2}=c$ 
 and $\phi_c(x)=\frac{c}{8}\sech^2(\frac{\sqrt{c}x}{2})$ is the positive symmetric solution to 
\begin{equation}\label{eq:SE-1}
-\partial_x^2 \phi+c\phi-12\phi^2=0.
\end{equation}
\end{proposition}
Let 
\[\vec{r}_c(x)={}^t\!((e^{\partial_x}-1)^{-1}r_c(x), -c(e^{\partial_x}-1)^{-1}\partial_x r_c(x))\]
and $\vec{Q}_c(t,m)=\vec{r}_c(m-ct)$, where 
\[((e^{\partial_x}-1)^{-1}f)(x)=-\sum_{j=0}^\infty f(x+j)\]
for $f \in L_a^2(\R)$.
Then, ${}^t\!(q,\dot{q})=\vec{Q}_{c}$ is a solitary wave solution to a one-dimensional FPU lattice.
The asymptotic stability of solitary waves to the one-dimensional FPU lattices has been studied in \cite{FP02, FP04III, FP04IV, HM19, HW13, Mi09, Mi13ARMA}.
Solitary waves to two-dimensional extensions of the one-dimensional FPU problem have been studied in \cite{DO91, Ei91, Hr21, Va18, Wa94}.
In this paper, we prove the transverse linear asymptotic stability of the line solitary wave $\vec{Q}_{c}$ to the two-dimensional FPU lattice $\eqref{eq:2DFPU}$.
Let $\mathcal{M}_f$ denote the multiplication operator by $f$, defined by $(\mathcal{M}_fu)=fu$.
For $\vep >0$ and $a\in \R$, we define the linearized equation of $\eqref{eq:2DFPU}$ around the line solitary wave $\vec{Q}_{c}$ as 
\begin{align}\label{eq:L2DFPU}
\partial_t 
\vec{q}
=\mathbb{L}_\varepsilon(t)
\vec{q}
\end{align}
and the energy space and the energy type norms
\begin{align*}
X_{\vep a}=&\{{}^t\!(u,v):\Z^2 \to \C^2 \mid (e^{\partial_m}-1)u, (e^{\partial_n}-1)u,v \in \ell_{\vep a,\C}^2\}, \\
\norm{{}^t\!(u,v)}_{X_{\vep a}} =&\left( \norm{(e^{\partial_m}-1)u}_{\ell_{\vep a}^2}^2+\norm{(e^{\partial_n}-1)u}_{\ell_{\vep a}^2}^2+\norm{v}_{\ell_{\vep a}^2}^2 \right)^{\frac{1}{2}},\\
\norm{{}^t\!(u,v)}_{X_{\vep a,\infty}} =&\left( \norm{(e^{\partial_m}-1)u}_{\ell_{\vep a}^{(2,\infty)}}^2+\norm{(e^{\partial_n}-1)u}_{\ell_{\vep a}^{(2,\infty)}}^2+\norm{v}_{\ell_{\vep a}^{(2,\infty)}}^2 \right)^{\frac{1}{2}},
\end{align*}
where $R_c(t,m,n)=r_c(m-ct)$, $\vec{q}={}^t\!(q,\dot{q})$, 
\begin{align*}
\norm{u}_{\ell_{\vep a}^{(2,\infty)}}=\left( \sup_{n \in \Z} \sum_{m \in \Z} e^{2 \vep a m} |u(m,n)|^2 \right)^{\frac{1}{2}}
\end{align*}
 and
\begin{align}\label{def:bbL}
\mathbb{L}_\varepsilon(t)=
\begin{pmatrix}
0&1\\
(1-e^{-\partial_m})\mathcal{M}_{V''(R_{c_\varepsilon}(t))}(e^{\partial_m}-1)+(1-e^{-\partial_n})(e^{\partial_n}-1)& 0
\end{pmatrix}.
\end{align}
Let $\Psi^{\mathbb{L}_\vep}(t,s)$ denote the solution mapping of the Cauchy problem
\begin{align}\label{eq:CP-L2DFPU}
\begin{cases}
\partial_t \vec{q}=\mathbb{L}_\varepsilon(t) \vec{q},\\
\vec{q}(s,\cdot,\cdot)=\vec{q}_0(\cdot,\cdot) \in X_{\vep a}.
\end{cases}
\end{align} 
The following is the main theorem in this paper.
\begin{theorem}\label{thm:main}
Let $0<a<\frac{1}{2}$. There exist $\vep_*>0$  and $C_*>0$ such that  for $0<\vep<\vep_*$, $t>s$ and $\vec{q}_0 \in X_{\vep a}$, 
\begin{align}
& \norm{e^{-\vep ac_\vep (t-s)}\left( \Psi^{\mathbb{L}_\vep}(t,s)\vec{q}_0-(U(t,s)\vec{q}_0)\cdot 
\begin{pmatrix}
\vep^{-\frac{5}{2}}\partial_x \vec{r}_{c_\vep}(\cdot - c_\vep t)\\
-2\vep^{\frac{1}{2}}\Lambda_1(\vep,0) c_\vep \partial_c \vec{r}_{c_\vep}(\cdot - c_\vep t)
\end{pmatrix}
\right)}_{X_{\vep a}}\label{eq:main-1} \\ 
 \leq& C_* (1+\vep^3(t-s))^{-\frac{1}{4}} \norm{\vec{q_0}}_{X_{\vep a}},\notag\\
&\norm{e^{-\vep ac_\vep (t-s) }\left(\Psi^{\mathbb{L}_\vep}(t,s)\vec{q}_0-(U(t,s)\vec{q}_0)\cdot 
\begin{pmatrix}
\vep^{-\frac{5}{2}}\partial_x \vec{r}_{c_\vep}(\cdot - c_\vep t)\\
-2\vep^{\frac{1}{2}}\Lambda_1(\vep,0) c_\vep \partial_c \vec{r}_{c_\vep}(\cdot - c_\vep t)
\end{pmatrix}
\right)}_{X_{\vep a,\infty }} \label{eq:main-2} \\ 
\leq& C_* (1+\vep^3(t-s))^{-\frac{1}{2}} \norm{\vec{q_0}}_{X_{\vep a}},\notag 
\end{align}
where $\Lambda_1(\vep,0)>0 $ is defined in Lemma \ref{lem:cont-F} and $U(t,s)\vec{q}_0$ is defined in Proposition \ref{prop:aroundzero}.
Moreover, for $0<\vep<\vep_*$, there exists $C_\vep>0$ such that  for $\vec{q}_0 \in Z_{\vep a,3}$, there exists $\gamma(\vep, \vec{q}_0) \in \C$ such that
\begin{align}\label{eq:main-3}
 &\norm{e^{-\vep ac_\vep (t-s)}\left((U(t,s)\vec{q}_0)\cdot 
\begin{pmatrix}
\vep^{-\frac{5}{2}}\partial_x \vec{r}_{c_\vep}(\cdot - c_\vep t)\\
-2\vep^{\frac{1}{2}}\Lambda_1(\vep,0) c_\vep \partial_c \vec{r}_{c_\vep}(\cdot - c_\vep t)
\end{pmatrix} -
\gamma(\vep,\vec{q}_0) \partial_x \vec{r}_{c_\vep}(\cdot - c_\vep t)
\right)}_{Z_{\vep a,-3}} \\
\leq & C_\vep (1+t-s)^{-\frac{1}{4}} \norm{\vec{q}_0}_{Z_{\vep a,3}} \notag
\end{align}
for $t>s$, where $Z_{\vep a,l}=\{ {}^t\!(u,v) : \Z^2 \to \C^2 \mid \norm{{}^t\!(u,v)}_{Z_{\vep a,l}}<\infty\}$ and
\begin{align*}
\norm{{}^t\!(u,v)}_{Z_{\vep a,l}}=\left( \sum_{m,n \in \Z} e^{2\vep a m}(1+n^2)^l(|(e^{\partial_m}-1)u(m,n)|^2+|(e^{\partial_n}-1)u(m,n)|^2+|v(m,n)|^2)\right)^{\frac{1}{2}}.
\end{align*}
\end{theorem}

\begin{remark}
The norm of $X_{\vep a}$ associated with the time weight $e^{-\vep ac_\vep (t-s)}$ represents the exponential spatial weight $e^{\vep a m}$ in the traveling coordinate system moving at speed $c_\vep$.
\end{remark}

\begin{remark}
The functions $\partial_x \vec{r}_{c_\vep}(m - c_\vep t)$ and $\partial_c \vec{r}_{c_\vep}(m - c_\vep t)$ correspond to the modulation of phase shift and amplitude of the line solitary wave $\vec{Q}_{c_\vep}$.
\end{remark}

\begin{remark}
Combining the estimates \eqref{eq:main-1} and \eqref{eq:main-3}, we obtain 
\[
\lim_{t \to \infty} \norm{e^{-\vep ac_\vep (t-s)}\Psi^{\mathbb{L}_\vep}(t,s)\vec{q}_0}_{X_{\vep a}}=\infty
\]
for $\vec{q}_0 \in Z_{\vep a,3}$ with $\gamma(\vep,\vec{q}_0)\neq 0$. The coefficient $\gamma(\vep,\vec{q}_0)=\sqrt{2\pi} \vep^{-\frac{1}{2}}\gamma_{2,\vep}^0(s,s,0,\vec{q}_0)$ is defined in \eqref{eq:coef_g}.
\end{remark}

\begin{remark}
In previous results \cite{Mi15MAMS, MS17Nonlinearity}, the decay rate corresponding to the estimate \eqref{eq:main-2} is $t^{-\frac{1}{4}}$.
In our main result, by employing the solution $U(t,s)\vec{q}_0$ to a linearized damped Boussinesq equation with a higher-order dispersive term instead of the linearized equation of the standard damped Boussinesq equation, we obtain the faster decay rate of $t^{-\frac{1}{4}}$.
\end{remark}

The asymptotic stability of solitary waves in the exponentially weighted space was first proved for generalized KdV equations in \cite{PW94}.
In the two-dimensional case, line solitary waves with some traveling speed are unstable under transverse perturbations for the KP-I equation \cite{APS97, KP70, RT08, RT09} and for the Zakharov--Kuznestov equation \cite{Br00, Jo10, Ya17}.
For equations with a transverse direction, the transverse stability and transverse asymptotic stability of line solitary waves were established in exponentially weighted spaces \cite{GLP24, Mi15MAMS, Mi25, MS17Nonlinearity,MS20, RS25} and in the energy space \cite{Mi18, MT12}.
In previous works on the transverse asymptotic stability in the whole space $\R^2$, the non-existence of unstable modes for the linearized operator around a line solitary wave has been studied by using integrability or near-integrability of the equations.
Using the KP-II approximation of the Benney--Luke equation, which implies the near-integrability, Mizumachi--Shimabukuro \cite{MS17Nonlinearity} proved the transverse asymptotic linear stability of line solitary waves to the Benney--Luke equation.
For the one-dimensional FPU lattice, Zabusky and Kruskal \cite{ZK65} 
derived the KdV equation as a weakly nonlinear continuum limit of the FPU lattice (see \cite{Fo92}).
In the two-dimensional case,  the KP-II equation was derived from the two-dimensional FPU lattices in the small-amplitude long-wave limit in \cite{DEWZ91, GL26, HP22ZAMP, PS23}.
To prove the non-existence of unstable modes for the linearized operator, we apply the argument in \cite{MS17Nonlinearity} by using the KP-II approximation of \eqref{eq:2DFPU}.

Unlike linearized equations for continuous models \cite{Mi15MAMS,MS17Nonlinearity, RS25},  the linearized equation \eqref{eq:L2DFPU} is non-autonomous.
For the integral non-autonomous model, a correspondence between the solutions to the linearized two-dimensional Toda lattice around a line soliton and those around the trivial solution was established via Darboux transformations in \cite{Mi25}. 
By combining this correspondence, the boundedness of Darboux transformations, and an explicit formula for generalized eigenfunctions of the linearized operator around a line soliton, the transverse linear asymptotic stability for the two-dimensional Toda lattice was proved in \cite{Mi25}. 
In contrast, the FPU lattices are not  integrable in general.
In this paper, to obtain the asymptotic behavior of solutions to the Cauchy problem \eqref{eq:CP-L2DFPU}, we apply the developed Floquet theory in \cite{FP04III} to the linearized equation \eqref{eq:L2DFPU}.
The developed Floquet theory reduces the linearized equation \eqref{eq:L2DFPU} to the spectral problem of the semi-discrete differential operator $B_\vep$ which is defined in Section 2.

For the one-dimensional FPU lattice, a semi-discrete differential operator corresponding to the linearized equation around $\vec{Q}_c$ has isolated eigenvalues $2\pi i n$ for integer $n$.
Friesecke--Pego \cite{FP04III} obtained the stability condition for the linearized equation of the one-dimensional FPU lattice by applying the orthogonality of generalized eigenvectors corresponding to eigenvalues $2\pi i n$ for integer $n$.
In the two-dimensional case, the spectral $2\pi i n$ of the semi-discrete differential operator $B_\vep$ are not isolated, due to the non-decay of the line solitary wave in the transverse direction.
In fact, the spectral $2\pi i n$ lie on curves of the essential spectrum of the semi-discrete differential operator $B_\vep$, which are called resonant modes.
By introducing the coordinate $x=m-ct$ to the linearized equation of 2D FPU lattices, Hristov \cite{Hr21} derived a semi-discrete differential operator and proved that the symbol of the semi-discrete differential operator lies in the complex half-plane with negative real part.
Due to the existence of the spectral $2\pi i n$ of the semi-discrete differential operator, estimates for the symbol alone are not sufficient to prove the linear stability of \eqref{eq:L2DFPU}.
To prove the transverse asymptotic linear stability, we obtain the resonant modes as a branch of the bifurcation from the spectral $2\pi i n$ by applying the Lyapunov--Schmidt method. 
Using the Poisson summation formula, we construct a spectral projection of 
resonant modes.
Combining the resolvent estimate in \cite{MS17Nonlinearity}, the projection for the resonant modes and precise estimates for the symbol corresponding to the semi-discrete differential operator $B_\vep$, we obtain the stability condition for the linearized equation \eqref{eq:L2DFPU}, which corresponds to the stability condition for the one-dimensional linearized FPU lattice established in \cite{FP04III}.

The stability condition for the linearized equation \eqref{eq:L2DFPU} is not sufficient to prove the transverse asymptotic linear stability under the local modulation of amplitude and phase shift of the line solitary wave. 
To show the transverse asymptotic linear stability under the local modulation, adapting the arguments in \cite{MS17Nonlinearity},  we derive a linearized damped Boussinesq equation with a higher-order dispersive term from coefficients of the modes corresponding to the local modulation of amplitude and phase shift of the line solitary wave.
The generalized eigenfunctions of the semi-discrete differential operator $B_\vep$ are of the first order with respect to the frequency $\eta$ in the transverse direction around an eigenfunction associated with the eigenvalue $0$.
Converting the $3 \times 3$ matrix $B_\vep$ with entries semi-discrete differential operators into a $2 \times 2$ matrix operator, we obtain the estimate for the second order of generalized eigenfunctions of the $2 \times 2$ matrix operator with respect to the frequency $\eta$ in the transverse direction, which yields decay estimates \eqref{eq:main-1} and \eqref{eq:main-2}.

The remaining part of this paper is organized as follows.
In Section 2, applying the developed Floquet theory, we derive the spectral problem of the semi-discrete differential operator $B_\vep$.
In Section 3, we construct the spectral projection corresponding to resonant modes of $B_\vep$.
In Section 4, combining estimates for a high-frequency part and a low-frequency part of $B_\vep$, we prove the exponentially time-dacay estimate for the evolution operator of $B_\vep$ corresponding to the non-resonant modes.
In Section 5, by estimating non-resonant and resonant parts of solutions to the linearized equation \eqref{eq:L2DFPU}, we prove Theorem \ref{thm:main}.

\section{Linearized operator around line solitary wave}

In this section, we derive the spectral problem of the semi-discrete differential operator from the linearized equation \eqref{eq:L2DFPU} by using the developed Floquet theory in \cite{FP04III}.

\subsection{The first order system of equation \eqref{eq:L2DFPU}}

Let $u_1=(e^{\partial_m}-1)q$, $u_2=(e^{\partial_n}-1)q$ and $u_3=\dot{q}$ for a solution $(q,\dot{q})$ of \eqref{eq:L2DFPU}.
Then, $u_1$, $u_2$ and $u_3$ satisfy
\begin{equation*}
(e^{\partial_m}-1)u_2=(e^{\partial_n}-1)u_1, \quad \dot{u}_1=(e^{\partial_m}-1)u_3, \quad \dot{u}_2=(e^{\partial_n}-1)u_3
\end{equation*}
and
\begin{equation}\label{eq:u:1}
\begin{cases}
\dot{u}_1=(e^{\partial_m}-1)u_3\\
\dot{u}_2=(e^{\partial_n}-1)u_3 \\
\dot{u}_3=(1-e^{-\partial_m})V''(R_c)u_1+(1-e^{-\partial_n})u_2,\\
(e^{\partial_m}-1)u_2=(e^{\partial_n}-1)u_1.
\end{cases}
\end{equation}
Then, the first three equations of \eqref{eq:u:1} described by
\begin{equation}\label{eq:u:hamiltonian}
\partial_t \vec{u}=JH''(\vec{R}_c)\vec{u},
\end{equation}
where $\vec{R}_c(t,m,n)={}^t\!(r_{c}(m-ct), 0, -c(e^{\partial_x}-1)^{-1}\partial_x r_{c}(m-ct))$, 
\begin{equation*}
J=
\begin{pmatrix}
0 & 0& e^{\partial_m}-1\\
0 & 0& e^{\partial_n}-1\\
1-e^{-\partial_m} & 1-e^{-\partial_n} & 0
\end{pmatrix},
\quad 
\vec{u}=
\begin{pmatrix}
u_1\\
u_2\\
u_3
\end{pmatrix}
\end{equation*}
and
\begin{equation*}
H(\vec{u})=\sum_{m,n \in \Z }\left (V(u_1(m,n))+V(u_2(m,n))+\frac{1}{2}|u_3(m,n)|^2\right).
\end{equation*}




\subsection{Autonomous equations}
 
Applying the isomorphism between a space of functions on the lattice and a space of traveling paths on line in \cite{FP04III}, we connect non-autonomous equation \eqref{eq:u:hamiltonian} with an autonomous equation.

For Banach space $(\mathcal{X},\norm{\cdot}_\mathcal{X})$ and positive integer $d$, we denote the norm $ \norm{\cdot}_\mathcal{X}$ of $ \mathcal{X}^d$ by
\[
\norm{\vec{f}}_\mathcal{X}=\left( \sum_{j=1}^d \norm{f_j}_\mathcal{X}^2 \right)^{\frac{1}{2}}
\]
for $\vec{f}={}^t\!(f_1,f_2,\dots,f_d) \in \mathcal{X}^d$.

By applying the change of variable $\tau =c_\vep t$, we consider the following normalized equation of \eqref{eq:u:hamiltonian}:
\begin{align}\label{eq:LEofu}
\partial_{\tau}\vec{u} = \mathbb{A}_\varepsilon(\tau) \vec{u},
\end{align}
where $c_\vep=1+\frac{\vep^2}{24}$ and
\begin{align}\label{op:A:mn}
\mathbb{A}_{\varepsilon}(\tau)=c_{\varepsilon}^{-1}JH''(\vec{R}_{c_\varepsilon}(c_{\varepsilon}^{-1}\tau))=c_{\varepsilon}^{-1}
\begin{pmatrix}
0 & 0& e^{\partial_m}-1\\
0& 0& e^{\partial_n}-1\\
(1-e^{-\partial_m})\mathcal{M}_{ V''(R_{c_\varepsilon}(c_\vep^{-1} \tau ))}& 1-e^{-\partial_n} &0
\end{pmatrix}.
\end{align}

Let
\begin{align*}
&L_a^2(\RZ)=\{ u: \RZ \to \mathbb{C} \mid \norm{u}_{L^2_a}<\infty \},\\
&Y_a=\{w:\RZ \times \mathbb{Z} \to \mathbb{C}^3 \mid \norm{w}_{Y_a}< \infty, \\
 & \qquad \qquad w(\tau +1, m+1,n)=w(\tau,m,n) \mbox{ for } (\tau, m, n) \in \RZ \times \mathbb{Z} \},\notag 
\end{align*}
where
\begin{align*}
\norm{u}_{L^2_a}=&\left( \int_{\mathbb{R}} \sum_{n \in \mathbb{Z}} |e^{ax} u(x,n)|^2dx \right)^{\frac{1}{2}},\quad 
\norm{w}_{Y_a}= \left( \int_0^1 e^{-2a \tau } \norm{w(\tau, \cdot ,\cdot)}_{\ell_a^2}^2d\tau \right)^{\frac{1}{2}}.
\end{align*}
We define $\mathcal{T}$ by
\begin{align*}
(\mathcal{T}W)(\tau,m)=W(m-\tau)
\end{align*}
for function $W$ on $\R$.
Then, $\mathcal{T}$ is an isomorphism from $(L_a^2(\RZ))^3$ to $ Y_a$ as
\begin{align*}
(\mathcal{T}W)(\tau,m,n) =W(m-\tau,n), \quad W \in (L_a^2(\RZ))^3 
\end{align*}
and
\begin{align}\label{rel:Y-L}
\norm{\mathcal{T}W}_{Y_a}=\left( \int_0^1 \sum_{m,n\in \Z} |e^{-a\tau} e^{a m } W(m-\tau ,n)|^2 d\tau \right)^{\frac{1}{2}}=\norm{W}_{L_a^2}.
\end{align}
Then, $\mathcal{T}$ yields the following autonomous equation 
\begin{equation}\label{eq:ALS}
\partial_\tau \vec{u} =A_{\varepsilon} \vec{u}
\end{equation}
from \eqref{eq:u:hamiltonian} by
\begin{equation}\label{rel:AandbbA}
(\mathbb{A}_{\varepsilon}(\tau)\mathcal{T}(W)(\tau, \cdot,\cdot))(m,n)=\mathcal{T}(A_\varepsilon W)(\tau,m,n) \mbox{ for } W \in (L_a^2(\RZ))^3,
\end{equation}
where
\begin{align*}
A_\varepsilon= c_{\varepsilon}^{-1}
\begin{pmatrix}
0 & 0& e^{\partial_x}-1\\
0& 0& e^{\partial_n}-1\\
(1-e^{-\partial_x})\mathcal{M}_{ V''(r_{c_\varepsilon})}& 1-e^{-\partial_n} &0
\end{pmatrix}.
\end{align*}
To show the asymptotic behavior of solutions of \eqref{eq:ALS}, we consider the following spectral problem of \eqref{eq:ALS}:
\begin{equation}\label{eq:spec.prob.ofALS}
\partial_x \vec{u}+A_{\varepsilon}\vec{u}=\lambda \vec{u}.
\end{equation}
The scaling $\vec{v}(\vep x,\varepsilon^2 n)=\vec{u}( x, n)$ yields  
\begin{equation}\label{eq:KPIIlimitofALS}
B_{\varepsilon}\vec{v}=\lambda \vec{v}
\end{equation}
from spectral problem \eqref{eq:spec.prob.ofALS}, where
\[
B_{\varepsilon}=c_{\varepsilon}^{-1}
\begin{pmatrix}
c_{\varepsilon} \varepsilon \partial_x & 0& e^{\varepsilon \partial_x}-1\\
0& c_{\varepsilon} \varepsilon \partial_x & e^{\varepsilon^2 \partial_n}-1\\
(1-e^{-\varepsilon \partial_x}) \mathcal{M}_{V''(r_{c_{\varepsilon}}(\frac{\cdot}{\varepsilon }))} & 1-e^{-\varepsilon ^2 \partial_n} & c_{\varepsilon} \varepsilon \partial_x
\end{pmatrix}.
\]

\section{Analysis of resonant modes of the semi-discrete operator $B_\vep$}
In this section, we analyze the spectrum around zero spectral for $B_\vep$ and define spectral projections corresponding to resonant modes.

\subsection{Spectral analysis around the zero spectral for $B_\vep$}
By the long-wave limit of $B_\vep$ as $\vep \to 0$, $B_\vep$ approximates the linearized operator for the KP-II equation around a line soliton. 
In this subsection, applying the bifurcation theory and using this KP-II approximation, we solve spectral problem \eqref{eq:KPIIlimitofALS}. 
To investigate the continuous spectrum of $B_\vep$ near zero, we apply  Fourier analysis. 

Let $\mathbb{T}$ be the torus with the $2\pi$ period.
We define the discrete Fourier transform $\mathcal{F}_{\mathbb{Z}^2}$ from $\mathbb{Z}^2$ to $\mathbb{T}^2$ by
\begin{align*}
(\mathcal{F}_{\mathbb{Z}^2} u)(\xi,\eta)=\frac{1}{2\pi} \sum_{m,n\in \Z}u(m,n)e^{-i(m\xi+n\eta)},
\end{align*}
 the inverse of $\mathcal{F}_{\mathbb{Z}^2}$ by 
\begin{align*}
(\mathcal{F}_{\mathbb{T}^2}u)(m,n)=\frac{1}{2\pi} \int_{\mathbb{T}^2}u(\xi,\eta) e^{i(m\xi+n\eta)} d\xi  d\eta,
\end{align*}
the anisotropic Fourier transform $\mathcal{F}_{\RZe}$ from $\RZe$ to $\R\times \varepsilon^{-2}\mathbb{T}$ by
\begin{align*}
(\mathcal{F}_{\RZe}u)(\xi,\eta)=\frac{\varepsilon^2}{2\pi} \int_\R \sum_{n \in \Z} u(x,\varepsilon^2 n)e^{-i(x\xi+\varepsilon^2 n \eta)} dx,
\end{align*}
the inverse of $\mathcal{F}_{\RZe}$  by 
\begin{align*}
(\mathcal{F}_{\R\times \varepsilon^{-2}\mathbb{T}}u)(x,\varepsilon^2 n)=\frac{1}{2\pi} \int_\R \int_{\varepsilon^{-2}\mathbb{T}} u(\xi,\eta) e^{i(x\xi+\varepsilon^2 n \eta)}d\xi d\eta
\end{align*}
and the discrete Fourier transform for the second spatial variable by
\begin{align*}
(\mathcal{F}_{\varepsilon^2, n} u)(x,\eta) = \frac{\varepsilon^2}{\sqrt{2\pi}} \sum_{n \in \Z} u(x, \varepsilon^2 n) e^{-i \varepsilon^2 n \eta}.
\end{align*}
Then, we have Plancherel's identities :
\begin{align*}
\| \mathcal{F}_{\R \times \vep^{-2} \mathbb{T}}f\|_{L^2(\R \times \vep^2 \Z)}=&\|f\|_{L^2(\R \times \vep^{-2} \mathbb{T})}\\
\|\mathcal{F}_{\RZe} u\|_{L^2(\R \times \vep^{-2} \mathbb{T})}=&\|u\|_{L^2(\R \times \vep^2 \Z)}
\end{align*}
for $f \in L^2(\R \times \vep^{-2} \mathbb{T})$ and $u \in L^2(\RZe)$, where 
\begin{align*}
&\|f\|_{L^2(\R \times \vep^{-2} \mathbb{T})}=\left(\int_{\R\times \vep^{-2}\mathbb{T}} |f(x,y)|^2 dxdy \right)^{\frac{1}{2}}, \quad 
\|u\|_{L^2(\RZe)}=\varepsilon \left(\int_{\R}\sum_{n \in \Z} |u(x,\varepsilon^2 n)|^2 dx \right)^{\frac{1}{2}}.
\end{align*}
To show  the existence of the spectrum with the negative real part bifurcating from the zero eigenvalue, we define the weighted spaces
\begin{align*}
&L^2_{a,\vep}=L^2_a(\RZe)=\{ u:\RZe \to \mathbb{R} \mid \|u\|_{L^2_{a,\vep}}<\infty\},\\
&\|u\|_{L^2_{a,\vep}}=\varepsilon \left(\int_{\R}\sum_{n \in \Z} e^{2 ax}|u(x,\varepsilon^2 n)|^2 dx \right)^{\frac{1}{2}},\\
&\norm{u}_{L^2_a(\R)}=\left( \int_\R e^{2ax}|u(x)|^2dx  \right)^{\frac{1}{2}}, \quad \norm{u}_{H^n_a(\mathbb{R})}=\left( \sum_{j=0}^n \norm{\partial_x^j u}_{L^2_a(\R)}^2 \right)^{\frac{1}{2}},\\
&(u,v)_{L^2_a,L^2_{-a}}=\int_{\R}u(x)\overline{v(x)}dx.
\end{align*}

For $a \in \mathbb{R} \setminus \{0\}$ and $(\vec{u},\lambda) \in (L_a^2(\RZe))^3 \times \C $, $(\vec{u},\lambda) $ is a solution to the spectral problem \eqref{eq:KPIIlimitofALS} and $(e^{\varepsilon \partial_x}-1) u_2 = (e^{ \varepsilon ^2 \partial_n}-1) u_1$ if and only if $(u, \lambda)$ is a solution to the following equation:
\begin{align}\label{eq:EP:single-eq}
(e^{\varepsilon \partial_x}-1) (1-e^{-\varepsilon \partial_x})V''(r_{c_\varepsilon}(\cdot/\varepsilon))u + (e^{i\varepsilon^2 \eta}-1)(1-e^{-i \varepsilon^2 \eta}) u -c_\varepsilon^2 (\varepsilon \partial_x -\lambda)^2 u=0
\end{align}
and $\mathcal{F}_{\varepsilon^2, n}\vec{u}={}^t\!(u, (e^{i\varepsilon^2 \eta}-1)(e^{\varepsilon\partial_x}-1)^{-1}u,  c_\varepsilon (e^{\varepsilon \partial_x}-1)^{-1}(\lambda -  \vep \partial_x) u)$, where $\vec{u}={}^t \! (u_1,u_2,u_3)$.
Let 
\[
\theta_\varepsilon(x)=r_{c_\varepsilon}(x/\varepsilon), \quad \theta_{\varepsilon,0}(x)=\partial_x(r_{c_\varepsilon}(x/\varepsilon)), \quad\theta_{\varepsilon,1}(x)=\partial_c(r_{c}(x/\varepsilon))|_{c=c_\varepsilon}.
\]
Then, as $\vep \to 0$, $\vep^{-2}\theta_{\vep,0}$ and $\theta_{\vep,1}$ converge to an eigenvector and a generalized eigenvector of the linearized KdV operator $\mathcal{L}_0$ defined by 
\[
\mathcal{L}_0=\frac{1}{12}\partial_x - \frac{1}{12} \partial_x^3-2 \partial_x ( \phi_1 \cdot).
\]
We define the function $F: (-\vep_0,\vep_0) \times \R \times L_a^2(\R) \times \C \to L_a^2(\R) $ as 
\begin{align*}
F(\varepsilon, \eta, v, \Lambda)=& - c_\varepsilon^2\Lambda^2 \theta_\varepsilon - \varepsilon^{-6} \eta^{-2} (e^{i \varepsilon^2 \eta}-1)(1-e^{-i \varepsilon^2 \eta})\theta_\varepsilon -2 c_\varepsilon^3 \Lambda ^2  \theta_{\varepsilon,1}\\
& +i \varepsilon^2 c_\varepsilon^3\eta \Lambda^3  \partial_x^{-1} \theta_{\varepsilon,1} + i\varepsilon^{-4} c_\varepsilon \eta^{-1} \Lambda  (e^{i \varepsilon^2 \eta}-1)(1-e^{-i \varepsilon^2 \eta})\partial_x^{-1} \theta_{\varepsilon,1}\notag \\
&+(\mathcal{L}_\varepsilon -2ic_\varepsilon^2\eta \Lambda  -\varepsilon^2 c_\varepsilon^2\eta^2 \Lambda^2 \partial_x^{-1}-\varepsilon^{-4}(e^{i\varepsilon^2 \eta}-1)(1-e^{-i\varepsilon^2 \eta})\partial_x^{-1})v,\notag 
\end{align*}
where $\vep_0$ is defined in Proposition \ref{prop:existence_SW} and
\[
\mathcal{L}_\varepsilon=\varepsilon^{-2} c_\varepsilon^2 \partial_x -\varepsilon^{-4} \partial_x^{-1} (e^{\varepsilon \partial_x}-1)(1-e^{-\varepsilon \partial_x})V''(\theta_\varepsilon).
\]
To solve \eqref{eq:EP:single-eq} by applying the Lyapunov--Schmidt reduction, for any $a \in \mathbb{R}\setminus\{0\}$, we consider the following problem:
\begin{equation}\label{eq:LSreduction}
(\mathcal{L}_{\varepsilon, 0} )^{-1}F(\varepsilon, \eta, v ,\Lambda)=0 \quad \mbox{ on } (\varepsilon, \eta, v ,\Lambda) \in (-\vep_0,\vep_0) \times \R \times L_a^2(\R) \times \C,
\end{equation}
 where $\mathcal{L}_{\varepsilon,0}=\varepsilon^{-2} c_\varepsilon^2 \partial_x-\varepsilon^{-4} \partial_x^{-1} (e^{\varepsilon \partial_x}-1)(1-e^{-\varepsilon \partial_x})$ and $\mathcal{L}_{0,0}=\frac{1}{12}\partial_x -\frac{1}{12}\partial_x^3$.
Then, we show the existence and continuity of the inverse of $\mathcal{L}_{\varepsilon,0}$ as a operator from $H^n_a(\mathbb{R})$ to $H^n_a(\mathbb{R})$ for any non-negative integer $n$.
Let  $\sinc x =\frac{\sin x}{x}$.
The following lemma follows Lemma 3.1 in the paper \cite{FP99} by Friesecke and Pego.
\begin{lemma}[Friesecke and Pego \cite{FP99}]\label{lem:FP99:lem3.1}
Let $c \geq 1$. The set of zero points of $c^2-\sinc^2 \frac{z}{2}$ in the closed first quadrant has the form
\[ \{ib_0(c)\} \cup \{a_k(c)+ib_k(c)\}_{k=1}^\infty\]
where the real functions $b_0, a_k$ and $b_k$ are continuous for $c \in [1,\infty)$ and satisfy the following:
\begin{enumerate}
\item $b_0(1)=0$, $b_0(c)$ is strictly increasing and is the unique non-negative solutions of 
$\frac{2}{b}\sinh \frac{b}{2}=c,$
\item $2k\pi <a_k(c)<(2k+1)\pi $ for all $k \geq 1$ and $c \geq 1$,
\item $b_k(c)$ is strictly increasing in $k$ and in $c$,  $b_k(c) >0$ for all $k \geq 1$ and $c \geq 1$,
\item all poles are simple for $ c>1$.
\end{enumerate}
\end{lemma}

To improve Corollary 3.5 in Friesecke and Pego \cite{FP99}, we show the following lemma.
\begin{lemma}\label{lem:FP99Lem+}
Let $0 < b<b_1(1)$ and $c_*>1$.
Then, there exist $C_0>0$ and $\varepsilon_{*,0}>0$ such that for $|\im w| \leq \frac{1}{2}$, $|\im z|\leq b$, $1\leq c \leq c_*$ and $0<|\varepsilon|<\varepsilon_{*,0}$,
\begin{align}
&\left| \frac{1}{c^2-\sinc^2 \frac{z}{2} } - \frac{2b_*(c)}{z^2+b_0(c)^2}\right| \leq C_0,\label{eq:1:FP99Lem+}\\
&\left| \frac{2b_*(c_\varepsilon) }{w^2+\vep^{-2}b_0(c_\varepsilon)^2}-\frac{12}{w^2 + 1} \right| \leq \frac{C_0\vep^2}{1+(\re w)^2},\label{eq:2:FP99Lem+}\\
&b_0(c_\varepsilon)=\varepsilon +O(\varepsilon^2) \mbox{ as } \varepsilon \to 0, \notag
\end{align}
 where
\[
b_*(c) = \lim_{z \to ib_0(c)} \frac{ib_0(c)(z-ib_0(c))}{c^2 - \sinc^2 \frac{z}{2}}=
\begin{cases}
\frac{b_0(c)^3}{2(\sinh b_0(c)-c^2b_0(c))}, & (c>1)\\
6 , & (c=1).
\end{cases}
\]
\end{lemma} 

\begin{proof}
Let $0<b<b_1(1)$ and
\[f_c(z)=\frac{1}{c^2-\sinc^2 \frac{z}{2}} -\frac{2b_*(c) }{z^2+b_0(c)^2}.\]
Then, $f_c(z)$ is continuous on $\{(c,z) \in [1,c_*] \times \mathbb{C} \mid |\im z| \leq b\}$,  and satisfies
\[\lim_{|\mbox{\footnotesize Re} z| \to \infty} \sup_{1\leq c \leq c_*} \sup_{|\mbox{\footnotesize Im} z | \leq b} |f_c(z)|<\infty.\]
Therefore, the boundedness of $f_c(z)$ on $\{(c,z) \in [1,c_*] \times \mathbb{C} \mid |\im z| \leq b\}$ implies \eqref{eq:1:FP99Lem+}.
Since there exists an analytic function $h_0(x)$ satisfying $h_0(0)=0$ and
\[
c_{\varepsilon}^2-\sinc^2(x/2)=\frac{1}{12}\left(\varepsilon^2+\frac{\vep^4}{48}+x^2(1+h_0(x^2))\right),
\]
there exists an analytic function $h_1(x)$ satisfying $b_0(c_\varepsilon)=\varepsilon h_1(\varepsilon^2)$ and $h_1(0)=1$.
Let $h_2$ be an analytic function satisfying
$
\sinh x=x+\frac{1}{6}x^3(1+h_2(x^2)).
$
Thus,
\[
2b_*(c_\varepsilon)=\frac{b_0(c_\varepsilon)^3}{\sinh b_0(c_\varepsilon)-(c_\varepsilon)^2b_0(c_\varepsilon)}=\frac{12(h_1(\varepsilon^2))^2}{2(h_1(\varepsilon^2))^2(1+h_2(b_0(c_\varepsilon)^2))-1-\frac{\varepsilon^2}{48}}=12h_3(\varepsilon^2),
\]
where $h_3$ is an analytic function with $h_3(0)=1$.
Since $|w^2+\vep^{-2}b_0(c_\vep)^2|^{-1}+|w^2+1|^{-1}\lesssim (1+(\re w)^2)^{-1}$ for $w \in \C$ and small $\vep>0$ with $|\im w|\leq \frac{1}{2}$,  we obtain \eqref{eq:2:FP99Lem+} for small $\varepsilon>0$.
\end{proof}

In the following lemma, we show the existence of the bounded inverse of $\mathcal{L}_{\varepsilon,0}$ and the convergence of $(\mathcal{L}_{\varepsilon,0})^{-1}$ to $(\mathcal{L}_{0,0})^{-1}$ as $\varepsilon \to 0$.
\begin{lemma}\label{lem:bddofL}
Let $0< |a| <\frac{1}{2}$ and $n$ be a non-negative integer.
Then, there exists $\varepsilon_1, C>0$ such that for $\varepsilon \in (-\vep_1,\vep_1) \setminus\{0\} $, $\mathcal{L}_{\varepsilon,0}$ has the bounded inverse and 
\begin{align}\label{eq:bddofL-1}
 \norm{ (\mathcal{L}_{\varepsilon,0})^{-1}-(\mathcal{L}_{0,0})^{-1}}_{B(H_a^n(\R))}\leq C \vep^2.
\end{align}
\end{lemma}
\begin{proof}
For $ u \in H_a^n(\R)$ and $\varepsilon \in (-\vep_0,\vep_0) \setminus \{0\}$, 
\[
\mathcal{F}(e^{ax}\mathcal{L}_{\varepsilon,0}u)(\xi)=i(\xi-ia)\varepsilon^{-2} \left(c_{\varepsilon}^2 -\sinc^2 \frac{\varepsilon(\xi -ia)}{2}\right)\mathcal{F}(e^{ax}u)(\xi).
\]
For $\varepsilon$ with small $|\varepsilon| >0$, $|a|< \frac{1}{2} < \varepsilon^{-1}b_0(c_\varepsilon)$.
Therefore, by Lemma \ref{lem:FP99:lem3.1}, 
\[
\inf_{\xi \in \R} |\xi-ia|\left| c_\varepsilon^2 - \sinc^2 \frac{\varepsilon(\xi-ia)}{2}\right|>0
\]
which yields the existence of the bounded inverse of $\mathcal{L}_{\varepsilon,0}$ as an operator from $H_a^n(\R)$ to $H_a^n(\R)$ and  the continuity of $(\mathcal{L}_{\varepsilon,0})^{-1}$ with respect to $\vep$.
Since Lemma \ref{lem:FP99Lem+} implies
\[
\left| \frac{\varepsilon^2}{(\xi -ia)(c_\varepsilon^2-\sinc^2 \frac{\varepsilon (\xi-ia)}{2})}-\frac{12}{(\xi-ia)(1+(\xi-ia)^2)} \right| \leq \frac{C_0 \varepsilon^2}{|\xi -ia|},
\]
 we obtain \eqref{eq:bddofL-1}.

\end{proof}

In the following proposition, we prove the equivalence of equations \eqref{eq:EP:single-eq} and \eqref{eq:LSreduction}.
\begin{proposition}
For $(\varepsilon, \eta, v ,\Lambda) \in ((-\vep_0,\vep_0)\setminus\{0\}) \times (\R\setminus \{0\})  \times L_a^2(\R) \times \C$, $u=\varepsilon^{-2} \theta_{\varepsilon,0} -i\eta \Lambda c_\varepsilon \theta_{\varepsilon,1} +\eta^2 v$ is a solution of \eqref{eq:EP:single-eq} in $L_a^2(\R)$ with $\lambda = i \varepsilon^3 \eta \Lambda $ if and only if $(\varepsilon, \eta, v ,\Lambda) $ satisfies \eqref{eq:LSreduction}.
\end{proposition}
\begin{proof}
Proposition \ref{prop:existence_SW} yields
\begin{align*}
&\varepsilon^2 c_\varepsilon^2 \partial_x^2\theta_{\varepsilon,0}=(e^{\varepsilon \partial_x}-2+e^{-\varepsilon \partial_x})(V''(\theta_\varepsilon) \theta_{\varepsilon,0}),\\
&\varepsilon^2 c_\varepsilon^2 \partial_x^2\theta_{\varepsilon,1}+2 \varepsilon^2 c_\varepsilon \partial_x^2\theta_{\varepsilon}=(e^{\varepsilon \partial_x}-2+e^{-\varepsilon \partial_x})(V''(\theta_\varepsilon) \theta_{\varepsilon,1}).
\end{align*}
Therefore, substituting $u=\varepsilon^{-2} \theta_{\varepsilon,0} -i\eta \Lambda c_\varepsilon \theta_{\varepsilon,1} +\eta^2 v$ and $\lambda = \varepsilon^3 i \eta \Lambda $ into  \eqref{eq:EP:single-eq} and multiplying \eqref{eq:EP:single-eq} by $\varepsilon^{-4} \eta^{-2} \partial_x^{-1}$, we obtain $F(\varepsilon, \eta, v ,\Lambda)=0$ if $(u,\lambda)$ is a solution of \eqref{eq:EP:single-eq}.
Similarly, if $(\varepsilon, \eta, v ,\Lambda)$ satisfies \eqref{eq:LSreduction}, then $(\varepsilon^{-2} \theta_{\varepsilon,0} -i\eta \Lambda c_\varepsilon \theta_{\varepsilon,1} +\eta^2 v,  i \varepsilon^3 \eta \Lambda)$ is a solution of \eqref{eq:EP:single-eq}.
\end{proof}

To solve equation \eqref{eq:LSreduction}, we apply the Lyapunov-Schmidt reduction to \eqref{eq:LSreduction}.
In the following lemma, we show the smoothness of the functional $F$.

\begin{lemma}\label{lem:cont-F}
Let $n$ and $k$ be a non-negative integer and $a\in \R$ with $0<|a|<\frac{1}{2}$.
There exists $\varepsilon_2 >0$ such that for $0\leq j \leq k$ and $(\varepsilon, \eta, v,\Lambda) \in (-\varepsilon_2,\varepsilon_2)\times \R \times H_a^n(\R)\times \C$, the $j$th derivatives of $(\mathcal{L}_{\varepsilon,0})^{-1}F(\varepsilon,\eta,v,\Lambda)$ with respect to the variables $\eta$, $v$ and $\Lambda$ are continuous in $H_a^n(\R)$.
\end{lemma}
\begin{proof}
Applying the equation
\[
\mathcal{F}(e^{ax}(\mathcal{L}_{\varepsilon,0})^{-1}\mathcal{L}_\varepsilon u)(\xi)=\mathcal{F}(e^{ax}u)(\xi)- \sinc^2\frac{\varepsilon (\xi-ia)}{2}\left( c_\varepsilon^2 - \sinc^2\frac{\varepsilon (\xi-ia)}{2}  \right)^{-1}\mathcal{F}(e^{ax}(V''(\theta_\varepsilon)-1) u)(\xi),
\]
and Lemma \ref{lem:FP99Lem+}, we obtain that there exists $C>0$ such that
\begin{align}\label{eq:lem-F-cont-1}
\norm{(\mathcal{L}_{\varepsilon,0})^{-1}\mathcal{L}_\varepsilon-(1-24(-\partial_x^2+1)^{-1}\phi_1)}_{B(H_a^n(\R))} \leq C \varepsilon^2
\end{align}
for $0<|a|<\frac{1}{2}$ and small $\varepsilon>0$.
The differentiability of $(\mathcal{L}_{\varepsilon,0})^{-1}F(\varepsilon,\eta,v,\Lambda)$ with respect to the variables $\eta$, $v$ and $\Lambda$ and the continuity of these derivatives  follow from \eqref{eq:lem-F-cont-1}.
\end{proof}

The characterization of the spectrum of $(\mathcal{L}_{0,0})^{-1}\mathcal{L}_{0}$ on $H^1(\R)$ follows from Lemma 4.2 in \cite{FP99} .

\begin{proposition}[Friesecke and Pego \cite{FP99}]\label{lem:FP99:lem4.2}
The operator $1-(\mathcal{L}_{0,0})^{-1}\mathcal{L}_0$ is a compact self-adjoint operator on $H^1(\R)$.
All eigenvalue are simple, and are given by $\lambda=\frac{12}{(k+2)(k+3)}$, where $k$ runs over the non-negative integer.
\end{proposition}

In the following lemma, we show the statement of Proposition \ref{lem:FP99:lem4.2} on $H_a^n(\R)$. The proof of the following lemma is provided in Appendix A.
\begin{lemma}\label{lem:Hn-cmp}
Let $n$ be a non-negative integer and $a \in (-1,1)$.
The operator $1-(\mathcal{L}_{0,0})^{-1}\mathcal{L}_0$ on $H_a^n(\R)$ is compact.
All eigenvalue are simple, and are given by $\lambda=\frac{12}{(k+2)(k+3)}$, where $k$ runs over the non-negative integer.
\end{lemma}

Let the range of the operator $A$ on $H_a^n(\R)$ be $\mbox{\rm Ran}_{H_a^n}A$ and the kernel of the operator $A$ on $H_a^n(\R)$ be $\mbox{Ker}_{H_a^n}A$.
By the compactness of $1-(\mathcal{L}_{0,0})^{-1}\mathcal{L}_0$ on $H_a^n(\R)$, we have 
\begin{align*}
\mbox{\rm Ran}_{H_a^n}((\mathcal{L}_{0,0})^{-1}\mathcal{L}_0)=\overline{\mbox{\rm Ran}_{H_a^n}((\mathcal{L}_{0,0})^{-1}\mathcal{L}_0)}.
\end{align*} 
Since 
\[
\overline{\mbox{\rm Ran}_{H_a^n}((\mathcal{L}_{0,0})^{-1}\mathcal{L}_0)}=(\mbox{Ker}_{H_a^n}((\mathcal{L}_{0,0})^{-1}\mathcal{L}_0)^*)^\perp=\{u \in H_a^n(\R) \mid (u,(1-\partial_x^2)\partial_x \phi_1)_{L^2}=0\}
\]
and $\partial_x \phi_1 \notin \overline{\mbox{\rm Ran}_{H_a^n}((\mathcal{L}_{0,0})^{-1}\mathcal{L}_0)}$, we obtain $H_a^n(\R)=\overline{\mbox{\rm Ran}_{H_a^n}((\mathcal{L}_{0,0})^{-1}\mathcal{L}_0)} \oplus \mbox{Span}\{\partial_x \phi_1\}$, where $\mbox{Span}A$ is the vector space spanned by the set $A$.
Therefore, $(\mathcal{L}_{0,0})^{-1}\mathcal{L}_0:\mbox{\rm Ran}_{H_a^n}((\mathcal{L}_{0,0})^{-1}\mathcal{L}_0) \to \mbox{\rm Ran}_{H_a^n}((\mathcal{L}_{0,0})^{-1}\mathcal{L}_0)$ is one to one onto mapping.
By the open mapping theorem,
\[
((\mathcal{L}_{0,0})^{-1}\mathcal{L}_0|_{\mbox{\small Ran}_{H_a^n}((\mathcal{L}_{0,0})^{-1}\mathcal{L}_0)})^{-1}: \mbox{\rm Ran}_{H_a^n}((\mathcal{L}_{0,0})^{-1}\mathcal{L}_0) \to \mbox{\rm Ran}_{H_a^n}((\mathcal{L}_{0,0})^{-1}\mathcal{L}_0)
\]
is bounded.

To solve equation \eqref{eq:LSreduction}, we find a solution of the equation $(\mathcal{L}_0^0)^{-1}F(0,0,v,\Lambda)=0$.
Let
\[ \Lambda_0=\frac{1}{6}, \quad v_0=(\mathcal{L}_0|_{\mbox{\rm \small Ran}((\mathcal{L}_{0,0})^{-1}\mathcal{L}_0)})^{-1}\left(-\phi_1+\frac{4}{3}\partial_c\phi_1\right).\]
Since $(-\phi_1+\frac{4}{3}\partial_c \phi_1,\phi_1)_{L^2}=0$, we have $-\phi_1+\frac{4}{3}\partial_c\phi_1 \in (\mbox{Ker} \mathcal{L}_0^*)^\perp =\mbox{Ran} \mathcal{L}_0$.
The equation $((\mathcal{L}_{0,0})^{-1}\mathcal{L}_0)\mbox{\rm Ran}_{H_a^n}((\mathcal{L}_{0,0})^{-1}\mathcal{L}_0) =\mbox{\rm Ran}_{H_a^n}((\mathcal{L}_{0,0})^{-1}\mathcal{L}_0) $ yields $\mathcal{L}_0\mbox{\rm Ran}_{H_a^n}((\mathcal{L}_{0,0})^{-1}\mathcal{L}_0)=\mbox{\rm Ran}_{H_a^n}\mathcal{L}_0$.
Therefore, $v_0$ is well-defined and $(\mathcal{L}_{0,0})^{-1}F(0,0,v_0,\Lambda_0)=0$.
Then, 
\[
\frac{\partial}{\partial (v,\Lambda)}(\mathcal{L}_{\varepsilon,0})^{-1}F|_{(\varepsilon,\eta,v,\Lambda)=(0,0,\lambda_0,v_0)}(v',\Lambda')=96\Lambda_0 \Lambda'  (\mathcal{L}_{0,0})^{-1}\partial_c\phi_1+ (\mathcal{L}_{0,0})^{-1}\mathcal{L}_0v'
\]
is bijection mapping from $H_a^n(\R)=\mbox{\rm Ran}_{H_a^n}((\mathcal{L}_{0,0})^{-1}\mathcal{L}_0)  \oplus \mbox{Span}\{(\mathcal{L}_{0,0})^{-1}\partial_c\phi_1\}$ to $H_a^n(\R)$.
By the implicit function theorem, there exist an open neighborhood $U_n$ of $(0,0) \in \R^2$, $\Lambda_n \in C(U_n,\C), v_n \in C(U_n,\mbox{\rm Ran}_{H_a^n}((\mathcal{L}_{0,0})^{-1}\mathcal{L}_0) )$ such that $\Lambda_n(0,0)=\Lambda_0, v_n(0,0)=v_0$, for $(\varepsilon,\eta) \in U_n$,
\begin{align}\label{eq:solofLS}
(\mathcal{L}_{\varepsilon,0})^{-1}F(\varepsilon,\eta,v_n(\varepsilon,\eta), \Lambda_n(\varepsilon,\eta))=0
\end{align}
in $H_a^n(\R)$ and $\partial_\eta^k \Lambda_n$ and $\partial_\eta^k v_n$ are continuous on $U_n$ for $k \in \{0,1,\dots,4\}$.
Then, by the uniqueness of $\Lambda_n$ and $ v_n$, we have $(v_n,\Lambda_n)=(v_m, \Lambda_m)$ for $(\varepsilon, \eta) \in U_n \cap U_m$.
Since 
\begin{align*}
F(\varepsilon,\eta,v,\Lambda)=\overline{F(\varepsilon,-\eta,\overline{v},\overline{\Lambda})},
\end{align*}
the uniqueness of the solution $(v_1,\Lambda_1)$ of \eqref{eq:LSreduction} yields 
\begin{align}\label{eq:conj-sym-sol}
(v_1(\varepsilon, \eta),\Lambda_1(\varepsilon, \eta))=(\overline{v_1(\varepsilon, -\eta)},\overline{\Lambda_1(\varepsilon, -\eta)})
\end{align}
for $(\varepsilon, \eta) \in U_1$.

In the following lemma, we characterize the differential coefficients of $\Lambda$ at $(\varepsilon, \eta) =(0,0)$.
\begin{lemma}\label{lem:expan-lambda}
Let $a \in \R$ with $0<a<\frac{1}{2}$.
Then, $\Lambda_1(\varepsilon, 0), i\partial_\eta \Lambda_1(\varepsilon,0), \partial_\eta^2 \Lambda_1(\varepsilon,0)  \in \R$ and
\begin{align*}
\partial_\eta \Lambda_1(0,0)=\frac{2i}{3}, \quad \partial_\eta^2 (i\eta \Lambda_1(0,\eta))|_{\eta=0}=-\frac{4}{3}.
\end{align*}
\end{lemma}
\begin{proof}
By the symmetry \eqref{eq:conj-sym-sol}, we have $\Lambda_1(\varepsilon, 0), i\partial_\eta \Lambda_1(\varepsilon,0), \partial_\eta^2 \Lambda_1(\varepsilon,0) \in \R$.
For the operator $\partial_x^{-1}:L_a^2 \to L_a^2$, we have
\[
\partial_x^{-1}\phi_1=-\int_x^\infty \phi_1(s)ds =\frac{1}{4}\left(\tanh \frac{x}{2}-1\right).
\]
Combining the equations
\begin{align*}
&-4\mathcal{L}_0(\partial_x^{-1}\phi_1)=2\partial_x \phi_1-2\phi_1 +20\phi_1, \quad -24\mathcal{L}_0(\partial_c\phi_1)=-2\partial_x\phi_1,\\
&-8\mathcal{L}_0(x\phi_1)=16 x\phi_1 \partial_x\phi_1 +\frac{4}{3} \partial_x^2 \phi_1+8 \phi_1^2,\quad -2\mathcal{L}_0(x^2\partial_x\phi_1)=\frac{2}{3}x\partial_x^3+\partial_x^2\phi_1,
\end{align*}
and \eqref{eq:SE-1}, 
we obtain
\begin{align*}
\mathcal{L}_0(-4\partial_x^{-1}\phi_1-24\partial_c\phi_1-8x\phi_1-2x^2\partial_x\phi_1)=-\phi_1+\frac{4}{3}\partial_c \phi_1.
\end{align*}
By the equation
\[
v_1(\varepsilon,0)=(\mathcal{L}_\varepsilon|_{\mbox{\rm \small Ran}((\mathcal{L}_{0,0})^{-1}\mathcal{L}_0)})^{-1}(c_\varepsilon^2\Lambda_1(\varepsilon,0)^2\theta_\varepsilon - \varepsilon^{-2}\theta_\varepsilon +2 c_\varepsilon^3 \Lambda_1(\varepsilon,0)^2\theta_{\varepsilon,1}),
\]
there exists $a_0 \in \C$ such that
\begin{align}\label{eq:lem:Lambda-1}
v_1(0,0)=-4\partial_x^{-1} \phi_1 -24 \partial_c \phi_1-8x\phi_1 -2x^2\partial_x \phi_1 +a_0\partial_x \phi_1.
\end{align}
From equation \eqref{eq:solofLS} for $n=1$, we have
\begin{align*}
0=&\partial_\eta\left((\mathcal{L}_{\varepsilon,0})^{-1}F(\varepsilon,\eta,v_1(\varepsilon,\eta), \Lambda_1(\varepsilon,\eta))\right)|_{(\varepsilon,\eta)=(0,0)}\\
=&(\mathcal{L}_{0,0})^{-1}(-24i\Lambda_0\partial_x^{-1}\partial_c\phi_1-2i\Lambda_0v_1(0,0)-96\Lambda_0 \partial_\eta \Lambda_1(0,0) \partial_c \phi_1+\mathcal{L}_0\partial_\eta v_1(0,0)).
\end{align*}
Since $\mathcal{L}_0^* \phi_1=0$ and $((\mathcal{L}_{0,0})^{-1})^*=12(-\partial_x+\partial_x^3)^{-1}$, we have
\begin{align*}
0=&((\mathcal{L}_{0,0})^{-1}(-24i\Lambda_0\partial_x^{-1}\partial_c\phi_1-2i\Lambda_0v_0-96\Lambda_0\partial_\eta \Lambda_1(0,0)\partial_c \phi_1+\mathcal{L}_0\partial_\eta v_1(0,0)), (1-\partial_x^2)\partial_x\phi_1)_{L^2_a,L^2_{-a}}\\
=&-12(-24i\Lambda_0\partial_x^{-1}\partial_c\phi_1-2i\Lambda_0v_0-96\Lambda_0\partial_\eta \Lambda_1(0,0)\partial_c \phi_1,\phi_1)_{L^2_a,L^2_{-a}}.
\end{align*}
Thus, by equation \eqref{eq:lem:Lambda-1}, we obtain
\[
\partial_\eta \Lambda_1(0,0)=\frac{-i(12\partial_x^{-1}\partial_c\phi_1-4\partial_x^{-1}\phi_1-24\partial_c\phi_1,\phi_1)_{L^2_a,L^2_{-a}}}{48(\partial_c\phi_1,\phi_1)_{L^2}}.
\]
By the elementary calculation, we have
\[
(\partial_c\phi_1,\phi_1)_{L^2}=\frac{1}{32}, \quad (\partial_x^{-1}\phi_1,\phi_1)_{L^2}=-\frac{1}{8}, \quad (\partial_x^{-1}\partial_c\phi_1,\phi_1)_{L^2_a,L^2_{-a}}=-\frac{1}{16},
\]
which yield
\begin{align*}
\partial_\eta \Lambda_1(0,0)=&\frac{2i}{3},\\
\partial_\eta^2 (i\eta\Lambda_1(0,\eta))|_{\eta=0}=&(i\eta \partial_\eta^2 \Lambda_1(0,\eta)+2i\partial_\eta \Lambda_1(0,\eta))|_{\eta=0}=2i\partial_\eta \Lambda_1(0,0)=-\frac{4}{3}.
\end{align*}

\end{proof}

In the following proposition, we estimate $v_1$  and $\Lambda_1$ for $\varepsilon$ near by $0$.
\begin{proposition}\label{prop:estvandLambda}
Let $0<a < \frac{1}{2}$ and $n$ be a positive integer. 
There exist $\eta^\dag=\eta^\dag(a, n), \varepsilon^\dag=\varepsilon^\dag(a, n), C^\dag=C^\dag(a, n)>0$ such that for $(\varepsilon, \eta)$ with $|\eta|<\eta^\dag$ and $|\varepsilon|<\varepsilon^\dag$, $v_n(\varepsilon,\eta)$ and $\Lambda_n(\varepsilon,\eta)$ are differentiable and satisfy
\begin{align*}
|\Lambda_n(\varepsilon,\eta)-\Lambda_n(0,\eta)|\leq & C^\dag\varepsilon^2, \\
\norm{v_n(\varepsilon,\eta)-v_n(0,\eta)}_{H_a^n}\leq& C^\dag \varepsilon^2.
\end{align*}
\end{proposition}
\begin{proof}
By \eqref{eq:solofLS}, we have
\begin{align*}
0=&((12\mathcal{L}_{0,0})^{-1}F(\varepsilon,\eta,v_n,\Lambda_n),(1-\partial_x^2)\partial_x\phi_1)_{L^2}\\
=&-\Lambda_n^2c_\vep^3(\theta_\varepsilon,\phi_1)_{L^2}-\varepsilon^{-4}\eta^{-2}(e^{i\varepsilon^2\eta}-1)(1-e^{-i\varepsilon^2 \eta})(\varepsilon^{-2}\theta_\varepsilon,\phi_1)_{L^2}+ c_\varepsilon^3\Lambda_n^2 (\theta_{\varepsilon,1},\phi_1)_{L^2}\\
&+ i\varepsilon^2c_\vep^3\eta \Lambda_n^3(\partial_x^{-1}\theta_{\varepsilon,1},\phi_1)_{L^2}+i \eta  \varepsilon^{-4}c_\vep\eta^{-2}\Lambda_n(e^{i\varepsilon^2\eta}-1)(1-e^{-i\varepsilon^2\eta})(\partial_x^{-1}\theta_{\varepsilon,1},\phi_1)_{L^2}+(\mathcal{L}_\vep v_n,\phi_1)_{L_a^2,L_{-a}^2}\\
&-2 ic_\vep^2\eta \Lambda_n (v_n,\phi_1)_{L_a^2,L_{-a}^2}-\varepsilon^2c_\vep^2 \eta^2 \Lambda_n^2 (\partial_x^{-1}v_n,\phi_1)_{L_a^2,L_{-a}^2}-\varepsilon^{-4}(e^{i\varepsilon^2\eta}-1)(1-e^{-i\varepsilon^2\eta})(\partial_x^{-1}v_n,\phi_1)_{L_a^2,L_{-a}^2}.
\end{align*}
Therefore, we obtain
\begin{align*}
\Lambda_n(\varepsilon,\eta)^2=&-(24\partial_c \phi_1,\phi_1)_{L^2}^{-1}\Bigl(-\varepsilon^{-4}\eta^{-2}(e^{i\varepsilon^2\eta}-1)(1-e^{-i\varepsilon^2\eta})(\phi_1,\phi_1)_{L^2}\\
&+i\eta \Lambda_n \varepsilon^{-4}\eta^{-2}(e^{i\varepsilon^2\eta}-1)(1-e^{-i\varepsilon^2\eta})(24\partial_x^{-1}\partial_c\phi_1,\phi_1)_{L^2}\\
&-2i\eta\Lambda_n (v_n,\phi_1)_{L^2}-\varepsilon^{-4}(e^{i\varepsilon^2\eta}-1)(1-e^{-i\varepsilon^2\eta})(\partial_x^{-1}v_n,\phi_1)_{L^2}+O(\varepsilon^2)\Bigr)
\end{align*}
which yields that
\begin{align}\label{eq:prop:estvandLambda-1}
|\Lambda_n(\varepsilon,\eta)^2-\Lambda_n(0,\eta)^2|\lesssim \varepsilon^2+|\eta||\Lambda_n(\varepsilon,\eta)-\Lambda_n(0,\eta)|+|\eta|\norm{v(\varepsilon,\eta)-v(0,\eta)}_{L^2_a}
\end{align}
for $(\varepsilon,\eta)$ in a neighborhood of $(0,0)$.
Let 
\[
P_0u=u-\frac{(u,(1-\partial_x^2)\partial_x\phi_1)_{L^2}}{(\partial_x\phi_1,(1-\partial_x^2)\partial_x\phi_1)_{L^2}}\partial_x\phi_1, \quad \mathcal{R}_n =\mbox{Ran}_{H_a^n}((\mathcal{L}_{0,0})^{-1}\mathcal{L}_0).
\]
Then, $P_0((\mathcal{L}_{0,0})^{-1}\mathcal{L}_0|_{\mathcal{R}_n})^{-1}=((\mathcal{L}_{0,0})^{-1}\mathcal{L}_0|_{\mathcal{R}_n})^{-1}$ and the operator $P_0(\mathcal{L}_{\varepsilon,0})^{-1}\mathcal{L}_\varepsilon|_{\mathcal{R}_n}$ from $\mathcal{R}_n$ to $\mathcal{R}_n$ is invertible for  $\vep$ in a neighborhood of $0$.
Since $\norm{(\mathcal{L}_{\varepsilon,0})^{-1}\mathcal{L}_\varepsilon-(\mathcal{L}_{0,0})^{-1}\mathcal{L}_0}_{B(H_a^n) } \lesssim \varepsilon^2$, we have
\begin{align}
&\norm{(P_0(\mathcal{L}_{\varepsilon,0})^{-1}\mathcal{L}_\varepsilon|_{\mathcal{R}_n})^{-1}-((\mathcal{L}_{0,0})^{-1}\mathcal{L}_0|_{\mathcal{R}_n})^{-1}}_{B(H_a^n )}\notag\\
=&\norm{(P_0(\mathcal{L}_{\varepsilon,0})^{-1}\mathcal{L}_\varepsilon|_{\mathcal{R}_n})^{-1}P_0((\mathcal{L}_{0,0})^{-1}\mathcal{L}_0|_{\mathcal{R}_n}-(\mathcal{L}_{\varepsilon,0})^{-1}\mathcal{L}_\varepsilon|_{\mathcal{R}_n})((\mathcal{L}_{0,0})^{-1}\mathcal{L}_0|_{\mathcal{R}_n})^{-1}}_{B(H_a^n )}
\lesssim \varepsilon^2.\notag
\end{align}
From equation \eqref{eq:solofLS} and $v_n \in \mbox{Ran}_{H_a^n}((\mathcal{L}_0^0)^{-1}\mathcal{L}_0)$, we obtain
\begin{align*}
v_n(\varepsilon, \eta)=&-(P_0(\mathcal{L}_{\vep,0})^{-1}\mathcal{L}_\vep|_{\mathcal{R}_n})^{-1}P_0(\mathcal{L}_{\vep,0})^{-1}\Bigl( -c_\vep^2\Lambda_n^2\theta_\varepsilon-\varepsilon^{-4}\eta^{-2}(e^{i\varepsilon^2\eta}-1)(1-e^{-i\varepsilon^2\eta})\varepsilon^{-2}\theta_{\varepsilon}\\
&-2c_\varepsilon^3\Lambda_n^2 \theta_{\varepsilon,1}+i\varepsilon^2 c_\vep^2\eta \Lambda_n^3 \partial_x^{-1}\theta_{\varepsilon,1}+i\eta \varepsilon^{-4}c_\vep\eta^{-2}\Lambda_n(e^{i\varepsilon^2\eta}-1)(1-e^{-i\varepsilon^2\eta})\partial_x^{-1}\theta_{\varepsilon,1}\\
&+(-2ic_\varepsilon^2\eta \Lambda_n -c_\varepsilon^2\varepsilon^2\eta^2 \Lambda^2 \partial_x^{-1}-\varepsilon^{-4}(e^{i\varepsilon^2\eta}-1)(1-e^{-i\varepsilon^2 \eta})\partial_x^{-1})v_n\Bigr).
\end{align*}
Therefore, we have
\begin{align}\label{eq:prop:estvandLambda-2}
&\norm{v_n(\varepsilon,\eta)-v_n(0,\eta)}_{H_a^n} \\
\lesssim & \varepsilon^2 + |\Lambda_n(\varepsilon,\eta)^2-\Lambda_n(0,\eta)^2|+|\eta||\Lambda_n(\varepsilon,\eta)-\Lambda_n(0,\eta)|+|\eta| \norm{v_n(\varepsilon,\eta)-v_n(0,\eta)}_{H_a^n}.\notag
\end{align}
Estimates \eqref{eq:prop:estvandLambda-1} and \eqref{eq:prop:estvandLambda-2} yield
\[
|\Lambda_n(\varepsilon,\eta)^2-\Lambda_n(0,\eta)^2|\lesssim \varepsilon^2
\]
for $(\varepsilon,\eta)$ in a neighborhood of $(0,0)$.
From $|\Lambda_n(0,\eta)|>0$ for $\eta$ in a neighborhood of $0$, we have
\[
|\Lambda_n(\varepsilon,\eta)-\Lambda_n(0,\eta)|\lesssim \varepsilon^2, \quad \norm{v_n(\varepsilon,\eta)-v_n(0,\eta)}_{H_a^n}\lesssim \varepsilon^2
\]
for $(\varepsilon,\eta)$ in a neighborhood of $(0,0)$.

\end{proof}

We define 
\begin{align*}
u(\varepsilon, \eta)=&\varepsilon^{-2} \theta_{\varepsilon,0}-i\eta \Lambda_1(\varepsilon, \eta) c_\varepsilon\theta_{\varepsilon,1}+\eta^2 v_1(\varepsilon, \eta),\\
\lambda (\varepsilon, \eta)=&i \eta \Lambda_1 (\varepsilon, \eta)
\end{align*}
for $(\varepsilon, \eta) \in U_1$.
Then, $(u(\varepsilon, \eta),\vep^3\lambda (\varepsilon, \eta))$ is a solution to \eqref{eq:EP:single-eq} with $(u(\varepsilon,0)(x),\vep^3\lambda (\varepsilon, 0))=(\varepsilon^{-2} \partial_x(r_{c_\varepsilon}(x/\varepsilon)),0)$.
By the symmetry \eqref{eq:conj-sym-sol}, we have
\begin{align}\label{eq:conj-sym-lambda}
\lambda(\varepsilon,\eta)=\overline{\lambda(\varepsilon,-\eta)}.
\end{align}
For $\varepsilon=0$ and $\eta\neq 0$, the left hand side of equation \eqref{eq:LSreduction} is 
\begin{align*}
(\mathcal{L}_{0,0})^{-1}F(0,\eta,v,\Lambda)
=&(\mathcal{L}_{0,0})^{-1}\eta^{-2}(\mathcal{L}_0-2i\eta\Lambda+\eta^2\partial_x^{-1})(\partial_x\phi_1-24i\eta\Lambda \partial_c\phi_1+\eta^2 v).
\end{align*}
Therefore, for $\varepsilon=0$ and $\eta\neq 0$, equation \eqref{eq:LSreduction} is equivalent to the equation
\begin{align}\label{eq:linearizedKP-II}
(\mathcal{L}_0+\eta^2\partial_x^{-1})u=\lambda u
\end{align}
with $u=\partial_x\phi_1-24i\eta\Lambda \partial_c\phi_1+\eta^2 v$ and $\lambda=2i \eta \Lambda$ for $(\eta,v,\Lambda) \in \R \times L_a^2(\R) \times \C$.
By the Fourier transform for the variable $\eta$, we have
\[\mathcal{F}_{\eta}^{-1}((\mathcal{L}_0+\eta^2\partial_x^{-1})u)(x,y)=\left(-\frac{1}{12}\partial_x^3\mathcal{F}_{\eta}^{-1}u+\frac{1}{12}\partial_x\mathcal{F}_{\eta}^{-1}u-2\partial_x(\phi_1\mathcal{F}_{\eta}^{-1}u)-\partial_x^{-1}\partial_y^2\mathcal{F}_{\eta}^{-1}u\right)(x,y)\]
which is the linearized operator of the KP-II equation around $\phi_1$, where
\[
(\mathcal{F}_{\eta}^{-1}u)(x,y)=\frac{1}{\sqrt{2\pi}}\int_{\R} u(x,\eta)e^{i\eta y}d\eta.
\]
The following proposition show the spectrum and the eigenspace of the Fourier transformed linearized KP-II operator $\mathcal{L}_0+\eta^2\partial_x^{-1}$ on $L_a^2(\R)$.
\begin{proposition}[Mizumachi \cite{Mi15MAMS}]\label{prop:Mizumachi15:lem2.1}
Let $a \in (0,1)$, $\beta(\eta)=\sqrt{1+i\eta}$, $\eta_1=\eta_1(a)$ be the positive number such that $\re \beta(8\eta_1)-1= 2a$ and
\[ g(\eta,x)=\frac{-i}{8\eta \beta(8\eta)}\partial_x^2\left(e^{-\beta(8\eta)\frac{x}{2}}\sech \frac{x}{2}\right), \quad g^*(\eta,x)=16\partial_x\left(e^{\beta(-8\eta)\frac{x}{2}}\sech\frac{x}{2}\right)\]
for $\eta \in \R \setminus\{0\}$.
Then, $(u,\lambda)=(g(\pm \eta ,x),\pm \frac{i\eta \beta(\pm 8\eta)}{3})$ are solutions to equation \eqref{eq:linearizedKP-II}, $(u,\lambda)=(g^*(\pm \eta,x),\mp \frac{i\eta \beta(\mp 8\eta)}{3})$ are solutions to the dual equation of \eqref{eq:linearizedKP-II}:
\begin{align*}
(\mathcal{L}_0^*-\eta^2\partial_x^{-1})u=\lambda u
\end{align*}
on $(u,\lambda)\in L_{-a}^2(\R) \times \C$
and
\[\int_{\R}g(\eta,x)\overline{g^*(\eta,x)}dx=1, \quad \int_{\R}g(\eta,x)\overline{g^*(-\eta,x)}dx=0.\]
Moreover, if $|\eta|<|\eta_1|$, then the discrete spectrum $\sigma_d(\mathcal{L}_0+\eta^2\partial_x^{-1})$ of $\mathcal{L}_0+\eta^2\partial_x^{-1}$ on $L_a^2(\R)$ is $\{\pm \frac{i\eta \beta(\pm 8\eta)}{3}\}$.
\end{proposition}

The following lemma which show the generalized eigenspace of the operator $\mathcal{L}_0+\eta^2\partial_x^{-1}$. 
\begin{lemma}\label{lem:ESofLinearizedKP}
Let $ a\in (0,1)$. For $0<|\eta|<\eta_1$, the generalized eigenspace of $\mathcal{L}_0+\eta^2\partial_x^{-1}$ on $L_a^2(\R)$ with respect to $\pm \frac{i\eta \beta(\pm 8\eta)}{3}$ is spanned by $g(\pm \eta,\cdot)$.
\end{lemma}
The proof of Lemma \ref{lem:ESofLinearizedKP} follows Section 3 in \cite{APS97}.
By Lemma \ref{lem:ESofLinearizedKP} and the uniqueness of solutions to equation \eqref{eq:LSreduction}, we have
\begin{align*}
u(0,\eta)(x)=C(\eta)g(\eta,x), \quad \lambda(0,\eta)=\frac{i\eta \beta( 8\eta)}{3}
\end{align*}
for $\eta$ in a neighborhood of $0$, where
\[
C(\eta)=(u(0,\eta),g^*(\eta,\cdot))_{L^2_a,L_{-a}^2}.
\]

\subsection{Spectral projection associated with resonant modes of $B_\vep$}

In this subsection, we define the spectral projection for small spectrum.
We define the linearized operators of the KP-II equation around $0$ and the line soliton $\phi_1$ by
\begin{align*}
\mathcal{L}_{\rm KP,0}&=\frac{1}{24}(\partial_x-\partial_x^3)-\frac{1}{2}\partial_x^{-1}\partial_y^2,\\
\mathcal{L}_{\rm KP}&=\mathcal{L}_{\rm KP,0}-\partial_x \circ \phi_1,
\end{align*}
and the spectrum density functions of $\mathcal{L}_{\rm KP}$ and $\mathcal{L}_{\rm KP}^*$ for resonant modes as
\begin{align*}
&g_1(\eta,x)=\frac{1}{2}(C(\eta)g(\eta,x)+C(-\eta)g(-\eta,x)), \quad g_2(\eta,x)=\frac{1}{i\eta}(C(\eta)g(\eta,x)-C(-\eta)g(-\eta,x)),\\
&g_1^*(\eta,x)=C(\eta)^{-1}g^*(\eta,x)+C(-\eta)^{-1}g^*(-\eta,x), \quad g_2^*(\eta,x)=\frac{\eta}{2i}(C(\eta)^{-1}g^*(\eta,x)-C(-\eta)^{-1}g^*(-\eta,x)).
\end{align*}
Then, we have 
\begin{align}
&(g_1(\eta,\cdot),g_1^*(\eta,\cdot))_{L_a^2,L_{-a}^2}=1, \quad (g_1(\eta,\cdot),g_2^*(\eta,\cdot))_{L_a^2,L_{-a}^2}=0,\notag \\
&(g_2(\eta,\cdot),g_2^*(\eta,\cdot))_{L_a^2,L_{-a}^2}=1, \quad (g_2(\eta,\cdot),g_1^*(\eta,\cdot))_{L_a^2,L_{-a}^2}=0,\notag \\
&\lim_{\eta \to 0}g_1(\eta,x)=\partial_x\phi_1(x), \quad \lim_{\eta \to 0} g_2(\eta,x)=-8\partial_c\phi_1(x),\label{eq:g1g2lim}\\
&\lim_{\eta \to 0}g_1^*(\eta,x)=32 ((\partial_x^{-1})^*\partial_c\phi_1)(x), \quad \lim_{\eta \to 0} g_2^*(\eta,x)=-4\phi_1(x), \label{eq:g1*g2*lim}
\end{align}
where 
\[
(\partial_x^{-1})^*f(x)=-\int_{-\infty}^x f(s)ds
\]
for $f \in  L_{-a}^2(\R)$.
We define the spectrum projection for the resonant part of $\mathcal{L}_{\rm KP}$ as
\begin{align*}
&a_{{\rm KP},k}(f,\eta)=\int_\R (\mathcal{F}_y f)(x,\eta)\overline{g_k^*( \eta, x)}dx,\\
& (P_{\rm KP}(\eta')f)(x,y)=\frac{1}{\sqrt{2\pi}}\sum_{k=1,2}\int_{-\eta'}^{\eta'} a_{{\rm KP},k}(f,\eta) g_k(\eta, x)e^{iy\eta}d\eta
\end{align*}
for small $\eta'>0$.
Let
\begin{align*}
\norm{u}_{L^2_a(\R^2)}=\left( \int_{\R^2} e^{2ax}|u(x,y)|^2 dxdy\right)^{\frac{1}{2}}.
\end{align*}
The following lemma follows Lemma 3.1 and Proposition 3.2 in \cite{MS17Nonlinearity}.
\begin{lemma}[Mizumachi--Shimabukuro \cite{MS17Nonlinearity}]\label{lem:MS17Nonlinearity}
Let $a \in (0,1)$.
There exist $\eta_a', C_a>0$ such that for $\lambda \in \C$ satisfying $\re \lambda >-C_a$ 
\begin{align*}
&\norm{(\mathcal{L}_{\rm KP,0}-\lambda)^{-1}}_{B(L_a^2(\R^2))} \leq (\re \lambda +C_a)^{-1},\\
&\norm{(\mathcal{L}_{\rm KP}-\lambda)^{-1}(I-P_{\rm KP}(\eta_a'))}_{B(L_a^2(\R^2))}  \lesssim (\re \lambda +C_a)^{-1}.
\end{align*}
\end{lemma}

To define spectrum density functions of $B_\varepsilon$, we consider the Fourier transformed operator for the variable $y$ of $B_\varepsilon$ as
\begin{align*}
B_\varepsilon(\eta)=c_\varepsilon^{-1}
\begin{pmatrix}
\varepsilon c_\varepsilon \partial_x & 0 &e^{\varepsilon \partial_x}-1 \\
0& \varepsilon c_\varepsilon \partial_x & e^{i\varepsilon^2 \eta} -1 \\
(1-e^{-\varepsilon \partial_x})\mathcal{M}_{V''(\theta_\vep)} & 1-e^{-i\varepsilon^2 \eta} & \varepsilon c_\varepsilon \partial_x
\end{pmatrix}.
\end{align*}
We define the eigenfunctions of $B_\varepsilon(\eta)$ and functions associated to the functions $g_k$ and $g_k^*$ as 
\begin{align*}
h_{\pm,j}(\varepsilon,\eta)(x)=&e^{2\pi j i \varepsilon^{-1}x}
\begin{pmatrix}
u(\varepsilon, \pm \eta)(x)\\
(e^{i\varepsilon^2 \eta}-1)(e^{\varepsilon \partial_x}-1)^{-1}u(\varepsilon,\pm \eta)(x)\\
 (e^{\varepsilon \partial_x}-1)^{-1}(\pm \varepsilon^3c_\varepsilon i \eta \Lambda(\varepsilon,\pm \eta)-\varepsilon c_\varepsilon\partial_x)u(\varepsilon, \pm \eta)(x)
\end{pmatrix},\\
\widetilde{h}_{\pm,j}(\varepsilon,\eta)(x)=&e^{2\pi j i \varepsilon^{-1}x}
\begin{pmatrix}
(\mp \varepsilon^3 c_\varepsilon i \eta \Lambda(\varepsilon,\pm \eta)-\varepsilon c_\varepsilon \partial_x)^{-1}\mathcal{M}_{V''(\theta_\vep)}(u(\varepsilon,\pm \eta)(-x))\\
(\mp \varepsilon^3 c_\varepsilon i \eta \Lambda(\varepsilon,\pm \eta)-\varepsilon c_\varepsilon \partial_x)^{-1}(e^{i\varepsilon^2 \eta}-1)(e^{\varepsilon \partial_x}-1)^{-1}(u(\varepsilon,\pm \eta)(-x))\\
(e^{\varepsilon \partial_x}-1)^{-1} (u(\varepsilon,\pm \eta)(-x))
\end{pmatrix},\\
h^*_{\pm,j}(\varepsilon,\eta)=&(\widetilde{h}_{\pm,j}(\varepsilon,\eta), h_{\mp,j}(\varepsilon,\eta))_{L_{-a}^2,L_a^2}^{-1}\tilde{h}_{\pm,j}(\varepsilon,\eta),\\
h_{1,j}(\varepsilon, \eta)=&\frac{1}{2}(h_{+,j}(\varepsilon, \eta)+h_{-,j}(\varepsilon, \eta)), \quad h_{2,j}(\varepsilon, \eta)=\frac{1}{i\eta}(h_{+,j}(\varepsilon, \eta)-h_{-,j}(\varepsilon, \eta)),\\
h_{1,j}^*(\varepsilon, \eta)=&h_{+,j}^*(\varepsilon, \eta)+h_{-,j}^*(\varepsilon, \eta), \quad h_{2,j}^*(\varepsilon, \eta)=\frac{i\eta}{2} (h_{+,j}^*(\varepsilon, \eta)-h_{-,j}^*(\varepsilon, \eta)).
\end{align*}
Then, we have the following proposition.
\begin{proposition}\label{prop:GEofBep}
Let $ a \in (0,\frac{1}{2})$. Then, there exist $\varepsilon_a, \eta_a >0$ such that $\eta_a<\frac{\pi}{2}$, for $(\varepsilon, \eta) \in (-\varepsilon_a, \varepsilon_a) \times ((-\eta_a,\eta_a)\setminus \{0\})$, $k, k_1,k_2 \in \{1,2\}$ and $j,l \in \Z$, 
\begin{align*}
&B_\varepsilon(\eta) h_{\pm,j}(\varepsilon,\eta)= (\varepsilon^3 \lambda(\varepsilon,\pm \eta) +2\pi j i )h_{\pm,j}(\varepsilon,\eta),\\
&B_\varepsilon(\eta)^* h_{\pm,j}^*(\varepsilon,\eta)= (\varepsilon^3 \lambda(\varepsilon,\pm \eta) +2\pi ji )h_{\pm,j}^*(\varepsilon,\eta),\\
&B_\varepsilon(\eta)h_{1,j}(\varepsilon,\eta)=(-\varepsilon^3 \eta (\im \Lambda_1(\varepsilon,\eta) )+2\pi ji )h_{1,j}(\varepsilon,\eta) -\frac{1}{2}\varepsilon^3 \eta^2 (\re \Lambda_1(\varepsilon,\eta) )h_{2,j}(\varepsilon,\eta) ,\\
&B_\varepsilon(\eta)h_{2,j}(\varepsilon,\eta)=2\varepsilon^3  (\re \Lambda_1(\varepsilon,\eta) )h_{1,j}(\varepsilon,\eta) +(-\varepsilon^3 \eta (\im \Lambda_1(\varepsilon,\eta) )+2\pi ji )h_{2,j}(\varepsilon,\eta),\\
&B_\varepsilon(\eta)^*h_{1,j}^*(\varepsilon,\eta)=(-\varepsilon^3 \eta (\im  \Lambda_1(\varepsilon,\eta) )-2\pi ji )h_{1,j}^*(\varepsilon,\eta) +2 \varepsilon^3  (\re \Lambda_1(\varepsilon,\eta) )h_{2,j}^*(\varepsilon,\eta),\\
&B_\varepsilon(\eta)^*h_{2,j}^*(\varepsilon,\eta)=-\frac{1}{2} \varepsilon^3 \eta^2   (\re \Lambda_1(\varepsilon,\eta) )h_{1,j}^*(\varepsilon,\eta) +(-\varepsilon^3 \eta (\im \Lambda_1(\varepsilon,\eta) )-2\pi ji) h_{2,j}^*(\varepsilon,\eta),\\
&(h_{\pm,j}(\varepsilon,\eta) , h^*_{\mp,l}(\varepsilon,\eta) )_{L_a^2,L_{-a}^2}=
\begin{cases}
1, & (j=l)\\
0, & (j \neq l)
\end{cases},
 \quad (h_{\pm,j}(\varepsilon,\eta) , h^*_{\pm,l}(\varepsilon,\eta) )_{L_a^2,L_{-a}^2}=0,\\
&(h_{k_1,j}(\varepsilon,\eta) , h^*_{k_2,l}(\varepsilon,\eta) )_{L_a^2,L_{-a}^2}=\begin{cases}
1, & k_1 = k_2 \text{ and } j=l\\
0, & \text{otherwise}
\end{cases},\\
& h_{k,0}(0,\eta)=
\begin{pmatrix}
g_k(\eta,\cdot)\\
0\\
-g_k(\eta,\cdot)
\end{pmatrix}, \quad
h_{k,0}^*(0,\eta)=\frac{1}{2}
\begin{pmatrix}
g_k^*(\eta,\cdot)\\
0\\
-g_k^*(\eta,\cdot)
\end{pmatrix}.
\end{align*}
Moreover, there exists $C>0$ such that for $(\varepsilon, \eta) \in (-\varepsilon_a, \varepsilon_a) \times ((-\eta_a,\eta_a)\setminus \{0\})$,
\begin{align*}
&\left\| h_{1,0}(\varepsilon,\eta)-
\begin{pmatrix}
\varepsilon^{-2}\theta_{\varepsilon,0}\\
0\\
-\varepsilon^{-1}c_\varepsilon (e^{\varepsilon \partial_x}-1)^{-1}\partial_x \theta_{\varepsilon,0}
\end{pmatrix}
\right\|_{L^2_a(\R)}\leq C |\eta|,\\
&\left\| h_{2,0}(\varepsilon,\eta)-2 \Lambda_1(\varepsilon,0)c_\varepsilon
\begin{pmatrix}
-\theta_{\varepsilon,1}\\
0\\
- (e^{\varepsilon \partial_x}-1)^{-1}(\varepsilon \theta_{\varepsilon,0} + \varepsilon c_\varepsilon \partial_x \theta_{\varepsilon,1})
\end{pmatrix}
\right\|_{L^2_a(\R)}\leq C |\eta|,\\
&\left\| h_{1,0}^*(\vep,\eta)-\iota_\vep^{-1}
\begin{pmatrix}
c_{\vep}^{-2}\partial_x^{-1}(V'(\theta_\vep)-c_\vep V''(\theta_\vep)\theta_{\vep,1})\\
0\\
\vep(e^{\vep \partial_x}-1)^{-1}\theta_{\vep,1}
\end{pmatrix}
\right\|_{L_{-a}^2(\R)}\leq C |\eta|,\\
&\left\| h_{2,0}^*(\vep,\eta)-\left(2c_\vep \Lambda(\vep,0) \iota_\vep\right)^{-1}
\begin{pmatrix}
-c_\vep^{-1} \vep^{-2} V'(\theta_\vep)\\
0\\
\vep^{-1} (e^{\vep \partial_x}-1)^{-1}\theta_{\vep,0}
\end{pmatrix}
\right\|_{L_{-a}^2(\R)}\leq C |\eta|,
\end{align*}
where
\[
\iota_\vep=((e^{\vep\partial_x}-1)^{-1}\theta_\vep, (e^{\vep \partial_x}-1)^{-1}\partial_x^2(\theta_\vep+2c_\vep \theta_{\vep,1}))_ {L^2_{-a},L^2_a}.
\]
\end{proposition}
\begin{proof}
These equations follow from elemental calculation.
\end{proof}

For the definition of a spectral projection, we show the following lemma.
\begin{lemma}\label{lem:PSF-L2}
Let $L >0$. For $f,h \in L^2(\R)$, if $h$ satisfies 
\begin{align*}
\sup_{0<x<L} \sum_{m \in \Z} |h(x+mL)|^2 < \infty,
\end{align*}
then 
\begin{align*}
&\sum_{m \in \Z} f(\cdot+mL)h(\cdot+mL) = \frac{1}{L}\sum_{l \in \Z} \int_{\R} f(x')h(x')e^{-2\pi L^{-1}l x' i} dx' e^{2\pi L^{-1}li\cdot } \in L^2(0,L),\\
& \sum_{l \in \Z} \left| \int_{\R}f(x')h(x')e^{-2\pi L^{-1}l x' i} dx'\right|^2 \leq L \sup_{0 <x <L} \sum_{n \in \Z} |h(x+n L)|^2 \int_{\R} |f(x')|^2dx'.
\end{align*}
\end{lemma}
\begin{proof}
Since
\begin{align*}
\int_0^L \left| \sum_{m \in \Z} f(x+mL)h(x+mL) \right|^2 dx \leq & \int_0^L \sum_{m \in \Z} |f(x+mL)|^2 \sum_{n \in \Z} |h(x+nL)|^2 dx\\
\leq & \sup_{0 <x <L} \sum_{n \in \Z} |h(x+n L)|^2 \int_{\R} |f(x')|^2dx',
\end{align*}
we have $\sum_{m \in \Z} f(x+mL)h(x+mL) \in L^2(0,L)$.
By the equality
\begin{align*}
\int_0^L \sum_{m \in \Z} f(x+mL)h(x+mL) e^{-2\pi L^{-1} l xi} dx =\int_{\R} f(x)h(x) e^{-2\pi L^{-1} l xi} dx, 
\end{align*}
the Fourier series expansion and Parseval's identity yield the conclusion.
\end{proof}

We define the spectrum projection for the resonant part of $B_\varepsilon$ as
\begin{align*}
&(P_j(\varepsilon,\eta')f)(x,\varepsilon^2 n)=\frac{1}{\sqrt{2\pi}}\sum_{k=1,2}\int_{-\eta'}^{\eta'} \left( \int_\R (\mathcal{F}_{\varepsilon^2,n} f)(x,\eta)\cdot \overline{h_{k,j}^*(\varepsilon, \eta)(x)}dx \right)h_{k,j}(\varepsilon,\eta)(x)e^{in\varepsilon^2 \eta}d\eta,\\
&(P(\varepsilon,\eta')f)(x,\varepsilon^2 n)=\frac{\varepsilon}{\sqrt{2\pi}}\sum_{k=1,2}\int_{-\eta'}^{\eta'} \tbr{\mathcal{F}_{\varepsilon^2,n} f(\cdot,\eta),h_{k,0}^*(\varepsilon,\eta)}_\vep(x) h_{k,0}(\varepsilon,\eta)(x)e^{in\varepsilon^2 \eta}d\eta,\\
&(\widetilde{P}(\varepsilon,\eta')f)(x,\varepsilon^2 n)=\frac{\varepsilon}{\sqrt{2\pi}} \sum_{k=1,2} \int_{-\eta'}^{\eta'} \tbr{\mathcal{F}_{\varepsilon^2,n} f(\cdot,\eta),h_{k,0}^*(0,\eta)}_\vep(x) h_{k,0}(0,\eta)(x) e^{in\varepsilon^2 \eta} d\eta,
\end{align*}
where 
\[
\tbr{f,g}_\vep(x)=\sum_{m \in \Z}f(x+m \vep ) \cdot \overline{g(x+m\vep)}.
\]
In the following lemma, we show $P(\varepsilon,\eta')$ is a spectral projection of $B_\varepsilon$.
\begin{lemma}\label{lem:proj-B}
Let $ a \in (0,\frac{1}{2})$. Then, for $(\varepsilon, \eta') \in ((-\vep_a, \varepsilon_a)\setminus \{0\}) \times (0,\eta_a)$, $P(\varepsilon,\eta')^2=P(\varepsilon,\eta')$ and $B_\varepsilon P(\varepsilon,\eta')=P(\varepsilon,\eta')B_\varepsilon$.
\end{lemma}
\begin{proof}
By Lemma \ref{lem:PSF-L2}, we have 
\begin{align}\label{lem:proj-B:eq-1}
P(\varepsilon,\eta')=\sum_{j \in \Z} P_j(\varepsilon,\eta').
\end{align}
By Proposition \ref{prop:GEofBep}, we obtain 
\begin{align}\label{lem:proj-B:eq-2}
P_j(\varepsilon,\eta')P_l(\varepsilon,\eta')=
\begin{cases}
P_j(\varepsilon,\eta'), & j=l,\\
0, & j\neq l.
\end{cases}
\end{align}
Therefore, equations \eqref{lem:proj-B:eq-1} and \eqref{lem:proj-B:eq-2} yield $P(\varepsilon,\eta')^2=P(\varepsilon,\eta')$.
Proposition \ref{prop:GEofBep} implies
\begin{align*}
\overline{
\begin{pmatrix}
h_{1,j}^*(\varepsilon,\eta)\\
h_{2,j}^*(\varepsilon,\eta)
\end{pmatrix}
} \cdot \left(
B_\varepsilon(\eta)
\begin{pmatrix}
h_{1,j}(\varepsilon,\eta)\\
h_{2,j}(\varepsilon,\eta)
\end{pmatrix}\right)
=\begin{pmatrix}
h_{1,j}(\varepsilon,\eta)\\
h_{2,j}(\varepsilon,\eta)
\end{pmatrix}\cdot \left(
\overline{
B_\varepsilon(\eta)^*
\begin{pmatrix}
h_{1,j}^*(\varepsilon,\eta)\\
h_{2,j}^*(\varepsilon,\eta)
\end{pmatrix}
}
\right).
\end{align*}
Thus, by \eqref{lem:proj-B:eq-1}, we have $B_\varepsilon P(\varepsilon,\eta')=P(\varepsilon,\eta')B_\varepsilon$.
\end{proof}

In the following lemma, we show $\widetilde{P}(\varepsilon,\eta')$ is an approximate of $P(\varepsilon,\eta')$.
\begin{lemma}\label{lem:dist-P-Ptilde}
Let $a \in (0,\frac{1}{2})$. There exist $\varepsilon_2, C>0$ such that for $0<|\varepsilon|<\varepsilon_2$, $0<\eta'<\eta_a$ and $f \in L_{a,\varepsilon}^2$,
\begin{align*}
\|(P(\varepsilon,\eta')-\widetilde{P}(\varepsilon,\eta'))f\|_{L_{a,\varepsilon}^2} \leq C \varepsilon \|f\|_{L_{a,\varepsilon}^2}.
\end{align*}
\end{lemma}
\begin{proof}
Proposition \ref{prop:estvandLambda} yields the estimate
\begin{align}\label{est:hforep}
\sup_{|\eta|\leq \eta_a} \norm{h_k(\varepsilon,\eta)-h_k(0,\eta)}_{H^2_a}+\sup_{|\eta|\leq \eta_a} \norm{h_k^*(\varepsilon,\eta)-h_k^*(0,\eta)}_{H^2_{-a}}\lesssim \varepsilon.
\end{align}
Since
\begin{align}\label{est:Linftyl2}
\sup_{0\leq x \leq \varepsilon} \sum_{l \in \Z} |h(x+l \varepsilon)|^2 \leq  \sum_{l \in \Z} \sup_{0\leq x \leq \varepsilon} |h(x+l \varepsilon)|^2  \lesssim (\varepsilon+\varepsilon^{-1})\|h\|_{H^1}^2
\end{align}
for $h \in H^1(\R)$, we obtain
\begin{align}\label{est:projec-1}
&\int_0^\varepsilon \left| \sum_{m \in \Z} (\mathcal{F}_{\varepsilon^2,n}f)(x+m\varepsilon,\eta) \overline{g(x+m\varepsilon,\eta)}  \right|^2dx\\
\leq & \int_0^\varepsilon \sum_{m \in \Z} |(e^{a\cdot}\mathcal{F}_{\varepsilon^2,n}f)(x+m\varepsilon,\eta)|^2 \sum_{l \in \Z} |(e^{-a\cdot}g)(x+l\varepsilon,\eta)|^2 dx\notag \\
\leq & \sup_{ 0\leq x' \leq \varepsilon} \sum_{l \in \Z} |(e^{-a\cdot}g)(x'+l\varepsilon,\eta)|^2\int_{\R} |e^{ax}(\mathcal{F}_{\varepsilon^2,n}f)(x,\eta)|^2 dx\notag \\
\lesssim & (\varepsilon+\varepsilon^{-1})\|g(\cdot,\eta)\|_{H_{-a}^1}^2\int_{\R} |e^{ax}(\mathcal{F}_{\varepsilon^2,n}f)(x,\eta)|^2 dx\notag
\end{align}
for $f \in L_{a,\varepsilon}^2$ and $g(\cdot,\eta) \in H_{-a}^1(\R)$.
Applying Parseval's identity and equation \eqref{est:Linftyl2}, we have
\begin{align}\label{est:projec-2}
&\frac{\varepsilon^4}{2\pi} \int_{\R}\sum_{n \in \Z} \left| e^{ax} \int_{-\eta'}^{\eta'} g(x,\eta) h(x,\eta)e^{i\varepsilon^2 n \eta}d\eta \right|^2dx\\
=&\varepsilon^2 \sum_{l \in \Z}  \int_{\varepsilon l}^{\varepsilon (l+1)} \int_{-\eta'}^{\eta'} \left| g(x,\eta) e^{ax}h(x,\eta) \right|^2 d\eta dx\notag\\
\leq & \varepsilon^2 \int_{-\eta'}^{\eta'} \int_0^\varepsilon |g(x,\eta)|^2 dx \sum_{l \in \Z} \sup_{\varepsilon l < x<\varepsilon(l+1)} |e^{ax}h(x,\eta)|^2 d\eta\notag \\
\lesssim & (\varepsilon^3 +\varepsilon)\sup_{|\eta|<\eta'} \|h(\cdot,\eta)\|_{H_{a}^1}^2 \|g\|_{L^2((2\pi)^{-1} \vep \mathbb{T} \times \vep^{-2} \mathbb{T})}^2\notag
\end{align}
for $g \in L^2((2\pi)^{-1} \vep \mathbb{T} \times \vep^{-2} \mathbb{T})$ and $h(\cdot,\eta) \in  H_{a}^1(\R)$.
Therefore, combining estimates \eqref{est:hforep}, \eqref{est:projec-1} and \eqref{est:projec-2},  we obtain the conclusion.
\end{proof}

\section{Estimates for the evolution operator of $B_\vep$ corresponding to the non-resonant modes}
In this section, we prove the decay estimate of the operator norm of $e^{tB_\vep}(1-P(\vep,\eta_a))$.
To prove the estimate, we decompose $e^{tB_\vep}(1-P(\vep,\eta_a))$ into a high-frequency part and a low-frequency part.

\subsection{Resolvent estimates for high-frequency part of the non-resonant modes of $B_\vep$}
In this subsection, we prove the estimates for a high-frequency part of $B_\vep$ corresponding to the non-resonant modes.
We consider the following decomposition
\begin{align*}
B_\varepsilon=\varepsilon \partial_x+c_\varepsilon^{-1}J_\varepsilon+c_\varepsilon^{-1}V_\varepsilon,
\end{align*}
where 
\begin{align*}
J_\varepsilon=
\begin{pmatrix}
0&0&e^{\varepsilon \partial_x}-1\\
0&0&e^{\varepsilon^2 \partial_n}-1\\
1-e^{-\varepsilon \partial_x}&1-e^{-\varepsilon^2 \partial_n}&0
\end{pmatrix}, \quad 
V_\varepsilon =&
\begin{pmatrix}
0&0&0\\
0&0&0\\
(1-e^{-\varepsilon \partial_x}) \mathcal{M}_{(V''(\theta_\vep)-1)}&0&0
\end{pmatrix}.
\end{align*}
We define the symbol of the discrete Laplacian and the eigenvalues of the symbol of $c_\varepsilon \varepsilon \partial_x+J_\varepsilon$ as
\begin{align}
\widehat{\Delta}_{\Z^2}(\xi,\eta)=&(e^{i\xi}-1)(1-e^{-i\xi})+(e^{i\eta}-1)(1-e^{-i\eta}),\notag \\
\lambda_{\varepsilon,\pm}(\xi,\eta)
=&ic_{\varepsilon}\varepsilon \xi \pm \sqrt{\widehat{\Delta}_{\Z^2}(\varepsilon\xi,\varepsilon^2\eta)} 
=ic_{\varepsilon}\varepsilon\xi \pm 2 \left(-\sin^2 \frac{\varepsilon\xi}{2}-\sin^2\frac{\varepsilon^2 \eta}{2}\right)^{\frac{1}{2}},\label{eq:lambda:s}
\end{align}
where we choose a branch of the complex function $\sqrt{\cdot}$ as $\re \sqrt{z}>0$ if $z \notin (-\infty, 0]$.
Let
\begin{align*}
G(x,y,z)=&\left((x-y+xy+z)^2+(1-(1-x)^2)((y+1)^2-1)\right)^\frac{1}{2}-x+y-xy-z
\end{align*}
for $0\leq x,y, z \leq 1$.
Then, the function $G$ satisfies the following lemma.
\begin{lemma}\label{lem:sym:lem}
There exists $0<\delta_1<\frac{1}{24}$ such that for $0\leq x,y,z\leq 1$, 
\begin{align*}
G(x,y,z) \leq
\begin{cases}
2y-2z, & x=0, z\leq y,\\
0, & x=0, z\geq y,\\
\frac{2y}{1+\delta_1 }, & z\leq y, 6\delta_1(x+y-z)^2 \leq xz,x\neq 0\\
2y-\frac{yz}{3(x+y-z)}, & z\leq y, 6\delta_1(x+y-z)^2 \geq xz, x \neq 0, \\
\frac{2y}{1+\delta_1}, & z\geq y, 6\delta_1(x+z-y)^2 \leq xy,x \neq 0,\\
\frac{2y}{1+\delta_1},& z\geq y, 6\delta_1(x+z-y)^2 \geq xy, z\geq6 \delta_1  (x+z-y),x \neq 0,\\
2y-\frac{yz}{3(x+z-y)} ,& z\geq y, 6\delta_1(x+z-y)^2 \geq xy, z \leq 6\delta_1 (x+z-y), x \neq 0.
\end{cases}
\end{align*}
\end{lemma}
The proof of Lemma \ref{lem:sym:lem} is deferred to Appendix A.
In the following lemma, we estimate the real part of $\lambda_{\varepsilon,\pm}$ for the parameter $\eta$.
\begin{lemma}\label{lem:sym:est2}
There exist $ \delta_2, \delta_3, \varepsilon_3>0$ such that for $0< \varepsilon <\varepsilon_3, 0<a<\frac{1}{2}$, $(\varepsilon \xi, \varepsilon^2 \eta) \in [-\delta_2,\delta_2]\times[-\pi,\pi]$ and $m \in \Z$,
\begin{align}\label{eq:lambda:2-1}
&\re \lambda_{\varepsilon,+}(\xi+2\varepsilon^{-1} m \pi +ia,\eta) \\
\leq &
\begin{cases}
\max\{-\frac{\varepsilon^3 \eta^2 a}{ 24(a^2+\xi^2)}-\frac{\varepsilon^3a}{48}, -\frac{\varepsilon^3 \eta^2 a}{ 24(\vep^2 \eta^2+\xi^2)}-\frac{\varepsilon^3a}{48},-\frac{1}{2}(1-(1+\delta_1)^{-\frac{1}{2}})\varepsilon a\}, & |\varepsilon^2 \eta|\leq \delta_3,\\
-\frac{1}{2}(1-(1+\delta_1)^{-\frac{1}{2}})\varepsilon a, & \delta_3 \leq |\varepsilon^2 \eta|\leq \pi.
\end{cases}\notag
\end{align}
\end{lemma}
\begin{proof}
By the definition of $\lambda_{\vep,+}$ and the equation
\begin{align}\label{eq:lambda:1}
&\re \ 2 \left(-\sin^2 \frac{\varepsilon(\xi+ia)}{2}-\sin^2\frac{\varepsilon^2 \eta}{2}\right)^{\frac{1}{2}} \\
=&\left(( (2-\cos(\varepsilon \xi) \cosh(\varepsilon a)-\cos(\varepsilon^2 \eta))^2+(\sin(\varepsilon \xi) \sinh(\varepsilon a))^2)^{\frac{1}{2}}-(2-\cos(\varepsilon \xi) \cosh(\varepsilon a)-\cos(\varepsilon^2 \eta))\right)^{\frac{1}{2}},\notag
\end{align}
 we have
\begin{align*}
\re \lambda_{\vep,+}(\xi+ia,\eta)=-c_\vep \vep a + (G(1-\cos (\vep \xi), \cosh (\vep a)-1, 1-\cos (\vep^2 \eta)))^\frac{1}{2}.
\end{align*}

{\bf Case 1.} For $\delta>0$, we consider the case $\delta\leq |\vep^2 \eta|\leq \pi$.
 There exist $\alpha_1, \alpha_2>0$ such that $1-\cos (\vep^2 \eta) \geq \cosh(\vep a)-1$, $ 6\delta_1(3-\cos (\vep \xi)-\cos(\vep^2 \eta)-\cosh(\vep a))^2 \geq (1-\cos(\vep \xi))(\cosh(\vep a)-1)$ and $1-\cos (\vep^2 \eta) \geq 6\delta_1(3-\cos (\vep \xi)-\cos(\vep^2 \eta)-\cosh(\vep a))$ for $0<\vep<\alpha_1$ and $(\varepsilon \xi, \varepsilon^2 \eta) \in [-\alpha_2,\alpha_2]\times[-\pi,\pi]$ satisfying $|\vep^2 \eta|\geq \delta$.
Applying Lemma \ref{lem:sym:lem}, we obtain
\begin{align*}
\re \lambda_{\vep,+}(\xi+ia,\eta)\leq & -c_\vep \vep a +\left( \frac{2(\cosh(\vep a)-1)}{1+\delta_1}\right)^\frac{1}{2}\\
=&-(1-(1+\delta_1)^{-\frac{1}{2}})\vep a+O((\vep a)^3)
\end{align*}
for $0<\vep<\alpha_1$ and $(\varepsilon \xi, \varepsilon^2 \eta) \in  [-\alpha_2,\alpha_2]\times[-\pi,\pi]$.
Therefore, inequality \eqref{eq:lambda:2-1} holds.

{\bf Case 2.1.} We consider the case $ |\vep^2 \eta|\leq \delta$ and 
\begin{align*}
G(1-\cos (\vep \xi), \cosh (\vep a)-1, 1-\cos (\vep^2 \eta))\leq  \frac{2(\cosh(\vep a)-1)}{1+\delta_1}
\end{align*}
 for small $\delta>0$.
Then, by the same estimate in Case 1, we obtain \eqref{eq:lambda:2-1}.

{\bf Case 2.2.} We consider the case $ |\vep^2 \eta|\leq \delta$, $1-\cos(\vep^2 \eta) \leq \cosh(\vep a)-1 $, $6\delta_1(-1-\cos(\vep \xi)+\cosh(\vep a)+\cos (\vep^2 \eta))^2 \geq (1-\cos (\vep \xi))(1-\cos (\vep^2 \eta))$ and $\xi \neq 0$ for small $\delta>0$.
Then, applying Lemma \ref{lem:sym:lem}, we have
\begin{align*}
G(1-\cos (\vep \xi), \cosh (\vep a)-1, 1-\cos (\vep^2 \eta))\leq  2(\cosh(\vep a)-1)-\frac{(\cosh(\vep a)-1)(1-\cos(\vep^2 \eta))}{3(-1-\cos(\vep \xi)+\cosh(\vep a)+\cos (\vep^2 \eta))}.
\end{align*}
Using $6\delta_1(-1-\cos(\vep \xi)+\cosh(\vep a)+\cos (\vep^2 \eta)) \geq 1-\cos (\vep^2 \eta)$, we obtain
\begin{align*}
&\left(2(\cosh(\vep a)-1)-\frac{(\cosh(\vep a)-1)(1-\cos(\vep^2 \eta))}{3(-1-\cos(\vep \xi)+\cosh(\vep a)+\cos (\vep^2 \eta))}\right)^\frac{1}{2}\\
\leq &\left(\vep a+\frac{(\vep a)^3}{24}+O((\vep a)^5)\right)\left( 1-\frac{(\vep^2 \eta)^2 + O((\vep^2 \eta)^4)}{12((\vep \xi)^2+(\vep a)^2-(\vep^2 \eta)^2+ O((\vep \xi)^4+(\vep a)^4 +(\vep^2 \eta)^4))} \right)\\
\leq &\vep a+\frac{(\vep a)^3}{12}-\frac{(\vep a)(\vep^2 \eta)^2}{24((\vep \xi)^2+(\vep a)^2)} 
\end{align*}
for $\vep, \xi$ and $\eta$ with small $|\vep \xi|, \vep a$ and $ |\vep^2 \eta|$.
Therefore, inequality \eqref{eq:lambda:2-1} holds.

{\bf Case 2.3.} We consider the case $ |\vep^2 \eta|\leq \delta$, $  1-\cos(\vep^2 \eta) \geq \cosh(\vep a)-1$, $6\delta_1(3-\cos(\vep \xi)-\cosh(\vep a)-\cos (\vep^2 \eta))^2 \geq (1-\cos (\vep \xi)) (\cosh(\vep a)-1)$, $6\delta_1(3-\cos(\vep \xi)-\cosh(\vep a)-\cos (\vep^2 \eta)) \geq 1-\cos (\vep^2 \eta)$ and $\xi \neq 0$  for small $\delta>0$.
By Lemma \ref{lem:sym:lem}, we obtain
\begin{align*}
G(1-\cos (\vep \xi), \cosh (\vep a)-1, 1-\cos (\vep^2 \eta))\leq  2(\cosh(\vep a)-1)-\frac{(\cosh(\vep a)-1)(1-\cos(\vep^2 \eta))}{3(3-\cos(\vep \xi)-\cosh(\vep a)-\cos (\vep^2 \eta))}.
\end{align*}
Then, we have
\begin{align*}
&\left(2(\cosh(\vep a)-1)-\frac{(\cosh(\vep a)-1)(1-\cos(\vep^2 \eta))}{3(3-\cos(\vep \xi)-\cosh(\vep a)-\cos (\vep^2 \eta))} \right)^\frac{1}{2}\\
\leq &\left(\vep a+\frac{(\vep a)^3}{24}+O((\vep a)^5)\right)\left( 1-\frac{(\vep^2 \eta)^2 + O((\vep^2 \eta)^4)}{12((\vep \xi)^2-(\vep a)^2+(\vep^2 \eta)^2+ O((\vep \xi)^4+(\vep a)^4 +(\vep^2 \eta)^4))} \right)\\
\leq &\vep a+\frac{(\vep a)^3}{12}-\frac{(\vep a)(\vep^2 \eta)^2}{24((\vep \xi)^2+(\vep^2 \eta)^2)} 
\end{align*}
for $\vep, \xi$ and $\eta$ with small $|\vep \xi|, \vep a$ and $ |\vep^2 \eta|$.
Therefore, inequality \eqref{eq:lambda:2-1} holds.

{\bf Case 2.4.} We consider the case $ |\vep^2 \eta|\leq \delta$, $\delta_1(\cosh(\vep a)-1) \leq  1-\cos(\vep^2 \eta)\leq \cosh(\vep a)-1$ and $\xi=0$  for small $\delta>0$.
Since
\begin{align}\label{lem:sys:est2-2}
G(1-\cos (\vep \xi), \cosh (\vep a)-1, 1-\cos (\vep^2 \eta))\leq  2(\cosh(\vep a)-1)-2(1-\cos (\vep^2 \eta)),
\end{align}
 we have
\begin{align*}
\left( 2(\cosh(\vep a)-1)-2(1-\cos (\vep^2 \eta)) \right)^\frac{1}{2}
\leq & \left( 2(\cosh(\vep a)-1)\right)^\frac{1}{2}(1-\delta_1)^\frac{1}{2}\\
\leq & (1+\delta_1)^{-\frac{1}{2}} \vep a+O((\vep a)^3)
\end{align*}
for $\vep$ and $\eta$ with small $ \vep a$ and $ |\vep^2 \eta|$.
Therefore, inequality \eqref{eq:lambda:2-1} holds.

{\bf Case 2.4.} We consider the case $ |\vep^2 \eta|\leq \delta$, $6\delta_1(\cosh(\vep a)-1) \geq  1-\cos(\vep^2 \eta)$ and $\xi=0$ for small $\delta>0$.
By \eqref{lem:sys:est2-2}, we obtain
\begin{align*}
\left( 2(\cosh(\vep a)-1)-2(1-\cos (\vep^2 \eta)) \right)^\frac{1}{2}
\leq & \left( \vep a + \frac{(\vep a)^3}{24}+O((\vep a)^5) \right)\left(1-\frac{1-\cos (\vep^2 \eta)}{2(\cosh(\vep a)-1)}\right) \\
\leq & \vep a + \frac{(\vep a)^3}{12}-\frac{\vep a(\vep^2 \eta)^2}{2(\vep a)^2}
\end{align*}
for $\vep$ and $\eta$ with small $ \vep a$ and $ |\vep^2 \eta|$.
Therefore, inequality \eqref{eq:lambda:2-1} holds.

Since $\re \lambda_{\varepsilon,+}(\xi +2\varepsilon^{-1} m\pi +ia, \eta)= \re \lambda_{\varepsilon,+}(\xi  +ia, \eta)$ for $m \in \Z$, we obtain the conclusion.
\end{proof}

In the following lemma, we estimate the real part of $\lambda_{\varepsilon,\pm}$ for the parameter $\xi$.
\begin{lemma}\label{lem:sym:est1}
There exist $\varepsilon_4, \delta_4>0$ such that 
for $0< \varepsilon <\varepsilon_4,$ $0<a<\frac{1}{2}$, $\delta_4<\delta_2$, $(\varepsilon \xi, \varepsilon^2 \eta) \in [-\pi,\pi]^2$ and $m \in \Z$,
we have
\begin{align}
&\re \lambda_{\varepsilon,+}(\xi+2\varepsilon^{-1} m\pi+ia,\eta)\notag \\
\leq& \re \lambda_{\varepsilon,+}(\xi+ia,0)\notag\\
=&-\varepsilon c_\varepsilon a +\left( ((1-\cos(\varepsilon \xi) \cosh(\varepsilon a))^2+(\sin(\varepsilon \xi) \sinh(\varepsilon a))^2)^{\frac{1}{2}}-(1-\cos(\varepsilon \xi) \cosh(\varepsilon a))\right)^{\frac{1}{2}}\notag\\
\leq & 
\begin{cases}
-\frac{\varepsilon^3 a}{48}-\frac{\varepsilon^3 \xi^2 a}{16}, & |\varepsilon \xi|\leq 3\delta_4,\\
-\varepsilon a(1-\cos \delta_4), & 3\delta_4 \leq |\varepsilon \xi|\leq \pi,
\end{cases}\notag
\end{align}
and
\begin{equation}\label{eq:lambda-}
\re \lambda_{\varepsilon,-}(\xi-2\varepsilon^{-1} m\pi+ia,\eta)\leq -\varepsilon a.
\end{equation}
\end{lemma}

\begin{proof}
Inequality \eqref{eq:lambda-} follows from $\sqrt{z}\geq 0$.
Let $f(x,y,z)=((x+y)^2+z^2)^{\frac{1}{2}}-(x+y)$.
Since
\[\partial_yf(x,y,z)=(x+y)((x+y)^2+z^2)^{-\frac{1}{2}}-1\leq 0\]
for $x,y,z \in \mathbb{R}$,
we obtain $f(x,y,z)\leq f(x,0,z)$ for $y \geq 0$.
Then, by equation \eqref{eq:lambda:1},
we have
\begin{align*}
\re \lambda_{\varepsilon ,+}(\xi+ia,\eta)=&-\varepsilon c_\varepsilon a+f(1-\cos(\varepsilon \xi)\cosh(\varepsilon a),1-\cos(\varepsilon^2 \eta),\sin (\varepsilon \xi) \sinh(\varepsilon a))\\
\leq & -\varepsilon c_\varepsilon a+f(1-\cos(\varepsilon \xi)\cosh(\varepsilon a),0,\sin (\varepsilon \xi) \sinh(\varepsilon a))\\
=&\re \lambda_{\varepsilon ,+}(\xi+ia,0).
\end{align*}
By \eqref{eq:lambda:s}, we obtain 
\begin{equation}\label{eq:lambda:2}
\re \lambda_{\varepsilon ,+}(\xi+ia,0)=-\varepsilon c_\varepsilon a +2 \cos \frac{\varepsilon \xi}{2} \sinh \frac{\varepsilon a}{2}.
\end{equation}
There exist $0<\delta_4<\frac{\pi}{3}$ and $C>0$ such that  
\begin{align*}
\re \lambda_{\varepsilon ,+}(\xi+ia,0)
=&\frac{\varepsilon^3a(a^2-1)}{24}-\frac{\varepsilon^3 \xi^2 a}{8}+O((\varepsilon a)^5+\varepsilon a (\varepsilon \xi )^4)\\
\leq & -\frac{\varepsilon^3 a}{48}-\frac{\varepsilon^3 \xi^2 a}{16}
\end{align*}
if  $|\varepsilon \xi|\leq 3\delta_4$ and $|\varepsilon a|\leq C$.
If $3\delta_4 \leq |\varepsilon \xi|\leq \pi$ and $\varepsilon a \ll 1$, we have $\re \lambda_{\varepsilon ,+}(\xi+ia,0) \leq -\varepsilon a(1-\cos \delta_4)$.
Since $\re \lambda_{\varepsilon,+}(\xi +2\varepsilon^{-1} m\pi +ia, \eta)= \re \lambda_{\varepsilon,+}(\xi  +ia, \eta)$ for $m \in \Z$, we obtain the conclusion.
\end{proof}

We denote $\mathcal{F}_{\R^2}$ by the Fourier transform on $\R^2$, $\mathcal{F}_x$ by the Fourier transform for the $x$ variable.
Let
\begin{align*}
&\rho_{\kappa}(\xi,\eta)=
\begin{cases}
1, & |\re \xi|\leq \kappa \mbox{ and } \inf_{n \in \Z} |\eta+2\pi \varepsilon^{-2} n |\leq \kappa^4,\\
0, & \mbox{otherwise},
\end{cases}\\
&\rho_{\kappa,\varepsilon,j}(\xi,\eta)=\rho_{\kappa}(\xi+2\pi j \varepsilon^{-1}, \eta)\\
&\rho_{\kappa,\varepsilon}(\xi,\eta)=\sum_{j \in \Z} \rho_{\kappa,\varepsilon,j}(\xi, \eta ),\\
&\rho_{\kappa,\varepsilon}^*(\xi,\eta)=1-\rho_{\kappa,\varepsilon}(\xi,\eta)
\end{align*}
for $\kappa,\varepsilon >0, (\xi,\eta)\in \C^2$.
Then, we have  $\rho_{\kappa,\varepsilon}(\xi,\eta)=\rho_{\kappa,\varepsilon}(\xi+2\pi \varepsilon^{-1} m ,\eta+2\pi \varepsilon^{-2} n)$ and $\rho_{\kappa,\varepsilon}^*(\xi,\eta)=\rho_{\kappa,\varepsilon}^*(\xi+2\pi \varepsilon^{-1} m ,\eta+2\pi \varepsilon^{-2} n)$ for $\xi ,\eta \in \C$ and $m,n \in \Z$.
For any function $f$ on $\R^2$ with $f(\xi,\eta)=f(\xi,\eta+2\pi \varepsilon^{-2} n)$ for $n \in \Z$, we denote the Fourier multipliers associated to the symbol $f$ as 
\begin{align*}
&\check{f}=\mathcal{M}_{e^{-ax}} \mathcal{F}_{\R \times \vep^{-2} \mathbb{T}} \mathcal{M}_f \mathcal{F}_{\R \times \varepsilon^2 \Z} \mathcal{M}_{e^{ax}},\\
&\check{f}^{\R^2}=\mathcal{M}_{e^{-ax}}  \mathcal{F}_{\R^2}^{-1} \mathcal{M}_{( f\cdot 1_{\R \times (-\pi\varepsilon^{-2},\pi \varepsilon^{-2})})} \mathcal{F}_{\R^2} \mathcal{M}_{e^{ax}}.
\end{align*}
Then, $\check{\rho}_{\kappa,\varepsilon}$ and $ \check{\rho}_{\kappa,\varepsilon,j}$ satisfies $\check{\rho}_{\kappa,\varepsilon}^2=\check{\rho}_{\kappa,\varepsilon}$, $\check{\rho}_{\kappa,\varepsilon,j}^2=\check{\rho}_{\kappa,\varepsilon,j}$ and Parseval's identity
\begin{align*}
\|\check{\rho}_{\kappa,\varepsilon} f\|_{L^2_{a,\varepsilon}}^2=\sum_{j \in \Z} \| \check{\rho}_{\kappa,\varepsilon,j}f\|_{L^2_{a,\varepsilon}}^2.
\end{align*}
In the following lemma, we show the resolvent estimate of the high-frequency part of $\mathcal{R}(\varepsilon,\lambda')$.
\begin{lemma}\label{lem:highfreqest}
Let $a \in (0, \frac{1}{2})$. There exist $ \kappa_0, \varepsilon_\cdot', C_a'>0$ such that for $\kappa >\kappa_0$ and $0<\varepsilon<\varepsilon_\kappa'$
\begin{align}
&\sup_{\re \lambda' >-C_a'} \norm{\check{\rho}_{\kappa,\varepsilon}^*(\varepsilon\partial_x+c_\varepsilon^{-1}J_{\varepsilon}-\varepsilon^3\lambda')^{-1}V_\varepsilon}_{B(L_{a,\varepsilon}^2)}  + \norm{\check{\rho}_{\kappa,\varepsilon}^*P(\varepsilon,\eta_a)}_{B(L_{a,\varepsilon}^2)} \lesssim \kappa \varepsilon+\kappa^{-1}\label{lem:highfreqest-1},\\
&\sup_{\re \lambda' >-C_a'} \norm{(\varepsilon\partial_x+c_\varepsilon^{-1}J_{\varepsilon}-\varepsilon^3\lambda')^{-1}V_\varepsilon\check{\rho}_{\kappa,\varepsilon}^*}_{B(L_{a,\varepsilon}^2)}+ \norm{P(\varepsilon,\eta_a)\check{\rho}_{\kappa,\varepsilon}^*}_{B(L_{a,\varepsilon}^2)} \lesssim \kappa \varepsilon+\kappa^{-1},\label{lem:highfreqest-2}\\
&\sup_{\re \lambda' >-C_a'} \|(1-\check{\rho}_{\kappa}^{\R^2})(\mathcal{L}_{\rm KP,0}-\lambda')^{-1}\partial_x \mathcal{M}_{\phi_1}\|_{B(L^2_a(\R^2)) } + \|(1-\check{\rho}_{\kappa}^{\R^2}) P_{\rm KP}(\eta_a)\|_{B(L^2_a(\R^2)) } \lesssim \kappa^{-1}, \label{lem:highfreqest-3}\\
&\sup_{\re \lambda' >-C_a'} \|(\mathcal{L}_{\rm KP,0}-\lambda')^{-1}\partial_x \mathcal{M}_{ \phi_1} (1-\check{\rho}_{\kappa}^{\R^2})\|_{B(L^2_a(\R^2))  } + \| P_{\rm KP}(\eta_a)(1-\check{\rho}_{\kappa}^{\R^2})\|_{B(L^2_a(\R^2))  } \lesssim \kappa^{-1}. \label{lem:highfreqest-4}
\end{align}
\end{lemma}
\begin{proof}
Since 
\begin{align*}
&(\varepsilon \partial_x +c_\varepsilon^{-1}J_{\varepsilon}-\varepsilon^3\lambda')^{-1}=
(\mbox{det}(\varepsilon \partial_x +c_\varepsilon^{-1}J_{\varepsilon}-\varepsilon^3\lambda'))^{-1}((\varepsilon \partial_x-\varepsilon^3 \lambda')^2+K_\varepsilon)
\end{align*}
and
\[
\mbox{det}(\varepsilon \partial_x +c_\varepsilon^{-1}J_{\varepsilon}-\varepsilon^3\lambda')=(c_\varepsilon^{-1}\check{\lambda}_{\varepsilon, +}-\varepsilon^3 \lambda')(c_\varepsilon^{-1}\check{\lambda}_{\varepsilon, -}-\varepsilon^3 \lambda') (\varepsilon \partial_x -\varepsilon^3 \lambda'),
\]
we have
\begin{align*}
(\varepsilon \partial_x +c_\varepsilon^{-1}J_{\varepsilon}-\varepsilon^3\lambda')^{-1}V_\varepsilon
=&
\begin{pmatrix}
-c_\varepsilon^{-1}\check{I}_1\mathcal{M}_{ (V''(\theta_\vep)-1)}& 0&0\\
-c_\varepsilon^{-1}\check{I}_2\mathcal{M}_{ (V''(\theta_\vep)-1)}& 0&0\\
\check{I}_3\mathcal{M}_{ (V''(\theta_\vep)-1)}& 0&0
\end{pmatrix},
\end{align*}
where 
\begin{align*}
&K_\varepsilon=
\begin{pmatrix}
-c_\varepsilon^{-2}(e^{\varepsilon^2\partial_n}-1)(1-e^{-\varepsilon^2 \partial_n}) &c_\varepsilon^{-2} (e^{\varepsilon \partial_x}-1)(1-e^{-\varepsilon^2 \partial_n}) & -c_\varepsilon^{-1} (\varepsilon\partial_x-\varepsilon^3 \lambda')(e^{\varepsilon\partial_x}-1)\\
c_\varepsilon^{-2} (e^{\varepsilon^2\partial_n}-1)(1-e^{-\varepsilon \partial_x})& -c_\varepsilon^{-2}(e^{\varepsilon \partial_x}-1)(1-e^{-\varepsilon\partial_x}) & -c_\varepsilon^{-1} (\varepsilon \partial_x -\varepsilon^3\lambda')(e^{\varepsilon^2 \partial_n}-1)\\
-c_\varepsilon^{-1} (\varepsilon \partial_x-\varepsilon^3\lambda')(1-e^{-\varepsilon \partial_x}) & -c_\varepsilon^{-1} (\varepsilon \partial_x -\varepsilon^3 \lambda')(1-e^{-\varepsilon^2 \partial_n}) & 0
\end{pmatrix},\\
&I_1(\xi,\eta)=(c_\varepsilon^{-1}\lambda_{\varepsilon, +}(\xi,\eta)-\varepsilon^3 \lambda')^{-1}(c_\varepsilon^{-1}\lambda_{\varepsilon, -}(\xi,\eta)-\varepsilon^3 \lambda')^{-1}(e^{i\varepsilon \xi}-1)(1-e^{-i\varepsilon \xi}),\\
&I_2(\xi,\eta)=(c_\varepsilon^{-1}\lambda_{\varepsilon, +}(\xi,\eta)-\varepsilon^3 \lambda')^{-1}(c_\varepsilon^{-1}\lambda_{\varepsilon, -}(\xi,\eta)-\varepsilon^3 \lambda')^{-1}(e^{i\varepsilon^2 \eta}-1)(1-e^{-i\varepsilon \xi}),\\
&I_3(\xi,\eta)=(c_\varepsilon^{-1}\lambda_{\varepsilon, +}(\xi,\eta)-\varepsilon^3 \lambda')^{-1}(c_\varepsilon^{-1}\lambda_{\varepsilon, -}(\xi,\eta)-\varepsilon^3 \lambda')^{-1}(i\varepsilon \xi -\varepsilon^3 \lambda')(1-e^{-i\varepsilon \xi}).
\end{align*}
To show Lemma \ref{lem:highfreqest}, we prove the following claim.
\begin{claim}\label{claim:highfreqest-1}
There exist $\kappa_0>1$, $\tilde{\varepsilon}_\kappa, C, \tilde{C}_a>0$ such that  for $\kappa >\kappa_0$, $0<\varepsilon<\tilde{\varepsilon}_\kappa$, $(\xi,\eta) \in \R^2$ and $\lambda' \in \C$ satisfying $\re \lambda'>-\tilde{C}_a$, 
\begin{align}\label{est:claim:highfreqest-1}
\rho_{\kappa,\varepsilon}^*(\xi+ia,\eta)( |I_1(\xi+ia,\eta)|+|I_2(\xi+ia,\eta)|+|I_3(\xi+ia,\eta)|)\leq C(\kappa \varepsilon^{-1}+\varepsilon^{-2}\kappa^{-1}+\kappa^2).
\end{align}
\end{claim}
\begin{proof}[Proof of Claim \ref{claim:highfreqest-1}]
Since $\rho_{\kappa,\varepsilon}^*(\xi+ia,\eta)$ and $I_k(\xi+ia,\eta)$ for $k \in \{1,2,3\}$ are periodic functions with period $2\pi \varepsilon^{-2}$ in the direction $\eta$, we only show  estimate \eqref{est:claim:highfreqest-1} for $|\varepsilon^2 \eta|\leq \pi$.
Let $\kappa,\vep>0$ satisfying $\kappa >1$, $\kappa \vep <\delta_4$ and $\kappa^4 \vep^2<\delta_3$, where $\delta_3$ and $\delta_4$ are defined in Lemma \ref{lem:sym:est1}.

{\bf Case 1}. We show the estimate for $|\rho_{\kappa,\varepsilon}^*I_1|$.
For $(\xi,\eta) \in \R^2$, 
\begin{align}\label{eq:HFE-0}
|\hat{\Delta}_{\Z^2}(\varepsilon (\xi+ia), \varepsilon^2 \eta)|\geq |2-\cos(\vep \xi)\cosh(\vep a)-\cos (\vep^2 \eta)|.
\end{align}
By Lemma \ref{lem:sym:est1} and inequality \eqref{eq:HFE-0}, we obtain $|2-\cos(\vep \xi)\cosh(\vep a)-\cos (\vep^2 \eta)| \gtrsim 1-\cos \delta_4$ and
\begin{align}
&|I_1(\xi+ia,\eta)|\label{eq:claim:highfreqest-I1-1}\\
=&\left| \frac{(e^{i\varepsilon(\xi +ia)}-1)(1-e^{-i\varepsilon(\xi +ia)})}{2c_\varepsilon^{-1}(\hat{\Delta}_{\Z^2}(\varepsilon (\xi+ia), \varepsilon^2 \eta))^{\frac{1}{2}}} \left( \frac{1}{c_\varepsilon^{-1}\lambda_{\varepsilon, +}(\xi+ia,\eta)-\varepsilon^3 \lambda'}-\frac{1}{c_\varepsilon^{-1}\lambda_{\varepsilon, -}(\xi+ia,\eta)-\varepsilon^3 \lambda'}\right)\right|\notag\\
\lesssim& |c_\varepsilon^{-1}\lambda_{\varepsilon, +}(\xi+ia,\eta)-\varepsilon^3 \lambda'|^{-1}+|c_\varepsilon^{-1}\lambda_{\varepsilon, -}(\xi+ia,\eta)-\varepsilon^3 \lambda'|^{-1}\lesssim \varepsilon^{-1}a^{-1}\notag
\end{align}
for $(\xi,\eta) \in \R^2$ and $\re \lambda' >- \frac{ a}{2}$ satisfying $3\delta_4\leq |\varepsilon \xi -2\pi m|\leq \pi$ for some $m \in \Z$.
Applying Lemma \ref{lem:sym:est1} and inequality \eqref{eq:HFE-0}, we have for $(\xi,\eta) \in \R^2$ and $\re \lambda'> - \frac{a}{32} $ satisfying $\kappa \varepsilon \leq |\varepsilon \xi-2\pi m|\leq \delta_4$  for some $m\in \Z$, 
\begin{align}
|I_1(\xi+ia,\eta)|
\lesssim & \frac{|\varepsilon \xi-2\pi m|^2+|\varepsilon a|^2}{|1-\cos (\varepsilon^2 \eta)+|\varepsilon\xi-2\pi m|^2|^{\frac{1}{2}}}\left(\frac{1}{\varepsilon^3 a +\varepsilon^3  |\xi-2 m \pi \varepsilon^{-1}|^2 a}+\frac{1}{\varepsilon a}  \right)\label{eq:claim:highfreqest-I1-2} \\
\lesssim & \frac{1}{\varepsilon^2 \kappa a}+\frac{\kappa}{a}.\notag
\end{align}
By Lemma \ref{lem:sym:est2} and the definition of $I_1$, we have for $(\xi,\eta) \in \R^2$ and $\re \lambda' >-\frac{a}{2} $ satisfying $|\varepsilon \xi-2\pi m|\leq \kappa \varepsilon $ and $\delta_3\leq |\varepsilon^2 \eta| \leq \pi$  for some $m\in \Z$, 
\begin{align}\label{eq:claim:highfreqest-I1-3}
|I_1(\xi+ia,\eta)|\lesssim \frac{|\varepsilon \xi-2\pi m|^2+|\varepsilon a|^2}{|\varepsilon a|^2} \leq \frac{\kappa^2}{a^2}.
\end{align}
By Lemma \ref{lem:sym:est2} and the definition of $I_1$, we have for $(\xi,\eta) \in \R^2$ and $\re \lambda' >- \frac{a}{32} $ satisfying $|\varepsilon \xi-2\pi m|\leq \kappa \varepsilon $ and $ \varepsilon^2 \kappa^4  \leq |\varepsilon^2 \eta| \leq \delta_3$  for some $m\in \Z$,
\begin{align}\label{eq:claim:highfreqest-I1-4}
|I_1(\xi+ia,\eta)|\lesssim& \frac{|\varepsilon \xi-2\pi m|^2+|\varepsilon a|^2}{\vep a}\left( \frac{a^2+|\xi-2 m \pi \varepsilon^{-1}|^2}{\varepsilon^3 \eta^2a}+\frac{\vep^2 \eta^2+|\xi-2 m \pi \varepsilon^{-1}|^2}{\varepsilon^3 \eta^2a}+\frac{1}{\varepsilon a} \right)\\
\lesssim& \frac{1}{\varepsilon^2 \kappa^4}+\frac{\kappa^2}{a}.\notag
\end{align}
Therefore, estimates \eqref{eq:claim:highfreqest-I1-1}--\eqref{eq:claim:highfreqest-I1-4} yield
\begin{align*}
|\rho_{\kappa,\varepsilon}^*(\xi+ia,\eta)I_1(\xi+ia,\eta)|\lesssim \kappa \varepsilon^{-1}+\varepsilon^{-2}\kappa^{-1}+\kappa^2
\end{align*}
for $(\xi,\eta)\in \C^2$.

{\bf Case 2}. We show the estimate for $|\rho_{\kappa,\varepsilon}^*I_2|$.
By Lemma \ref{lem:sym:est1} and inequality \eqref{eq:HFE-0}, we obtain
\begin{align}
&|I_2(\xi+ia,\eta)|\label{eq:claim:highfreqest-I2-1}\\
=&\left| \frac{(e^{i\varepsilon^2 \eta}-1)(1-e^{-i\varepsilon(\xi +ia)})}{2c_\varepsilon^{-1}(\hat{\Delta}_{\Z^2}(\varepsilon (\xi+ia), \varepsilon^2 \eta))^{\frac{1}{2}}} \left( \frac{1}{c_\varepsilon^{-1}\lambda_{\varepsilon, +}(\xi+ia,\eta)-\varepsilon^3 \lambda'}-\frac{1}{c_\varepsilon^{-1}\lambda_{\varepsilon, -}(\xi+ia,\eta)-\varepsilon^3 \lambda'}\right)\right|\notag\\
\lesssim& |c_\varepsilon^{-1}\lambda_{\varepsilon, +}(\xi+ia,\eta)-\varepsilon^3 \lambda'|^{-1}+|c_\varepsilon^{-1}\lambda_{\varepsilon, -}(\xi+ia,\eta)-\varepsilon^3 \lambda'|^{-1}\lesssim \varepsilon^{-1}a^{-1},\notag
\end{align}
for $(\xi,\eta) \in \R^2$ and $\re \lambda' >- \frac{ a}{2}$ satisfying $\delta_4\leq |\varepsilon \xi -2\pi m|\leq \pi$ for some $m \in \Z$.
Applying Lemma  \ref{lem:sym:est2} and \ref{lem:sym:est1} and inequality \eqref{eq:HFE-0}, for $(\xi,\eta) \in \R^2$ and $\re \lambda' > - \frac{a}{2} $ satisfying $\delta_3 \leq |\varepsilon^2 \eta|\leq \pi$ and $\kappa \varepsilon \leq |\varepsilon \xi-2\pi m|\leq \delta_4$  for some $m\in \Z$, we have
\begin{align}
|I_2(\xi+ia,\eta)|
\lesssim & \frac{|\varepsilon \xi-2m\pi| +\varepsilon a}{|1-\cos (\varepsilon^2 \eta)+|\varepsilon\xi-2\pi m|^2|^{\frac{1}{2}}}\frac{1}{\varepsilon a} \lesssim \frac{1}{\varepsilon a}  \label{eq:claim:highfreqest-I2-2}
\end{align}
Applying Lemma \ref{lem:sym:est1} and inequality \eqref{eq:HFE-0}, for $(\xi,\eta) \in \R^2$ and $\re \lambda' >-  \frac{a}{32}$ satisfying $  |\varepsilon^2 \eta|\leq \delta_3 $ and $\kappa \varepsilon \leq |\varepsilon \xi-2\pi m|\leq \delta_4$  for some $m\in \Z$, we have
\begin{align}
|I_2(\xi+ia,\eta)|
\lesssim & \frac{\varepsilon^2|\eta| (|\varepsilon \xi-2m\pi| +\varepsilon a)}{|1-\cos (\varepsilon^2 \eta)+|\varepsilon\xi-2\pi m|^2|^{\frac{1}{2}}}\left(\frac{1}{\varepsilon^3 a +\varepsilon^3 |\xi-2 m \pi \varepsilon^{-1}|^2 a}+\frac{1}{\varepsilon a}  \right)\label{eq:claim:highfreqest-I2-3} \\
\lesssim & \frac{1}{\varepsilon^2 \kappa a}+\frac{\delta_4}{\varepsilon a}\lesssim \frac{1}{\varepsilon^2 \kappa}.\notag
\end{align}
By Lemma \ref{lem:sym:est2} and the definition of $I_2$, for $(\xi,\eta) \in \R^2$ and $\re \lambda' >-  \frac{a}{2}$ satisfying $|\varepsilon \xi-2\pi m|\leq \kappa \varepsilon $ and $\delta_3 \leq |\varepsilon^2 \eta| \leq \pi$  for some $m\in \Z$, we have 
\begin{align}\label{eq:claim:highfreqest-I2-4}
|I_2(\xi+ia,\eta)|\lesssim \frac{|\varepsilon \xi-2m\pi| +\varepsilon a}{(\varepsilon a)^2}\lesssim \frac{\kappa}{\varepsilon}
\end{align}
By Lemma \ref{lem:sym:est2} and the definition of $I_2$, for $(\xi,\eta) \in \R^2$ and $\re \lambda' >- \frac{a}{32}$ satisfying $|\varepsilon \xi-2\pi m|\leq \kappa \varepsilon $ and $ \varepsilon^2 \kappa^4  \leq |\varepsilon^2 \eta| \leq \delta_3$  for some $m\in \Z$, we have
\begin{align}\label{eq:claim:highfreqest-I2-5}
|I_2(\xi+ia,\eta)|\lesssim& \frac{\varepsilon^2|\eta| (|\varepsilon \xi-2m\pi| +\varepsilon a)}{\vep a}\left( \frac{a^2+|\xi-2 m \pi \varepsilon^{-1}|^2}{\varepsilon^3 \eta^2a}+\frac{\vep^2 \eta^2+|\xi-2 m \pi \varepsilon^{-1}|^2}{\varepsilon^3 \eta^2a}+\frac{1}{\varepsilon a} \right)\\
 \lesssim &\frac{\kappa }{\varepsilon}+1.\notag
\end{align}
Therefore, estimates \eqref{eq:claim:highfreqest-I2-1}--\eqref{eq:claim:highfreqest-I2-5} yield
\begin{align*}
|\rho_{\kappa,\varepsilon}^*(\xi+ia,\eta)I_2(\xi+ia,\eta)|\lesssim \kappa \varepsilon^{-1}+\varepsilon^{-2}\kappa^{-1}+\kappa^2
\end{align*}
for $(\xi,\eta)\in \C^2$.

{\bf Case 3}.  We show the estimate for $|\rho_{\kappa,\varepsilon}^*I_3|$.
By Lemma \ref{lem:sym:est2} and \ref{lem:sym:est1}, for $(\xi,\eta) \in \R^2$ and $\re \lambda' >- \frac{a}{2}$ satisfying $\delta_3 \leq |\varepsilon^2 \eta| \leq \pi$ or $\delta_4\leq |\varepsilon \xi -2\pi m|\leq \pi$ for some $m \in \Z$, we obtain
\begin{align}
&|I_3(\xi+ia,\eta)|\label{eq:claim:highfreqest-I3-1}\\
=&\left| \frac{1-e^{-i\varepsilon(\xi -2\varepsilon^{-1}m\pi +ia)}}{2}\left( \frac{1}{c_\varepsilon^{-1}\lambda_{\varepsilon, +}(\xi+ia,\eta)-\varepsilon^3 \lambda'}+\frac{1}{c_\varepsilon^{-1}\lambda_{\varepsilon, -}(\xi+ia,\eta)-\varepsilon^3 \lambda'}\right)\right|
\lesssim \frac{1}{\varepsilon a}.\notag
\end{align}
Applying Lemma \ref{lem:sym:est1},  we have
\begin{align}
|I_3(\xi+ia,\eta)|
\lesssim & \varepsilon |\xi-2 \varepsilon^{-1} m \pi+ia| \left( \frac{1}{\varepsilon^3 a+\varepsilon^3 |\xi-2\varepsilon^{-1}m\pi|^2 a} +\frac{1}{\varepsilon a} \right)\lesssim \frac{1}{\varepsilon^2 \kappa} +\frac{\kappa}{a} \label{eq:claim:highfreqest-I3-2}
\end{align}
for $(\xi,\eta) \in \R^2$ and $\re \lambda' > -  \frac{a}{32} $ satisfying  $\kappa \varepsilon \leq |\varepsilon \xi-2\pi m|\leq \delta_4$  for some $m\in \Z$.
By Lemma  \ref{lem:sym:est2},  for $(\xi,\eta) \in \R^2$ and $\re \lambda' >-  \min\{ \frac{\kappa^2 a}{32}, \frac{a}{2}\}$ satisfying $ \varepsilon^2 \kappa^4  \leq |\varepsilon^2 \eta| \leq \delta_3$ and $|\varepsilon \xi-2\pi m|\leq \kappa \varepsilon $  for some $m\in \Z$, we have
\begin{align}\label{eq:claim:highfreqest-I3-3}
|I_3(\xi+ia,\eta)|\lesssim & \varepsilon |\xi -2 \varepsilon^{-1} m \pi+ia|\left( \frac{a^2+|\xi-2 m \pi \varepsilon^{-1}|^2}{\varepsilon^3 \eta^2a}+\frac{\vep^2 \eta^2+|\xi-2 m \pi \varepsilon^{-1}|^2}{\varepsilon^3 \eta^2a}+\frac{1}{\varepsilon a} \right)\\
\lesssim & \frac{1}{\vep^2 \kappa^5}+\frac{1}{\varepsilon }+\kappa.\notag
\end{align}
Therefore, estimates \eqref{eq:claim:highfreqest-I3-1}--\eqref{eq:claim:highfreqest-I3-3} yield
\begin{align*}
|\rho_{\kappa,\varepsilon}^*(\xi+ia,\eta)I_3(\xi+ia,\eta)|\lesssim  \kappa \varepsilon^{-1}+\varepsilon^{-2}\kappa^{-1}+\kappa^2
\end{align*}
for $(\xi,\eta)\in \C^2$.

From Case 1--3  and the periodicity of $I_{j}(\xi+ia,\eta)$ for $j \in \{1,2,3\}$ in the $\eta$ direction,  we obtain \eqref{est:claim:highfreqest-1}.
\end{proof}

By Claim \ref{claim:highfreqest-1}, we obtain there exists $C_0=C_0(a)>0$ such that 
\begin{align}\label{est:lem:highfreqest:op-1}
\norm{\check{\rho}_{\kappa,\varepsilon}^*(\varepsilon \partial_x+c_\varepsilon^{-1}J_\varepsilon-\varepsilon^3 \lambda')^{-1}V_\varepsilon }_{B(L_{a,\varepsilon}^2)} \lesssim \kappa \varepsilon +\kappa^{-1}
\end{align}
for $\re \lambda' >-C_0$ and $\kappa , \varepsilon > 0$ satisfying $\varepsilon< \kappa^{-2}$. 

Next, we show estimates of the high-frequency part for potential term.
Let 
\begin{align*}
\rho_{\kappa, \varepsilon}^{1,*}(\xi)=\rho_{\kappa,\varepsilon}^*(\xi,0).
\end{align*}
By Lemma \ref{lem:PSF-L2}, we have
\begin{align}
&\int_0^\varepsilon \left| \sum_{ m \in \Z} (\mathcal{F}_{\varepsilon^2,n}\check{\rho}_{\kappa,\varepsilon}^*f)(x+m\varepsilon,\eta) \overline{h_k^*(0,\eta)(x+m\varepsilon)}\right|^2 dx \label{eq:HFE-1} \\
=&\int_0^\varepsilon  \left| \frac{1}{\varepsilon} \sum_{ m \in \Z} \int_{\R}(\mathcal{F}_{\varepsilon^2,n}\check{\rho}_{\kappa,\varepsilon}^*f)(x',\eta) \overline{h_k^*(0,\eta)(x')}e^{-2\pi \varepsilon^{-1}m x' i}dx' e^{2\pi \varepsilon^{-1} m x i} \right|^2 dx\notag\\
=&\int_0^\varepsilon  \left| \frac{1}{\varepsilon} \sum_{ m \in \Z} \int_{\R}(\mathcal{F}_{\R\times \varepsilon^2 \Z }(e^{a\cdot} \check{\rho}_{\kappa,\varepsilon}^*f))(\xi,\eta) \overline{\mathcal{F}_x( e^{-a\cdot} h_k^*(0,\eta))(\xi-2\pi \varepsilon^{-1}m)}d\xi e^{2\pi \varepsilon^{-1} m x i} \right|^2 dx\notag\\
\leq&\int_0^\varepsilon  \left| \frac{1}{\varepsilon} \sum_{ m \in \Z} \int_{\R}(\mathcal{F}_{\R\times \varepsilon^2 \Z }(e^{a\cdot}f))(\xi,\eta) \overline{\mathcal{F}_x(e^{-a \cdot}(\check{\rho}_{\kappa, \varepsilon}^{1,*})^* h_k^*(0,\eta))(\xi-2\pi \varepsilon^{-1}m)}d\xi e^{2\pi \varepsilon^{-1} m x i} \right|^2 dx\notag\\
&+\rho_{\kappa,\varepsilon}^*(0,\eta)\int_0^\varepsilon  \left| \frac{1}{\varepsilon} \sum_{ m \in \Z} \int_{\R}(\mathcal{F}_{\R\times \varepsilon^2 \Z }(e^{a\cdot}f))(\xi,\eta) \overline{\mathcal{F}_x( e^{-a \cdot}h_k^*(0,\eta))(\xi-2\pi \varepsilon^{-1}m)}d\xi e^{2\pi \varepsilon^{-1} m x i} \right|^2 dx\notag\\
=&\int_0^\varepsilon \left| \sum_{ m \in \Z} (\mathcal{F}_{\varepsilon^2,n}f)(x+m\varepsilon,\eta) \overline{((\check{\rho}_{\kappa, \varepsilon}^{1,*})^* h_k^*(0,\eta))(x+m\varepsilon)}\right|^2 dx\notag\\
&+\rho_{\kappa,\varepsilon}^*(0,\eta)\int_0^\varepsilon  \left| \frac{1}{\varepsilon} \sum_{ m \in \Z} \int_{\R}(\mathcal{F}_{\R\times \varepsilon^2 \Z }(e^{a\cdot}f))(\xi,\eta) \overline{\mathcal{F}_x( e^{-a \cdot}h_k^*(0,\eta))(\xi-2\pi \varepsilon^{-1}m)}d\xi e^{2\pi \varepsilon^{-1} m x i} \right|^2 dx,\notag
\end{align}
where $(\check{\rho}_{\kappa, \varepsilon}^{1,*})^* = \mathcal{M}_{e^{ax} } \mathcal{F}_x^{-1} \mathcal{M}_{ \rho_{\kappa, \varepsilon}^{1,*}} \mathcal{F}_x \mathcal{M}_{ e^{-ax}}.$
By the analyticity of $\phi_1$ and equations \eqref{eq:g1g2lim} and \eqref{eq:g1*g2*lim} and the boundedness of $L^1$-norm of $\phi_1(\cdot+ib)$ for small $b \in R$, the Paley--Wiener theorem yields that there exist $C, b_\sharp >0$ such that 
\begin{align}\label{ineq:expdecayofg}
|\mathcal{F}_x(\phi_1)(\xi)|+\sup_{ |\eta|\leq \eta_a, j=1,2} (|\mathcal{F}_x(g_j(\eta,\cdot))(\xi+ia)|+|\mathcal{F}_x(g_j^*(\eta,\cdot))(\xi-ia)|) \leq Ce^{-b_\sharp|\xi|}
\end{align}
for small $a>0$.
Estimate \eqref{ineq:expdecayofg} and Lemma \ref{lem:PSF-L2} yield
\begin{align}
&\int_0^\varepsilon \left| \tbr{(\mathcal{F}_{\varepsilon^2,n}f)(\cdot,\eta) ,(\check{\rho}_{\kappa, \varepsilon}^{1,*})^*h_k^*(0,\eta))}_\vep(x)\right|^2 dx\label{eq:HFE-2}\\
\leq & \sup_{ 0 \leq x' \leq \varepsilon}\sum_{l \in \Z} |(e^{-a\cdot}(\check{\rho}_{\kappa, \varepsilon}^{1,*})^*h_k^*(0,\eta))(x'+l\varepsilon)|^2 \int_{\R}|e^{ax}(\mathcal{F}_{\varepsilon^2,n}f)(x,\eta)|^2dx\notag\\
\lesssim &\frac{1}{\varepsilon} \sum_{ l\in \Z} \left|  \int_{\R} |(e^{-a\cdot}(\check{\rho}_{\kappa, \varepsilon}^{1,*})^*h_k^*(0,\eta))(x')|^2 e^{-2\pi \varepsilon^{-1}l x'i} dx' \right| \int_{\R}|e^{ax}(\mathcal{F}_{\varepsilon^2,n}f)(x,\eta)|^2dx\notag \\
=&\frac{1}{\varepsilon} \sum_{ l\in \Z} \left|  \int_{\R} \rho_{\kappa, \varepsilon}^{1,*}(\xi) \mathcal{F}_x(e^{-a\cdot}h_k^*(0,\eta))(\xi)\cdot \overline{\rho_{\kappa, \varepsilon}^{1,*}(\xi+2\pi \varepsilon^{-1} l)\mathcal{F}_x(e^{-a\cdot}h_k^*(0,\eta))(\xi+2\pi \varepsilon^{-1} l)} d\xi  \right| \notag \\ 
& \quad \times \int_{\R}|e^{ax}(\mathcal{F}_{\varepsilon^2,n}f)(x,\eta)|^2dx\notag \\
\lesssim &  \frac{e^{-2b_\sharp \kappa}}{\varepsilon} \int_{\R}|e^{ax}(\mathcal{F}_{\varepsilon^2,n}f)(x,\eta)|^2dx\notag
\end{align}
for $k \in \{1,2\}$.
Thus, by estimates \eqref{est:projec-2} and \eqref{eq:HFE-1}--\eqref{eq:HFE-2}, for $\kappa >0$ satisfying  $\kappa > \eta_a$, we have
\begin{align*}
&\norm{\widetilde{P}(\varepsilon,\eta_a)\check{\rho}_{\kappa,\varepsilon}^*f}_{L_{a,\varepsilon}^2 }^2\\
=&\frac{\varepsilon^4}{2\pi}\int_{\R} \sum_{n \in \Z} \left|e^{ax} \sum_{k=1,2} \int_{-\eta_a}^{\eta_a} \tbr{\mathcal{F}_{\varepsilon^2,n}(\check{\rho}_{\kappa,\varepsilon}^*f)(\cdot,\eta),  h_k^*(0,\eta)}_\vep(x)h_k(0,\eta)(x)e^{i\varepsilon^2 n\eta }d\eta\right|^2 dx\\
\lesssim &e^{-2b_\sharp\kappa}(1+\varepsilon^2) \int_{-\eta_a}^{\eta_a} \int_{\R} |e^{ax}(\mathcal{F}_{\varepsilon^2,n}f)(x,\eta)|^2 dx d\eta \sum_{k=1,2} \sup_{|\eta|<\eta_a} \| h_k(0,\eta)\|_{H_a^1}^2\\
\lesssim &e^{-2b_\sharp\kappa}(1+\varepsilon^2)  \|f\|_{L_{a,\varepsilon}^2}^2.
\end{align*}
Thus, Lemma \ref{lem:dist-P-Ptilde}  yields the estimate
\begin{align}\label{est:lem:highfreqest:op-2}
\norm{P(\varepsilon,\eta_a)\check{\rho}_{\kappa,\varepsilon}^*}_{B(L_{a,\varepsilon}^2 )} \lesssim e^{-b_\sharp\kappa}+\varepsilon.
\end{align}

Lemma \ref{lem:PSF-L2} yields
\begin{align}\label{eq:lem:highfreqest:1}
&\mathcal{F}_x\left( \tbr{ (\mathcal{F}_{\varepsilon^2,n}f)(\cdot n,\eta), h_k^*(0,\eta)}_\vep(\cdot) h_k(0,\eta)(\cdot)e^{a\cdot}\right) (\xi) \\
=&\mathcal{F}_x\left( \frac{1}{\varepsilon} \sum_{m \in \Z}\int_{\R} (\mathcal{F}_{\varepsilon^2,n}f)(x',\eta) \cdot \overline{h_k^*(0,\eta)(x')}e^{-2\pi \varepsilon^{-1}mx' i} dx' e^{2\pi \varepsilon^{-1} m i\cdot} h_k(0,\eta)(\cdot)e^{a\cdot}\right) (\xi)\notag \\
=&   \frac{\sqrt{2\pi}}{\varepsilon} \sum_{m \in \Z} \mathcal{F}_x((\mathcal{F}_{\varepsilon^2,n}f)(\cdot,\eta) \cdot \overline{h_k^*(0,\eta)})(2\pi \varepsilon^{-1}m) \mathcal{F}_x(e^{a\cdot}h_k(0, \eta))(\xi-2\pi \varepsilon^{-1}m).\notag
\end{align}
Therefore, by Parseval's identity, Lemma \ref{lem:PSF-L2}, estimates \eqref{est:projec-1}--\eqref{est:projec-2} and equation \eqref{eq:lem:highfreqest:1}, we obtain for $\eta_a<\kappa$ 
\begin{align*}
&\|\check{\rho}_{\kappa,\varepsilon}^{*}\widetilde{P}(\varepsilon,\eta_a)f\|_{L^2_{a,\varepsilon}}^2\\
=& \varepsilon^2 \int_{-\eta_a}^{\eta_a} \int_{\R} \left| \sum_{k=1,2} \rho_{\kappa, \varepsilon}^{1,*}(\xi) \mathcal{F}_x\left(\tbr{ (\mathcal{F}_{\varepsilon^2,n}f)(\cdot ,\eta), h_k^*(0,\eta)}_\vep (\cdot) h_k(0,\eta)(\cdot)e^{a\cdot}\right) (\xi)\right|^2 d\eta d\xi\\
=&2\pi \int_{-\eta_a}^{\eta_a} \int_{\R} \left| \sum_{k=1,2} \sum_{m \in \Z} \mathcal{F}_x((\mathcal{F}_{\varepsilon^2,n}f)(\cdot,\eta) \cdot \overline{h_k^*(0,\eta)})(2\pi \varepsilon^{-1}m) (\rho_{\kappa,\varepsilon}^{1,*}\mathcal{F}_x(e^{a\cdot}h_k(0, \eta)))(\xi-2\pi \varepsilon^{-1}m)\right|^2 d\eta d\xi\\
=&  \varepsilon^2  \int_{\R} \int_{-\eta_a}^{\eta_a} \left| \sum_{k =1,2} \tbr{  (\mathcal{F}_{\varepsilon^2,n}f) (\cdot , \eta) , h_k^*(0,\eta)}_\vep (x) e^{ax} (\check{\rho}_{\kappa,\varepsilon}^{1,*} h_k(0, \eta) )(x) \right|^2 dx d\eta\\
\leq & \varepsilon^2 \sum_{k=1,2} \int_{-\eta_a}^{\eta_a} \int_0^\varepsilon \left| \tbr{\mathcal{F}_{\varepsilon^2,n}f)(\cdot, m), h_k^*(0,\eta)}_\vep (x) \right|^2 dx  \sum_{l \in \Z}  \sup_{\varepsilon l \leq  x \leq  \varepsilon ( l+1)} \left| e^{ax} (\check{\rho}_{\kappa, \varepsilon}^{1,*} h_k(0,\eta))(x) \right|^2 d\eta\\
\lesssim & (1+\varepsilon^2)^2 \|f\|_{L_{a,\varepsilon}^2}^2 \sum_{k=1,2} \sup_{|\eta|<\eta_a} \| \check{\rho}_{\kappa,\varepsilon}^{1,*} h_k(0,\eta)\|_{H_a^1}^2\\
\lesssim & (1+\varepsilon^2)^2 e^{-2b_a\kappa}  \|f\|_{L_{a,\varepsilon}^2}^2.
\end{align*}
Thus, by Lemma \ref{lem:dist-P-Ptilde}, we obtain
\begin{align}\label{est:lem:highfreqest:op-3}
\norm{\check{\rho}_{\kappa,\varepsilon}^*P(\varepsilon,\eta_a)}_{B(L_{a,\varepsilon}^2)} \lesssim e^{-b_\sharp\kappa}+\varepsilon.
\end{align}
By inequality  \eqref{ineq:expdecayofg} and Young's convolution inequality, we obtain
\begin{align*}
&\varepsilon \left(\sum_{n \in \Z} \int_{\R} \left|e^{ax}\check{\rho}_{\kappa/2,\varepsilon} (\phi_1(\check{\rho}_{\kappa,\varepsilon}^*f))(x,\varepsilon^2 n)\right|^2dx\right)^{\frac{1}{2}}\\
=&\left(\int_{\R \times \vep^{-2} \mathbb{T}}\left| \rho_{\kappa/2,\varepsilon} (\xi,\eta)\int_{\R}( \mathcal{F}_x\phi_1)(\xi-\xi')\rho_{\kappa,\varepsilon}^*(\xi',\eta) (\mathcal{F}_{\R \times \vep^2 \Z}(e^{a\cdot} f))(\xi',\eta) d\xi' \right|^2 d\xi d\eta \right)^{\frac{1}{2}}\\
\lesssim & \left(\int_{\R \times \vep^{-2}\mathbb{T}} \left( \int_{(-\infty, \xi -\kappa/2) \cup (\xi +\kappa/2, \infty)} |  (\mathcal{F}_x\phi_1)(\xi-\xi') (\mathcal{F}_{\R \times \vep^2 \Z}(e^{a \cdot} f))(\xi',\eta) | d\xi' \right)^2 d\xi d\eta\right)^{\frac{1}{2}}\\
\lesssim & e^{-b_a \kappa /2}\norm{f}_{L_{a,\varepsilon}^2}.
\end{align*}
Since 
\begin{align*}
\rho_{\kappa/2}(\xi+2\pi m \varepsilon^{-1}+ia,\eta+2\pi n \varepsilon^{-2})(|I_1(\xi+ia,\eta)|+|I_2(\xi+ia,\eta)|+|I_3(\xi+ia,\eta)|) \lesssim \varepsilon^{-2}
\end{align*}
for $m, n \in \Z$, $\kappa >1$, $\varepsilon>0$ and $\lambda' \in \C$ satisfying $\kappa^2 \ll \varepsilon^{-1}$ and $\re \lambda ' >-\frac{a}{96}$, 
we have 
\begin{align}\label{eq:lem:highfreqest-1}
\norm{\check{\rho}_{\kappa/2,\varepsilon} (\varepsilon \partial_x+c_\varepsilon^{-1}J_\varepsilon-\varepsilon^3 \lambda')^{-1}V_\varepsilon \check{\rho}_{\kappa,\varepsilon}^* }_{B(L_{a,\varepsilon}^2)} \lesssim e^{-b_a \kappa /2}+\vep^2.
\end{align}
Combining inequality \eqref{eq:lem:highfreqest-1} and Claim \ref{claim:highfreqest-1} with $\kappa/2$, we obtain 
\begin{align}\label{est:lem:highfreqest:op-4}
\norm{(\varepsilon \partial_x+c_\varepsilon^{-1}J_\varepsilon-\varepsilon^3 \lambda')^{-1}V_\varepsilon \check{\rho}_{\kappa,\varepsilon}^* }_{B(L_{a,\varepsilon}^2 )} \lesssim \varepsilon +\kappa^{-1}.
\end{align}
Estimates \eqref{lem:highfreqest-1} and \eqref{lem:highfreqest-2} follow  from inequalities \eqref{est:lem:highfreqest:op-1}, \eqref{est:lem:highfreqest:op-2},  \eqref{est:lem:highfreqest:op-3} and \eqref{est:lem:highfreqest:op-4}.

Since 
\begin{align*}
\re \left( \frac{i(\xi+ia)}{24} -\frac{(i(\xi+ia))^3}{24}-\frac{(i\eta)^2}{2i(\xi+ia)} \right) \leq - \frac{3a\xi^2+a-a^3 +24 \eta^2 }{24}
\end{align*}
for $0<a<\frac{1}{2}$, 
we have 
\begin{align*}
&\sup_{ \re \lambda' >- \frac{a}{48}}\sup_{\max\{ |\xi|^4, |\eta|\} \geq \kappa^4 } \left|  \left( \frac{i(\xi+ia)}{24} -\frac{(i(\xi+ia))^3}{24}-\frac{(i\eta)^2}{2i(\xi+ia)} -\lambda'\right)^{-1} \right|(1+|\xi|)\lesssim \kappa^{-1},\\
&\sup_{ \re \lambda' >- \frac{a}{48}}\sup_{\xi,\eta \in \R} \left|  \left( \frac{i(\xi+ia)}{24} -\frac{(i(\xi+ia))^3}{24}-\frac{(i\eta)^2}{2i(\xi+ia)} -\lambda'\right)^{-1} \right|(1+|\xi|)\lesssim 1,
\end{align*}
which yields 
\begin{align}\label{eq:lem:highfreqest-2}
 \sup_{ \re \lambda' >- \frac{a}{48}}(&\kappa \|(1-\check{\rho}^{\R^2}_{\kappa})(\mathcal{L}_{\rm KP,0}-\lambda')^{-1}\partial_x\|_{B(L^2_a(\R^2))}+ \|(\mathcal{L}_{\rm KP,0}-\lambda')^{-1}\partial_x \|_{B(L^2_a(\R^2)) } ) \lesssim 1. 
\end{align}
By \eqref{ineq:expdecayofg} and \eqref{eq:lem:highfreqest-2}, estimates \eqref{lem:highfreqest-3} and \eqref{lem:highfreqest-4} are proved by the similar proof of \eqref{lem:highfreqest-1} and \eqref{lem:highfreqest-2}.

\end{proof}

\subsection{Resolvent estimates for low-frequency part of the non-resonant modes of $B_\vep$}

In this subsection, we show the resolvent estimate for a low-frequency part of the non-resonant modes of $B_\varepsilon$.
We denote the $l\times l$ diagonal matrix with diagonal components $a_1,\dots,a_l$ by $\mbox{diag}(a_1,\dots,a_l)$.
We define 
\begin{align*}
\Pi_\varepsilon(\xi,\eta)=&\frac{1}{e^{i\varepsilon \xi}-1}
\begin{pmatrix}
1-e^{-i\varepsilon^2\eta} & e^{i\varepsilon \xi }-1 & e^{i\varepsilon \xi}-1\\
e^{-i\varepsilon \xi}-1 & e^{i\varepsilon^2 \eta}-1 & e^{i\varepsilon^2 \eta}-1\\
0 & \sqrt{\widehat{\Delta}_{\Z^2}(\varepsilon\xi,\varepsilon^2\eta)} & -\sqrt{\widehat{\Delta}_{\Z^2}(\varepsilon\xi,\varepsilon^2\eta)}
\end{pmatrix}.
\end{align*}
Then, we have
\begin{align*}
&\Pi_\varepsilon(\xi,\eta)^{-1}=\frac{e^{i\varepsilon \xi}-1}{2\widehat{\Delta}_{\Z^2}(\varepsilon\xi,\varepsilon^2\eta)}
\begin{pmatrix}
2(e^{i\varepsilon^2\eta}-1) & -2(e^{i\varepsilon\xi}-1)& 0\\
1-e^{-i\varepsilon\xi} & 1-e^{-i\varepsilon^2\eta}& \sqrt{\widehat{\Delta}_{\Z^2}(\varepsilon\xi,\varepsilon^2\eta)}\\
1-e^{-i \varepsilon \xi} & 1-e^{-i \varepsilon^2 \eta}&  -\sqrt{\widehat{\Delta}_{\Z^2}(\varepsilon\xi,\varepsilon^2\eta)}
\end{pmatrix}
\end{align*}
and
\begin{align}\label{eq:diagJhat}
\Pi_\varepsilon(\xi,\eta)^{-1}\widehat{J}_\varepsilon(\xi,\eta)\Pi_\varepsilon(\xi,\eta)=\mbox{diag}\left(0,\sqrt{\widehat{\Delta}_{\Z^2}(\varepsilon\xi,\varepsilon^2\eta)},-\sqrt{\widehat{\Delta}_{\Z^2}(\varepsilon\xi,\varepsilon^2\eta)}\right)
\end{align}
for $(\xi,\eta)\in \C^2$ with $\widehat{\Delta}_{\Z^2}(\varepsilon\xi,\varepsilon^2\eta)\neq 0$ and $\xi \neq 0$, where
\begin{align*}
\widehat{J}_\varepsilon(\xi,\eta)=
\begin{pmatrix}
0&0&e^{i\varepsilon \xi}-1\\
0&0&e^{i\varepsilon^2 \eta}-1\\
1-e^{-i\varepsilon\xi}& 1-e^{-i\varepsilon^2\eta}&0
\end{pmatrix}.
\end{align*}
To show the spectrum of the operator $(1-P(\varepsilon,\eta_a))B_{\varepsilon}$, we consider the following resolvent equation
\begin{align*}
&((1-P(\varepsilon,\eta_a))B_\varepsilon -\varepsilon^3\lambda')^{-1}
=\mathcal{R}(\varepsilon, \lambda')(\varepsilon \partial_x+c_\varepsilon^{-1}J_\varepsilon -\varepsilon^3 \lambda')^{-1},
\end{align*}
where 
\begin{align*}
\mathcal{R}(\varepsilon, \lambda')=&\mathcal{Q}(\varepsilon, \lambda')^{-1},\\
\mathcal{Q}(\varepsilon, \lambda')=&I -P(\varepsilon,\eta_a) 
+(\varepsilon\partial_x+c_\varepsilon^{-1}J_{\varepsilon}-\varepsilon^3\lambda')^{-1}\left(-\varepsilon^3 \lambda' +V_\varepsilon (I-P(\varepsilon,\eta_a))\right).
\end{align*}
We define
\begin{align*}
\widetilde{\mathcal{Q}}(\varepsilon, \lambda')=&I-\widetilde{P}(\varepsilon,\eta_a) +(\varepsilon\partial_x+c_\varepsilon^{-1}J_{\varepsilon}-\varepsilon^3\lambda')^{-1}\left(-\varepsilon^3 \lambda' +\widetilde{V}_\varepsilon(I- \widetilde{P}(\varepsilon,\eta_a))\right),
\end{align*}
where 
\begin{align*}
\widetilde{V}_\varepsilon=
\begin{pmatrix}
0&0&0\\
0&0&0\\
2\varepsilon^3\sum_{j \in \Z} \check{\rho}_{\kappa,\varepsilon,j} (\partial_x+2\pi \varepsilon^{-1} ji) \mathcal{M}_{ \phi_1}  & 0&0
\end{pmatrix}.
\end{align*}
In the following lemma, we show $\mathcal{Q}$ is a perturbation of $\widetilde{\mathcal{Q}}$.
\begin{lemma}\label{lem:estQ}
Let $a \in (0,\frac{1}{2})$.
For any $\kappa >1$ there exist $\varepsilon_\kappa, C_a''>0$ such that for $0<\varepsilon<\varepsilon_\kappa$ 
\begin{align*}
\sup_{\re \lambda'>-C_a'}\|\check{\rho}_{\kappa,\varepsilon}\mathcal{Q}(\varepsilon, \lambda')\check{\rho}_{\kappa,\varepsilon}-\check{\rho}_{\kappa,\varepsilon}\widetilde{\mathcal{Q}}(\varepsilon, \lambda')\check{\rho}_{\kappa,\varepsilon}\|_{B(L_{a,\varepsilon}^2)} \lesssim \varepsilon.
\end{align*}
\end{lemma}
\begin{proof}
By the definition of $\check{\rho}_{\kappa,\varepsilon}$, we have $\|\check{\rho}_{\kappa,\varepsilon}\|_{B(L_{a,\varepsilon}^2 )} \leq 1.$
By Lemma \ref{lem:sym:est1}, we obtain
\begin{align*}
&\sup_{\xi,\eta \in \R} \left|(i\varepsilon \xi-a+c_\varepsilon^{-1}\widehat{J}_{\varepsilon}(\xi+ai,\eta)-\varepsilon^3\lambda')^{-1}\sum_{j \in \Z} \rho_{\kappa,\varepsilon,j}(\xi,\eta)(\varepsilon^2(1-e^{-i\varepsilon(\xi+ai)})-\varepsilon^3 (i\xi-a+2\pi \varepsilon^{-1}ji )) \right|\\
=&\sup_{\xi,\eta \in \R} \left|\Pi_\varepsilon(\xi+ai,\eta) \mbox{diag}\left( \frac{1}{i\varepsilon (\xi+ai) -\varepsilon^3 \lambda'}, \frac{1}{c_\varepsilon^{-1} \lambda_{\varepsilon,+}(\xi+ai,\eta)-\varepsilon^3 \lambda'},   \frac{1}{c_\varepsilon^{-1} \lambda_{\varepsilon,-}(\xi+ai,\eta)-\varepsilon^3 \lambda'}\right)  \right. \\
&\left. \times \Pi_\varepsilon(\xi+ai,\eta)^{-1} \sum_{j \in \Z} \rho_{\kappa,\varepsilon,j}(\xi,\eta)(\varepsilon^2(1-e^{-i\varepsilon(\xi+ai)})-\varepsilon^3 (i\xi-a+2\pi \varepsilon^{-1}ji ))\right|\lesssim \varepsilon
\end{align*}
for $\kappa \varepsilon <\delta_4$ and $\re \lambda' > - \frac{a^3}{96}$.
Therefore, Proposition \ref{prop:existence_SW} yields 
\begin{align}\label{eq:lem:estQ-1}
&\|  (\varepsilon\partial_x+c_\varepsilon^{-1}J_{\varepsilon}-\varepsilon^3\lambda')^{-1} (V_\vep-\widetilde{V}_\vep) \|_{B(L_{a,\varepsilon}^2)}\\
\leq &\left\|(\varepsilon\partial_x+c_\varepsilon^{-1}J_{\varepsilon}-\varepsilon^3\lambda')^{-1}\left(\check{\rho}_{\kappa,\varepsilon} (1-e^{-i\varepsilon\xi}) \mathcal{M}_{(V''(\theta_\vep)-1)}-2\varepsilon^3 \sum_{j \in \Z} \check{\rho}_{\kappa, \varepsilon,j}(\partial_x +2\pi \varepsilon^{-1}ji)\mathcal{M}_{\phi_1} \right) \right\|_{B(L_{a,\varepsilon}^2)}\notag \\
\lesssim & \varepsilon \notag
\end{align}
for $\kappa \varepsilon <\delta_4$ and $\re \lambda' > - \frac{a^3}{96}$.
 By Lemma \ref{lem:dist-P-Ptilde} and estimate \eqref{eq:lem:estQ-1}, we obtain the conclusion.
\end{proof}
In the following lemma, we show the estimate for low-frequency part of the resolvent $\mathcal{R}(\varepsilon, \lambda')$.
\begin{lemma}\label{lem:lowfreqest}
Let $a \in (0,\frac{1}{2})$.
For any $\kappa >1$ there exist $\varepsilon_\kappa', C_a''', C_\kappa>0$ such that for $0<\varepsilon<\varepsilon_\kappa'$
\begin{align}\label{est:lem:lowfreqest}
&\sup_{\re \lambda'>-C_a'''} \left\|\check{\rho}_{\kappa,\varepsilon}\widetilde{\mathcal{Q}}(\varepsilon, \lambda')\check{\rho}_{\kappa,\varepsilon}-\sum_{j \in \Z} \mathcal{M}_{-j}\check{\rho}_{\kappa} \Pi_0 \mathcal{I}_{2} L(\lambda'-2\pi \varepsilon^{-3}ji) \mathcal{I}_{1}\Pi_0^{-1} \check{\rho}_{\kappa}\mathcal{M}_j \right\|_{B(L_{a,\varepsilon}^2)} \\
\lesssim & C_\kappa \varepsilon+\kappa^{-1}, \notag
\end{align}
where $\mathcal{M}_j=e^{2\pi \varepsilon^{-1}j x i}$, 
$\mathcal{I}_1: L_a^2(\RZe) \to L_a^2(\R^2)$ is defined by 
\begin{align*}
(\mathcal{I}_1f)(x,y)=
\frac{1}{\sqrt{2\pi}} \int_{-\pi \varepsilon^{-2}}^{\pi \varepsilon^{-2}} \mathcal{F}_{\varepsilon^2, n}(f)(x,\eta) e^{i\eta y}d\eta,
\end{align*}
$\mathcal{I}_2:  L_a^2(\R^2) \to L_a^2(\RZe) $ is defined by 
\begin{align*}
(\mathcal{I}_2f)(x,\varepsilon^2 n)=\frac{1}{\sqrt{2\pi}} \int_{-\pi \varepsilon^{-2}}^{\pi \varepsilon^{-2}} \mathcal{F}_{y}(f)(x,\eta) e^{i\eta \varepsilon^2 n}d\eta,
\end{align*}
\begin{align*}
L(\lambda) =
\begin{pmatrix}
1&0&0\\
0& (\mathcal{L}_{\rm KP, 0}-\lambda)^{-1}(\mathcal{L}_{\rm KP}(1-P_{\rm KP}(\eta_a))-\lambda)& -(\mathcal{L}_{\rm KP, 0}-\lambda)^{-1}\partial_x \mathcal{M}_{ \phi_1}\\
0&0&1
\end{pmatrix}
\end{align*}
and
\[\Pi_0=
\begin{pmatrix}
0&1&1\\
-1&0&0\\
0&-1&1
\end{pmatrix},\quad \Pi_0^{-1}=\frac{1}{2}
\begin{pmatrix}
0&-2&0\\
1&0&-1\\
1&0&1
\end{pmatrix}.
\]
\end{lemma}
\begin{proof}
By the definition of $\widetilde{\mathcal{Q}}(\varepsilon, \lambda')$, we have
\begin{align}
&\check{\rho}_{\kappa,\varepsilon}\widetilde{\mathcal{Q}}(\varepsilon, \lambda')\check{\rho}_{\kappa,\varepsilon}\label{eq:lem:lowfreqest-5}\\
=&\sum_{j \in \Z} \check{\rho}_{\kappa,\varepsilon,j}\widetilde{\mathcal{Q}}(\varepsilon, \lambda') \check{\rho}_{\kappa,\varepsilon,j}+\sum_{j,l \in \Z, j\neq l}\check{\rho}_{\kappa,\varepsilon,j}\widetilde{\mathcal{Q}}(\varepsilon, \lambda')\check{\rho}_{\kappa,\varepsilon,l} \notag\\
=&\sum_{j \in \Z} \check{\rho}_{\kappa,\varepsilon,j}\widetilde{\mathcal{Q}}(\varepsilon, \lambda') \check{\rho}_{\kappa,\varepsilon,j} \notag\\
&+\varepsilon^3 (\varepsilon\partial_x+c_\varepsilon^{-1}J_{\varepsilon}-\varepsilon^3\lambda')^{-1}\sum_{j,l \in \Z, j\neq l} \check{\rho}_{\kappa,\varepsilon,j} \frac{1}{\varepsilon^3}\widetilde{V}_\varepsilon   \check{\rho}_{\kappa,\varepsilon,l} \notag \\
&-\varepsilon^3 (\varepsilon\partial_x+c_\varepsilon^{-1}J_{\varepsilon}-\varepsilon^3\lambda')^{-1} \sum_{j,l \in \Z, j\neq l}  \check{\rho}_{\kappa,\varepsilon,j} \left( \lambda'+\frac{1}{\varepsilon^3}\widetilde{V}_\varepsilon  \right)\widetilde{P}(\varepsilon,\eta_a) \check{\rho}_{\kappa,\varepsilon,l} \notag \\
&- \sum_{j,l \in \Z, j\neq l} \check{\rho}_{\kappa,\varepsilon,j}\widetilde{P}(\varepsilon, \eta_a)  \check{\rho}_{\kappa,\varepsilon,l}.
 \notag
\end{align}

Firstly, we derive estimates for the error term $\sum_{j,l \in \Z, j\neq l}\check{\rho}_{\kappa,\varepsilon,j}\widetilde{\mathcal{Q}}(\varepsilon, \lambda')\check{\rho}_{\kappa,\varepsilon,l}$.
By the Plancherel theorem and estimate \eqref{ineq:expdecayofg}, we obtain
\begin{align}
& \left\| \sum_{j,l \in \Z, j \neq l} \check{\rho}_{\kappa,\varepsilon,j}\mathcal{M}_{\phi_1} \check{\rho}_{\kappa,\varepsilon,l}f\right\| _{L_{a,\varepsilon}^2}^2\label{est:LF-1}\\
=& \int_{\R \times \vep^{-2}\mathbb{T}}\left| \sum_{j,l \in \Z, j \neq l} \rho_{\kappa}(\xi+2\pi \varepsilon ^{-1}j,\eta) \int_{\R} \mathcal{F}_x(\phi_1)(\xi-\xi')\rho_{\kappa}(\xi'+2\pi\varepsilon^{-1}l,\eta) \mathcal{F}_{\R \times \varepsilon^2 \Z}(e^{a\cdot}f)(\xi',\eta)d\xi'\right|^2 d\xi d\eta\notag\\
\leq & \int_{\R \times \vep^{-2}\mathbb{T}}\left( \int_{\{|\xi-\xi'|\geq 2\pi \varepsilon^{-1}-2\kappa\}}|\mathcal{F}_x(\phi_1)(\xi-\xi')\mathcal{F}_{\R \times \varepsilon^2 \Z}(e^{a\cdot}f)(\xi',\eta)| d\xi'\right)^2 d\xi d\eta\notag \\
\lesssim& e^{-2b_\sharp(2\pi \varepsilon^{-1}-2\kappa)}\|f\|_{L_{a,\varepsilon}^2}^2.\notag
\end{align}
Combining Lemma \ref{lem:sym:est1}, \ref{lem:sym:est2} and equation \eqref{eq:diagJhat}, we obtain there exists $C(a) >0$ such that 
\begin{align}\label{est:lowfreq-Je}
\sup_{\Re \lambda' >-C(a)} \|(\varepsilon \partial_x +c_\varepsilon^{-1}J_\varepsilon -\varepsilon \lambda')^{-1} \|_{B(L^2_{a,\varepsilon})} \lesssim \varepsilon^{-3}.
\end{align}
By the inequalities
\begin{align}\label{est:lowfreq-tildeV}
\sup_{\xi,\eta \in \R}\left|\sum_{j \in \Z} \rho_{\kappa,\varepsilon,j}(\xi,\eta)(i\xi+2\pi \varepsilon^{-1}ji)\right|\leq \kappa,
\end{align}
\eqref{est:LF-1} and \eqref{est:lowfreq-Je}, we have 
\begin{align}\label{lem:est:lowfreqest-V}
\left\| \varepsilon^3 (\varepsilon\partial_x+c_\varepsilon^{-1}J_{\varepsilon}-\varepsilon^3\lambda')^{-1}\sum_{j,l \in \Z, j \neq l} \check{\rho}_{\kappa,\varepsilon,j}\frac{1}{\varepsilon^3}\widetilde{V}_\varepsilon \check{\rho}_{\kappa,\varepsilon,l}f\right\| _{L_{a,\varepsilon}^2}
\lesssim \kappa e^{-b_\sharp\varepsilon^{-1}}\|f\|_{L_{a,\varepsilon}^2}
\end{align}
for $\kappa \ll \varepsilon^{-1}$ and $\lambda' \in \C$ satisfying $\re \lambda' >- C(a)$.

We define
\begin{align*}
\rho_{\kappa}^1(\xi)=\rho_{\kappa}(\xi,0),\quad \rho^1_{\kappa,\vep,l}(\xi)=\rho_{\kappa,\vep,l}(\xi,0), \quad  \rho^1_{\kappa,\vep}(\xi)=\rho_{\kappa,\vep}(\xi,0).
\end{align*}
For a function  $f $ in a function space $\mathcal{X}$, we denote the norm of $f$ with respect to  the variable $x$ by $\norm{f(x)}_{\mathcal{X}_x}$.
For a function $f \in L^2(\RZe)$, we denote $\mathcal{F}_{\RZe}(f)$ by $\mathcal{F}_{(\RZe)_{x,n}}(f(x,n))$.
By Lemma \ref{lem:PSF-L2}, we obtain
\begin{align*}
& \left\| \sum_{j,l \in \Z, j \neq l} \check{\rho}_{\kappa,\varepsilon,j}\widetilde{P}(\varepsilon,\eta_a) \check{\rho}_{\kappa,\varepsilon,l}f\right\| _{L_{a,\varepsilon}^2}^2\\
=&\frac{\varepsilon^2}{2\pi}\left\| \sum_{k=1,2}\sum_{j,l \in \Z, j\neq l} \rho_{\kappa,\varepsilon,j}   \right.\\
& \left. \mathcal{F}_{(\R\times \varepsilon^2 \Z)_{x,n}}\left( \int_{-\eta_a}^{\eta_a}e^{ax} \tbr{ \mathcal{F}_{\varepsilon^2,n}(\check{\rho}_{\kappa,\varepsilon,l}f)(\cdot,\eta) , h_k^*(0,\eta)}_\vep (x)h_k(0,\eta)(x)e^{i\varepsilon^2 n \eta}d\eta \right)\right\|_{L^2(\R\times \vep^{-2}\mathbb{T})}^2\\
=&\varepsilon^2\left\|  \sum_{k=1,2}  \sum_{j,l \in \Z, j\neq l} \rho_{\kappa,\varepsilon,j} \mathcal{F}_{x}\left( 1_{(-\eta_a,\eta_a)}\tbr{ \mathcal{F}_{\varepsilon^2,n}(\check{\rho}_{\kappa,\varepsilon,l}f)(\cdot,\eta) , h_k^*(0,\eta)}_\vep(x)e^{a\cdot} h_k(0,\eta)\right)(\xi)\right\|_{(L^2(\R\times \vep^{-2}\mathbb{T}))_{\xi,\eta}}^2\\
=&\left\|\sum_{k=1,2}  \sum_{j,l \in \Z, j\neq l} \rho_{\kappa,\varepsilon,j}   1_{(-\eta_a,\eta_a)} \mathcal{F}_{x}\left(\sum_{m \in \Z}\int_{\R} \mathcal{F}_{\varepsilon^2,n}(f)(x',\eta) \overline{ (\check{\rho}_{\kappa,\varepsilon,l}^1)^*(h_k^*(0,\eta)(x')e^{2\pi \varepsilon^{-1}m x'i})}dx' \right. \right. \\
& \left. \left. \times e^{2\pi \varepsilon^{-1}mi \cdot} e^{a\cdot} h_k(0,\eta)(\xi)\right)\right\|_{(L^2(\R\times \vep^{-2}\mathbb{T}))_{\xi,\eta}}^2\\
=&2\pi \left\|  \sum_{k=1,2} \sum_{m \in \Z} \sum_{j,l \in \Z, j\neq l} \rho_{\kappa,\varepsilon,j} 1_{(-\eta_a,\eta_a)} \mathcal{F}_{x}\left(\mathcal{F}_{\varepsilon^2,n}(f)(\cdot,\eta) \overline{ (\check{\rho}_{\kappa,\varepsilon,l+m}^1)^*h_k^*(0,\eta)}\right) (2\pi \varepsilon^{-1}m) \right. \\
&\left. \times \mathcal{F}_x( e^{a\cdot} h_k(0,\eta))(\xi-2\pi \varepsilon^{-1} m)\right\|_{(L^2(\R\times \vep^{-2}\mathbb{T}))_{\xi,\eta}}^2\\
\leq &2\pi \sum_{k=1,2}(I_{k,1}+I_{k,2}+I_{k,3}), 
\end{align*}
where
\begin{align*}
I_{k,1}=&\left\| \sum_{m \in \Z} \sum_{l\in \Z, l\neq m}  1_{(-\eta_a,\eta_a)} \mathcal{F}_{x}\left(\mathcal{F}_{\varepsilon^2,n}(f)(\cdot,\eta) \overline{ (\check{\rho}_{\kappa,\varepsilon,-l+m}^1)^*h_k^*(0,\eta)}\right) (2\pi \varepsilon^{-1}m) \right. \\
&\left. \times  \mathcal{F}_x( e^{a\cdot}\check{\rho}_{\kappa}  h_k(0,\eta))(\xi-2\pi \varepsilon^{-1} m)\right\|_{(L^2(\R\times \vep^{-2}\mathbb{T}))_{\xi,\eta}}^2,\\
I_{k,2}=&\left\| \sum_{m \in \Z} \sum_{l \in \Z} \sum_{j\in \Z, j\neq m}  1_{(-\eta_a,\eta_a)}\mathcal{F}_{x}\left(\mathcal{F}_{\varepsilon^2,n}(f)(\cdot,\eta) \overline{ (\check{\rho}_{\kappa,\varepsilon,-l+m}^1)^*h_k^*(0,\eta)}\right) (2\pi \varepsilon^{-1}m) \right.\\
&\left. \times  \rho_{\kappa}^1(\xi-2\pi \varepsilon^{-1}j)\mathcal{F}_x( e^{a\cdot} h_k(0,\eta))(\xi-2\pi \varepsilon^{-1} m)\right\|_{(L^2(\R\times \vep^{-2}\mathbb{T}))_{\xi,\eta}}^2,\\
I_{k,3}=&\left\|\sum_{m \in \Z}  \sum_{j\in \Z, j\neq m}  1_{(-\eta_a,\eta_a)}\mathcal{F}_{x}\left(\mathcal{F}_{\varepsilon^2,n}(f)(\cdot,\eta) \overline{ (\check{\rho}_{\kappa,\varepsilon,-j+m}^1)^*h_k^*(0,\eta)}\right) (2\pi \varepsilon^{-1}m) \right.\\
&\left. \times  \rho_{\kappa}^1(\xi-2\pi \varepsilon^{-1}j) \mathcal{F}_x( e^{a\cdot} h_k(0,\eta))(\xi-2\pi \varepsilon^{-1} m) \right\|_{(L^2(\R\times \vep^{-2}\mathbb{T}))_{\xi,\eta}}^2
\end{align*}
for $k \in \{1,2\}$.
Since
\begin{align*}
&\sum_{m \in \Z} \left| \mathcal{F}_x\left( \mathcal{F}_{\varepsilon^2,n}(f)(\cdot,\eta) \overline{\left( \sum_{l \in \Z, l\neq m} \check{\rho}_{\kappa, \varepsilon, -l+m}^1  \right)^* h_k^*(0, \eta)}  \right)(2\pi \varepsilon^{-1} m) \right|^2\\
=& \sum_{m \in \Z} \left| \frac{1}{\sqrt{2\pi}}\int_\R \mathcal{F}_{\R \times \varepsilon^2 \Z}(e^{a\cdot} f)(\xi,\eta)  \sum_{l \in \Z, l\neq m} \rho_{\kappa}^1(\xi -2\pi \varepsilon^{-1}l)  \overline{ \mathcal{F}_x\left( e^{-a\cdot} h_k^*(0, \eta)\right) (\xi- 2\pi \varepsilon^{-1} m)} d\xi \right|^2\\
\leq & \frac{1}{2\pi} \sum_{m \in \Z} \left( \int_{\R} |\mathcal{F}_{\R\times \varepsilon^2 \Z }(e^{a\cdot}f)(\xi,\eta)|^2 \tbr{\xi-2\pi \varepsilon^{-1} m}^{-2} d\xi \right) \\
& \times \left( \int_{\R} \tbr{\xi -2\pi \varepsilon^{-1}m}^2 \left( \sum_{l \in \Z, l\neq m} \rho_{\kappa}^1 (\xi-2\pi \varepsilon^{-1} l)\right)^2 |\mathcal{F}_{\R} (e^{-a \cdot}h_k(\varepsilon,\eta))(\xi-2\pi \varepsilon^{-1} m)|^2 d\xi \right)\\
\lesssim & \left( \int_{\R} |\mathcal{F}_{\R\times \varepsilon^2 \Z} (e^{a\cdot}f)(\xi,\eta)|^2 d\xi\right)\left( \sup_{ \xi' \in \R} \sum_{m \in \Z} \tbr{\xi'-2\pi \varepsilon^{-1}m}^{-2} \int_{(-\infty, -\pi \varepsilon^{-1}  +\kappa) \cup (\pi \varepsilon^{-1} -\kappa, \infty)} \tbr{\xi}^2 e^{-2b_\sharp|\xi|}d\xi\right)\\
\lesssim & \tbr{\pi \varepsilon^{-1}-\kappa}^2 e^{-2b_\sharp(\pi\varepsilon^{-1}-\kappa)}\int_{\R} |\mathcal{F}_{\R\times \varepsilon^2 \Z} (e^{a\cdot}f)(\xi,\eta)|^2 d\xi,
\end{align*}
we have the following estimate of $I_{k,1}$:
\begin{align*}
I_{k,1}\leq & \int_{-\eta_a}^{\eta_a} \sum_{ m \in \Z}\left| \mathcal{F}_x\left( \mathcal{F}_{\varepsilon^2,n}(f)(\cdot,\eta) \overline{\left( \sum_{l \in \Z, l\neq m} \check{\rho}_{\kappa, \varepsilon, -l+m}^1  \right)^* h_k^*(0, \eta)}  \right)(2\pi \varepsilon^{-1} m) \right|^2\int_{\R} \tbr{\xi-2\pi \varepsilon^{-1}m}^{-2} d\xi \\
& \times \sup_{\xi' \in \R} \left( \sum_{j \in \Z} \tbr{\xi' -2\pi \varepsilon^{-1} j}^2 |\mathcal{F}_x(e^{a\cdot} \check{\rho}_{\kappa}^1 h_k(0,\eta))(\xi'-2\pi \varepsilon^{-1}j)|^2 \right) d\eta \\
\lesssim & \int_{-\eta_a}^{\eta_a} \tbr{\pi \varepsilon^{-1}-\kappa}^2 e^{-2b_\sharp(\pi\varepsilon^{-1}-\kappa)}\int_{\R} |\mathcal{F}_{\R\times \varepsilon^2 \Z} (e^{a\cdot}f)(\xi,\eta)|^2 d\xi d\eta\\
\lesssim &  \tbr{\pi \varepsilon^{-1}-\kappa}^2 e^{-2b_\sharp(\pi\varepsilon^{-1}-\kappa)} \|f\|_{L_{a,\varepsilon}^2}^2.
\end{align*}
Lemma \ref{lem:PSF-L2} yields
\begin{align}\label{est:LF-2}
&\sum_{m \in \Z} |\mathcal{F}_x(\mathcal{F}_{\varepsilon^2,n}(f)(\cdot,\eta) \overline{(\check{\rho}_{\kappa,\varepsilon}^1)^*h_k^*(0,\eta)})(2\pi \varepsilon^{-1}m)|^2
= \frac{\varepsilon}{2\pi} \int_0^\varepsilon \left| \tbr{\mathcal{F}_{\varepsilon^2,n}(f) (\cdot, \eta), (\check{\rho}_{\kappa,\varepsilon}^1)^* h_k^*(0,\eta)}_\vep(x)\right|^2dx.
\end{align}
Applying \eqref{est:LF-2}, we obtain the estimate of $I_{k,2}$:
\begin{align*}
I_{k,2}
\leq & \int_{\R}\int_{-\eta_a}^{\eta_a} \sum_{m \in \Z} | \mathcal{F}_x(\mathcal{F}_{\varepsilon^2,n}(f)(\cdot,\eta) \overline{(\check{\rho}_{\kappa,\varepsilon}^1)^*h_k^*(0,\eta)})(2\pi \varepsilon^{-1}m)|^2 \tbr{\xi-2\pi\varepsilon^{-1} m}^{-2}  \\
& \times \sum_{m_1 \in \Z} \tbr{\xi-2\pi \varepsilon^{-1} m_1}^{2}\left| \sum_{j\in \Z, j \neq m_1}\rho_{\kappa}(\xi-2\pi \varepsilon^{-1} j,\eta) \mathcal{F}_x(e^{a\cdot}h_k(0,\eta))(\xi-2\pi\varepsilon^{-1} m_1)\right|^2 d\xi d\eta\\
\leq &\frac{\varepsilon}{2\pi} \int_{-\eta_a}^{\eta_a} \int_0^\varepsilon \left| \tbr{\mathcal{F}_{\varepsilon^2,n}(f) (\cdot, \eta), (\check{\rho}_{\kappa,\varepsilon}^1)^* h_k^*(0,\eta)}_\vep(x)\right|^2dx d\eta \int_\R \tbr{\xi}^{-2} d\xi \\
& \times \sup_{\xi' \in \R, \eta' \in (-\eta_a,\eta_a)} \sum_{m_1 \in \Z} \tbr{\xi'-2\pi \varepsilon^{-1} l}^{2}\left| \sum_{j\in \Z, j \neq m_1}\rho_{\kappa}(\xi'-2\pi \varepsilon^{-1} j,\eta') \mathcal{F}_x(e^{a\cdot}h_k(0,\eta'))(\xi'-2\pi\varepsilon^{-1} m_1)\right|^2\\
\lesssim & (1+\varepsilon^2)\|f\|_{L_{a,\varepsilon}^2}^2\sup_{\xi' \in (-\kappa,\kappa)} \sum_{m_1 \in \Z\setminus\{0\}} \tbr{\xi'-2\pi \varepsilon^{-1} m_1}^2 e^{-2b_\sharp|\xi'-2\pi \varepsilon^{-1} m_1|}\\
\lesssim &\tbr{\pi \varepsilon^{-1}-\kappa}e^{-2b_\sharp(\pi \varepsilon^{-1}-\kappa)}(1+\varepsilon^2) \|f\|_{L_{a,\varepsilon}^2}^2.
\end{align*}
Since 
\begin{align*}
&\sum_{m \in \Z} \sum_{j \in \Z,j\neq m} \left( \int_{2\pi \varepsilon^{-1} j-\kappa}^{2\pi \varepsilon^{-1} j+\kappa} |\mathcal{F}_{\R\times \varepsilon^2 \Z} (e^{a\cdot}f)(\xi,\eta)|e^{-b_\sharp|\xi -2\pi \varepsilon^{-1} m|} d\xi \right)^2
\\
\leq &  \left( \int_{\R} |\mathcal{F}_{\R\times \varepsilon^2 \Z} (e^{a\cdot}f)(\xi,\eta)|^2 d\xi \right)\sup_{j \in \Z} \left( \sum_{m \in \Z,j\neq m}  \int_{2\pi \varepsilon^{-1} j-\kappa}^{2\pi \varepsilon^{-1} j+\kappa}  e^{-2b_\sharp|\xi -2\pi \varepsilon^{-1} m|} d\xi\right)\notag\\
 \lesssim & e^{-2b_\sharp|2\pi\varepsilon^{-1} -\kappa|} \int_{\R} |\mathcal{F}_{\R\times \varepsilon^2 \Z} (e^{a\cdot}f)(\xi,\eta)|^2 d\xi, \notag
\end{align*}
we obtain 
\begin{align*}
I_{k,3}\leq &\int_{\R} \int_{-\eta_a}^{\eta_a} \left( \sum_{m \in \Z} \sup_{j' \in \Z, j'\neq m} \left|\mathcal{F}_{x}\left(\mathcal{F}_{\varepsilon^2, n}(f)(\cdot,\eta) \overline{(\check{\rho}^1_{\kappa,\varepsilon,-j'+m})^* h_k^*(0,\eta)}\right)(2\pi \varepsilon^{-1} m) \right| ^2\tbr{\xi-2\pi\varepsilon^{-1} m}^{-2} \right)\\
& \times \sum_{l \in \Z} \tbr{\xi-2\pi \varepsilon^{-1}l}^2 \left( \sum_{j \in \Z, j \neq l}\rho_{\kappa}(\xi-2\pi \varepsilon^{-1}j,\eta)|\mathcal{F}_x(e^{a\cdot}h_k(0,\eta))(\xi-2\pi \varepsilon^{-1}l)|\right)^2 d\xi d\eta\\
\leq & \int_{-\eta_a}^{\eta_a} \sum_{m \in \Z} \sum_{j' \in \Z, j'\neq m} |\mathcal{F}_{x}(\mathcal{F}_{\varepsilon^2, n}(f)(\cdot,\eta) \overline{(\check{\rho}^1_{\kappa,\varepsilon,-j'+m})^* h_k^*(0,\eta)})(2\pi \varepsilon^{-1} m) | ^2 \int_{\R} \tbr{\xi-2\pi \varepsilon^{-1}m}^{-2}d\xi\\
& \times \sup_{ \xi' \in \R}  \sum_{l \in \Z} \tbr{\xi'-2\pi \varepsilon^{-1}l}^2 \left( \sum_{j \in \Z, j \neq l}\rho_{\kappa}(\xi'-2\pi \varepsilon^{-1}j,\eta)|\mathcal{F}_x(e^{a\cdot}h_k(0,\eta))(\xi'-2\pi \varepsilon^{-1}l)|\right)^2 d\eta\\
\lesssim & \tbr{\pi \varepsilon^{-1}-\kappa}^2 e^{-4b_\sharp|\pi \varepsilon^{-1}-\kappa|}\|f\|_{L_{a,\varepsilon}^2}^2.
\end{align*}
Therefore, the estimates for $I_{k,j}$ yield 
\begin{align}\label{lem:est:lowfreqest-P}
\left\|\sum_{j,l \in \Z, j\neq l} \check{\rho}_{\kappa,\varepsilon,j} \widetilde{P}(\varepsilon,\eta_a) \check{\rho}_{\kappa,\varepsilon,l} f \right\|_{L_{a,\varepsilon}^2} \lesssim e^{-b_\sharp\varepsilon^{-1}} \|f\|_{L_{a,\varepsilon}^2}
\end{align}
for $\kappa \ll \varepsilon^{-1}$ and $\lambda' \in \C$ satisfying $\re \lambda' >- C(a)$.
Switching $h_k(0,\eta)$ and $\sum_{j\in \Z} \check{\rho}_{\kappa,\varepsilon,j}(\partial_x +2\pi \varepsilon^{-1} ji ) \mathcal{M}_{ \phi_1} h_k(0,\eta)$ in the proof of estimate \eqref{lem:est:lowfreqest-P}, by estimates \eqref{est:lowfreq-Je} and \eqref{est:lowfreq-tildeV} we obtain
\begin{align}\label{lem:est:lowfreqest-VP} 
\left\| \varepsilon^3 (\varepsilon \partial_x +c_\varepsilon^{-1}J_\varepsilon -\varepsilon \lambda')^{-1}\sum_{j,l \in \Z, j\neq l} \check{\rho}_{\kappa,\varepsilon,j}\frac{1}{\varepsilon^3}\widetilde{V}_\varepsilon \widetilde{P}(\varepsilon,\eta_a) \check{\rho}_{\kappa,\varepsilon,l} f \right\|_{L_{a,\varepsilon}^2} \lesssim \kappa e^{-b_\sharp\varepsilon^{-1}} \|f\|_{L_{a,\varepsilon}^2}
\end{align}
for $\kappa \ll \varepsilon^{-1}$ and $\lambda' \in \C$ satisfying $\re \lambda' >- C(a)$.
Combining estimates \eqref{est:lowfreq-Je}, \eqref{lem:est:lowfreqest-V}, \eqref{lem:est:lowfreqest-P} and \eqref{lem:est:lowfreqest-VP}, we have
\begin{align}\label{lem:est:lowfreqest-error}
\left\| \sum_{j,l \in \Z, j\neq l} \check{\rho}_{\kappa,\varepsilon,j}\widetilde{\mathcal{Q}}(\varepsilon,\lambda')\check{\rho}_{\kappa,\varepsilon,l}\right\|_{B(L_{a,\varepsilon}^2)}\lesssim e^{-b_\sharp\varepsilon^{-1}}
\end{align}
for $\kappa \ll \varepsilon^{-1}$ and $\lambda' \in \C$ satisfying $\re \lambda' >- C(a)$.

Secondly, we derive estimates for the main term $\sum_{j \in \Z} \check{\rho}_{\kappa,\varepsilon,j} \widetilde{\mathcal{Q}}(\varepsilon,\lambda') \check{\rho}_{\kappa,\varepsilon,j}$.
By the definitions of $\widetilde{P}(\varepsilon,\eta_a)$, $\rho_{\kappa}$ and $\rho_{\kappa,\varepsilon,j}$, we have
\begin{align}
&\mathcal{M}_j \widetilde{P}(\varepsilon,\eta_a) = \widetilde{P}(\varepsilon,\eta_a)\mathcal{M}_j\label{eq:lem:lowfreqest-0},\\
&\mathcal{M}_j\check{\rho}_{\kappa}=\check{\rho}_{\kappa,\varepsilon, -j}\mathcal{M}_j\label{eq:lem:lowfreqest-01}.
\end{align}
Let 
\begin{align*}
\lambda'_j=&\lambda'-2\pi \varepsilon^{-3}ji.
\end{align*}
By \eqref{eq:diagJhat}, \eqref{eq:lem:lowfreqest-0} and \eqref{eq:lem:lowfreqest-01}, and the definition of $\widetilde{\mathcal{Q}}(\varepsilon, \lambda')$, we have 
\begin{align*}
 &\check{\rho}_{\kappa,\varepsilon,j} \widetilde{\mathcal{Q}}(\varepsilon,\lambda') \check{\rho}_{\kappa,\varepsilon,j}
\\
=& \mathcal{M}_{-j}\check{\rho}_{\kappa} \check{\Pi}_\varepsilon  \biggl\{1+\mbox{diag}\left((\varepsilon^{-2} \partial_x - \lambda_j')^{-1}, \left( \frac{\check{\lambda}_{\varepsilon,+}}{\varepsilon^3 c_\varepsilon}-\lambda_j' \right)^{-1}, \left( \frac{\check{\lambda}_{\varepsilon,-}}{\varepsilon^3 c_\varepsilon}-\lambda_j' \right)^{-1} \right)\check{\Pi}_\varepsilon^{-1} \frac{1}{\varepsilon^3}\widetilde{V}_\varepsilon \check{\Pi}_\varepsilon \notag \\
&-\mbox{diag}\left((\varepsilon^{-2} \partial_x - \lambda_j')^{-1}, \left( \frac{\check{\lambda}_{\varepsilon,+}}{\varepsilon^3 c_\varepsilon}-\lambda_j' \right)^{-1}, \left( \frac{\check{\lambda}_{\varepsilon,-}}{\varepsilon^3 c_\varepsilon}-\lambda_j' \right)^{-1} \right)\check{\Pi}_\varepsilon^{-1}\left( \lambda_j'+\frac{1}{\varepsilon^3}\widetilde{V}_\varepsilon  \right)\widetilde{P}(\varepsilon,\eta_a)\check{\Pi}_\varepsilon \notag \\
&-\check{\Pi}_\varepsilon^{-1}\widetilde{P}(\varepsilon, \eta_a)  \check{\Pi}_\varepsilon\biggr\}
\check{\Pi}_\varepsilon^{-1}\check{\rho}_{\kappa}\mathcal{M}_{j} \notag
\end{align*}
as operators on $L_{a,\varepsilon}^2$ for $ j\in \Z$ and $0<\varepsilon <\varepsilon_\kappa$.
Since
\[
h_k(0,\eta)=
\begin{pmatrix}
g_k(\eta, \cdot)\\
0\\
-g_k(\eta,\cdot)
\end{pmatrix}, \quad
h_k^*(0,\eta)=\frac{1}{2}
\begin{pmatrix}
g_k^*(\eta,\cdot)\\
0\\
-g_k^*(\eta,\cdot)
\end{pmatrix}
\]
for $k \in \{1,2\}$, 
we have
\begin{align}\label{eq:LFE-2}
&(\check{\rho}_\kappa \Pi_0^{-1}\widetilde{P}(\varepsilon,\eta_a)\Pi_0f)(x,\vep^2n)\\
=&\frac{1}{\sqrt{2\pi}}\sum_{k=1,2}\sum_{j \in \Z} \int_{-\eta_a}^{\eta_a}\int_{\R}(\mathcal{F}_{\varepsilon^2,n}f_2)(x',\eta)\overline{\mathcal{M}_{j}g_k^*(\eta,x')}dx'
\begin{pmatrix}
0\\
\check{\rho}_\kappa \mathcal{M}_j g_k(\eta,x)\\
0
\end{pmatrix}
e^{i\vep^2 n\eta} d\eta\notag \\
=&
\begin{pmatrix}
0&0&0\\
0&\check{\rho}_\kappa \mathcal{I}_2P_{\rm KP}(\eta_a)&0\\
0&0&0
\end{pmatrix}
\mathcal{I}_1f (x,\vep^2 n)
+\sum_{j \in \Z\setminus\{0\} } 
\begin{pmatrix}
0&0&0\\
0&\check{\rho}_\kappa \mathcal{M}_j \mathcal{I}_2 P_{\rm KP}(\eta_a)&0\\
0&0&0
\end{pmatrix}
\mathcal{M}_{-j}\mathcal{I}_1f(x,\vep^2 n)
\notag
\end{align}
for $f={}^t\!(f_1,f_2,f_3) \in (L_a^2(\RZe))^3$.
By Lemma \ref{lem:PSF-L2} and inequality \eqref{ineq:expdecayofg}, we obtain
\begin{align}\label{eq:LFE-3}
&\left\|\sum_{j \in \Z \setminus\{0\}}\check{\rho}_\kappa \mathcal{M}_j \mathcal{I}_2 P_{\rm KP}(\eta_a) \mathcal{M}_{-j}\mathcal{I}_1f_2\right\|_{L^2_{a,\varepsilon}}^2\\
=&\frac{1}{2\pi}\int_{-\kappa}^\kappa \int_{-\eta_a}^{\eta_a} \left| \sum_{k=1,2} \sum_{ j \in \Z\setminus\{0\}} \int_{\R} (\mathcal{F}_{\varepsilon^2,n}f_2)(x',\eta) \overline{\mathcal{M}_j g_k^*(\eta,x')}dx' \mathcal{F}_x (e^{ax}g_k(\eta,x))(\xi-2\pi \varepsilon^{-1}j) \right|^2 d\xi d\eta \notag\\
\lesssim & \sum_{k_1=1,2} \int_{-\eta_a}^{\eta_a} \sum_{j \in \Z\setminus\{0\}} \left| \int_{\R} (\mathcal{F}_{\varepsilon^2,n}f_2)(x',\eta) \overline{\mathcal{M}_j g_{k_1}^*(\eta,x')}dx' \right|^2d\eta \notag \\
& \times \sup_{|\eta|\leq \eta_a} \int_{-\kappa}^{\kappa} \sum_{k_2=1,2}\sum_{l \in \Z\setminus\{0\}} |\mathcal{F}_x(e^{ax}g_{k_2}(\eta,x))(\xi-2\pi \varepsilon^{-1}l)|^2 d\xi\notag \\
\leq & \varepsilon \int_{-\eta_a}^{\eta_a} \int_{\R} |e^{ax'}(\mathcal{F}_{\varepsilon^2,n}f_2)(x',\eta)|^2 d\eta dx' \sup_{0<x'<\varepsilon} \sup_{|\eta|\leq \eta_a} \sum_{m \in \Z}|e^{-a(x'+\varepsilon m)}g_k^*(\eta,x'+\varepsilon m)|^2  \notag \\
& \times \sup_{|\eta|\leq \eta_a}\int_{(-\infty, -2\pi \varepsilon^{-1}+\kappa) \cup (2\pi \varepsilon^{-1}- \kappa ,\infty)}  |\mathcal{F}_x(e^{ax}g_k(\eta,x))(\xi)|^2 d\xi\notag \\
\lesssim & e^{-2b_\sharp(2\pi \varepsilon^{-1}- \kappa)}\|f\|_{L^2_{a,\varepsilon}}^2.\notag
\end{align}
Therefore, inequalities \eqref{eq:LFE-2} and \eqref{eq:LFE-3} yield 
\begin{align}\label{eq:lem:lowfreqest-7}
\|(\check{\rho}_\kappa \Pi_0^{-1}\widetilde{P}(\varepsilon,\eta_a)\Pi_0-\mbox{diag}(0,\mathcal{I}_2P_{\rm KP}(\eta_a)\mathcal{I}_1,0))f\|\lesssim e^{-b_\sharp(2\pi \varepsilon^{-1}- \kappa)}\|f\|_{L^2_{a,\varepsilon}}.
\end{align}
Since  $|\widehat{\Delta}(\varepsilon(\xi+ia),\varepsilon^2\eta)|\gtrsim a^2$ for $|\varepsilon \eta|\ll a$, for $\kappa>1$ there exist $\varepsilon_{\kappa}=\varepsilon_{\kappa}(a), C>0$ such that $|\widehat{\Delta}(\varepsilon(\xi+2\pi \varepsilon^{-1} j+ia),\varepsilon^2\eta)|\geq Ca $ for $0<\varepsilon <\varepsilon_\kappa$, $j \in \Z$ and $(\xi,\eta)\in \R^2$ satisfying $|\xi|+|\eta|\leq 2\kappa$.
By the definition of $\lambda_{\varepsilon,\pm}$ and $\Pi_{\varepsilon}$, we obtain for  $\kappa >1$ there exists $C_\kappa'>0$ such that 
\begin{align}
&\left|\varepsilon^{-3}\lambda_{\varepsilon,+}(\xi+2\pi \varepsilon^{-1} j+ia,\eta)-2\pi \varepsilon^{-3} c_\varepsilon j i-\left( \frac{i(\xi+ia)}{24} - \frac{(i(\xi+ia))^3}{24}-\frac{(i\eta)^2}{2i(\xi+ia)}\right)\right|\leq C_\kappa' \varepsilon ,\label{eq:lem:lowfreqest-1}\\
&|\varepsilon^{-1}\lambda_{\varepsilon,-}(\xi+2\pi \varepsilon^{-1} j+ia,\eta) -2\pi \varepsilon^{-1}c_\varepsilon  j i- 2i(\xi +ia)|\leq C_\kappa'  \varepsilon ,\\
&|\Pi_{\varepsilon}(\xi+2\pi \varepsilon^{-1} j+ia,\eta) -\Pi_0 |\leq C_\kappa'  \varepsilon,\\
&|\Pi_{\varepsilon}(\xi+2\pi \varepsilon^{-1} j+ia,\eta)^{-1} -\Pi_0^{-1}|\leq C_\kappa'  \varepsilon.\label{eq:lem:lowfreqest-4}
\end{align}
for $0<\vep <\vep_\kappa$, $j \in \Z$ and $(\xi,\eta)\in \R^2$ satisfying $|\xi|+|\eta|<2\kappa$.
By estimates \eqref{eq:lem:lowfreqest-1}--\eqref{eq:lem:lowfreqest-4}, we obtain there exists $C_\kappa>0$ such that
\begin{align}
&\left\| \check{\rho}_{\kappa} \left(  \check{\Pi}_\varepsilon-\Pi_0 \right)\right\|_{B(L_{a,\varepsilon}^2)}\leq C_\kappa \varepsilon, \quad \left\| \check{\rho}_{\kappa} \left(  \check{\Pi}_\varepsilon^{-1}-\Pi_0^{-1} \right)\right\|_{B(L_{a,\varepsilon}^2 )}\leq C_\kappa  \varepsilon,\label{eq:LFE-4}\\
&\left\| \check{\rho}_{\kappa} \left(  \left( \frac{\check{\lambda}_{\varepsilon,+}}{\varepsilon^3 c_\varepsilon}-\lambda_j' \right)^{-1}-\mathcal{I}_2( \mathcal{L}_{ {\rm KP} ,0}-\lambda_j')^{-1}\mathcal{I}_1\right)\right\|_{B(L_{a,\varepsilon}^2)} \leq C_\kappa  \varepsilon,\\
& \left\| \check{\rho}_{\kappa} \left(   \frac{\check{\lambda}_{\varepsilon,+}}{\varepsilon^3 c_\varepsilon}- \mathcal{I}_2\mathcal{L}_{ {\rm KP} ,0}\mathcal{I}_1\right)\right\|_{B(L_{a,\varepsilon}^2 )} \leq C_\kappa  \varepsilon,\\
& \left\|  \check{\rho}_{\kappa}  (\varepsilon^{-2} \partial_x -\lambda_j')^{-1} \right\|_{B(L_{a,\varepsilon}^2)} \leq C_\kappa  \varepsilon, \quad \left\| \check{\rho}_{\kappa}  (c_\varepsilon^{-1} \varepsilon^{-3} \check{\lambda}_{\varepsilon,-} -\lambda_j')^{-1} \right\|_{B(L_{a,\varepsilon}^2)} \leq C_\kappa  \varepsilon\label{eq:LFE-5}
\end{align}
for $0<\varepsilon <\varepsilon_\kappa$.
Therefore, inequalities \eqref{eq:lem:lowfreqest-7}, \eqref{eq:LFE-4}--\eqref{eq:LFE-5} and Lemma \ref{lem:dist-P-Ptilde} yield
\begin{align*}
\sup_{j \in \Z} \|\check{\rho}_{\kappa,\varepsilon,j} (\widetilde{\mathcal{Q}}(\varepsilon,\lambda') -\mathcal{M}_j\Pi_0\mathcal{I}_2L(\lambda'_j)\mathcal{I}_1\Pi_0^{-1}\mathcal{M}_{-j})\check{\rho}_{\kappa,\varepsilon,j}\|_{B(L^2_{a,\varepsilon} )} \lesssim C_\kappa \varepsilon
\end{align*}
for $0<\varepsilon <\varepsilon_\kappa$.
The orthogonality of $\rho_{\kappa,\varepsilon,j}$ and $\rho_{\kappa,\varepsilon,l}$ for $j\neq l$ yields
\begin{align}\label{lem:est:lowfreqest-main}
&\left\|\sum_{j \in \Z}\check{\rho}_{\kappa,\varepsilon,j} (\widetilde{\mathcal{Q}}(\varepsilon,\lambda') -\mathcal{M}_j\Pi_0\mathcal{I}_2L(\lambda'_j)\mathcal{I}_1\Pi_0^{-1}\mathcal{M}_{-j})\check{\rho}_{\kappa,\varepsilon,j}f\right\|_{L_{a,\varepsilon}^2 }^2 \\
=&\sum_{j \in \Z} \left\|\mathcal{M}_{\rho_{\kappa,\varepsilon,j}}  \mathcal{F}_{\RZe}\mathcal{M}_{ e^{ax}}(\widetilde{\mathcal{Q}}(\varepsilon,\lambda') -\mathcal{M}_j\Pi_0\mathcal{I}_2L(\lambda'_j)\mathcal{I}_1\Pi_0^{-1}\mathcal{M}_{-j})\check{\rho}_{\kappa,\varepsilon,j}f\right\|_{L^2(\R \times \vep^{-2}\mathbb{T})}^2 \notag\\
\leq &\sup_{j \in \Z} \|\check{\rho}_{\kappa,\varepsilon,j} (\widetilde{\mathcal{Q}}(\varepsilon,\lambda') -\mathcal{M}_j\Pi_0\mathcal{I}_2L(\lambda'_j)\mathcal{I}_1\Pi_0^{-1}\mathcal{M}_{-j})\check{\rho}_{\kappa,\varepsilon,j}\|_{B(L^2_{a,\varepsilon} )}^2 \sum_{j \in \Z}\|\check{\rho}_{\kappa,\varepsilon,j}f\|_{L_{a,\varepsilon}^2 }^2  \notag\\
\lesssim& C_\kappa \varepsilon \|\check{\rho}_{\kappa,\varepsilon}f\|_{L_{a,\varepsilon}^2 }^2\notag 
\end{align}
for $0<\varepsilon <\varepsilon_\kappa$ and $f \in (L^2_a(\RZe))^3$.

Finally, combining equation \eqref{eq:lem:lowfreqest-5} with estimates  \eqref{lem:est:lowfreqest-error} and \eqref{lem:est:lowfreqest-main}, we obtain  \eqref{est:lem:lowfreqest}.
\end{proof}

We define $\mathcal{L}_{\rm low}(\kappa,\varepsilon,\lambda'): \check{\rho}_{\kappa,\varepsilon}(L^2_a(\RZe))^3 \to  \check{\rho}_{\kappa,\varepsilon}(L^2_a(\RZe))^3 $ as
\begin{align*}
\mathcal{L}_{\rm low}(\kappa,\varepsilon,\lambda')=\sum_{j \in \Z} \mathcal{M}_{-j}\check{\rho}_{\kappa} \Pi_0 \mathcal{I}_2 L(\lambda'-2\pi \varepsilon^{-3}ji)\mathcal{I}_1\Pi^{-1}_0 \check{\rho}_{\kappa}\mathcal{M}_j.
\end{align*}
In the following lemma, we show the invertibility of $\mathcal{L}_{\rm low}(\kappa,\varepsilon,\lambda')$.
\begin{lemma}\label{lem:estofcore}
Let $a \in (0,\frac{1}{2})$. There exists $C, \kappa_0>0$ such that for $\kappa_0<\kappa$ and $0<\varepsilon < \kappa^{-1}, $ $\mathcal{L}_{\rm low}(\kappa,\varepsilon,\lambda')$ is invertible and 
\begin{align}\label{lem:estofcore-1}
\sup_{\re \lambda' >-\min\{C_a,C_a'\}}\|\mathcal{L}_{\rm low}(\kappa,\varepsilon,\lambda')^{-1}\check{\rho}_{\kappa,\varepsilon}f\|_{L^2_{a,\varepsilon} }\leq C \|\check{\rho}_{\kappa,\varepsilon}f\|_{L^2_{a,\varepsilon}}
\end{align}
for $f \in (L^2_a(\RZe))^3$, where the positive constants $C_a$ and $C_a'$ are defined in Lemmas \ref{lem:MS17Nonlinearity} and \ref{lem:highfreqest}, respectively.
\end{lemma}
\begin{proof}
Lemma \ref{lem:MS17Nonlinearity} yields that $L(\lambda')$ is invertible for $\re \lambda' >-C_a$. Then, 
\begin{align*}
L(\lambda')^{-1}=
\begin{pmatrix}
1&0&0\\
0&(\mathcal{L}_{\rm KP}(1-P_{\rm KP})-\lambda')^{-1}(\mathcal{L}_{\rm KP,0}-\lambda') & (\mathcal{L}_{\rm KP}(1-P_{\rm KP})-\lambda')^{-1}\partial_x \mathcal{M}_{ \phi_1}\\
0&0&1
\end{pmatrix}.
\end{align*}
By Lemma \ref{lem:highfreqest}, we obtain
\begin{align*}
&\sup_{\re \lambda' >-\min\{C_a,C_a'\}}\|L(\lambda')-\check{\rho}_{\kappa}^{\R^2}L(\lambda')\check{\rho}_{\kappa}^{\R^2}-1+\check{\rho}_{\kappa}^{\R^2}\|_{B(L^2_a(\R^2))}\\
\leq & \sup_{\re \lambda' >-\min\{C_a,C_a'\}} \|(1-\check{\rho}_{\kappa}^{\R^2})(L(\lambda')-1)\|_{B(L^2_a(\R^2))} \|\check{\rho}_{\kappa}^{\R^2}\|_{B(L^2_a(\R^2) )}\\
&+\sup_{\re \lambda' >-\min\{C_a,C_a'\}}\|(L(\lambda')-1)(1-\check{\rho}_{\kappa}^{\R^2})\|_{B(L^2_a(\R^2) )}\\
\lesssim & \kappa^{-1}.
\end{align*}
Therefore, for sufficiently large $\kappa>0$, $\check{\rho}_{\kappa}^{\R^2}L(\lambda')\check{\rho}_{\kappa}^{\R^2}: \check{\rho}_{\kappa}^{\R^2} (L^2_a(\R^2))^3 \to \check{\rho}_{\kappa}^{\R^2} (L^2_a(\R^2))^3$ is invertible and
\begin{align*}
\sup_{\re \lambda' >-\min\{C_a,C_a'\}}\|(\check{\rho}_{\kappa}^{\R^2}L(\lambda')\check{\rho}_{\kappa}^{\R^2})^{-1}\|_{B(\check{\rho}_{\kappa}^{\R^2} (L^2_a(\R^2))^3)} \lesssim 1.
\end{align*}
By the definition of $\mathcal{I}_1$ and $\mathcal{I}_2$, we have
\begin{align}\label{eq:estofcore-2}
\mathcal{I}_1\check{\rho}_\kappa = \check{\rho}_{\kappa}^{\R^2}\mathcal{I}_1,  \quad \check{\rho}_{\kappa}\mathcal{I}_2=\mathcal{I}_2 \check{\rho}_{\kappa}^{\R^2},\quad
\mathcal{I}_1\mathcal{I}_2 \check{\rho}_{\kappa}^{\R^2}= \check{\rho}_{\kappa}^{\R^2}, \quad \mathcal{I}_2\mathcal{I}_1 = 1
\end{align}
for $0<\varepsilon<\kappa^{-1}$.
By \eqref{eq:estofcore-2}, we obtain that $\mathcal{L}_{\rm low}(\kappa,\varepsilon,\lambda')$ is invertible and satisfies
\begin{align*}
(\mathcal{L}_{\rm low}(\kappa,\varepsilon,\lambda'))^{-1}=& \left(\sum_{j \in \Z} \mathcal{M}_{-j} \Pi_0 \mathcal{I}_2  \check{\rho}_{\kappa}^{\R^2} L(\lambda'-2\pi \varepsilon^{-3}ji) \check{\rho}_{\kappa}^{\R^2}\mathcal{I}_1\Pi_0^{-1}\mathcal{M}_j\right)^{-1}\\
=&\sum_{j \in \Z} \mathcal{M}_{-j} \Pi_0 \mathcal{I}_2  (\check{\rho}_{\kappa}^{\R^2} L(\lambda'-2\pi \varepsilon^{-3}ji) \check{\rho}_{\kappa}^{\R^2})^{-1}\check{\rho}_{\kappa}^{\R^2}\mathcal{I}_1\Pi_0^{-1}\mathcal{M}_j
\end{align*}
and estimate \eqref{lem:estofcore-1}.
\end{proof}

\subsection{Spectrum and estimates for $B_\vep$ without the resonant modes}

In this subsection, we investigate the spectrum of $(1-P(\varepsilon,\eta_a))B_\varepsilon$ and estimates of the evolution operator $e^{tB_\varepsilon}$ on $(1-P(\varepsilon,\eta_a))(L_{a,\vep}^2)^3$.

\begin{lemma}\label{lem:invop}
Let $(X_1, \norm{\cdot}_1)$ and $(X_2, \norm{\cdot}_2)$ be Banach spaces, $A_{j,k}:X_j \to X_k$ $(j,k \in \{1,2\})$ be linear operator and $A: X_1 \oplus X_2 \to X_1 \oplus X_2$ satisfying 
\[
A\begin{pmatrix}
x_1\\
x_2
\end{pmatrix}=
\begin{pmatrix}
A_{1,1}& A_{2,1}\\
A_{1,2}&A_{2,2}
\end{pmatrix}
\begin{pmatrix}
x_1\\
x_2
\end{pmatrix},
\]
where $X_1 \oplus X_2 $ is the direct sum of $X_1$ and $X_2$ with norm $\norm{\cdot}_{X_1 \oplus X_2 }=(\norm{\cdot}_{X_1}^2+\norm{\cdot}_{X_2}^2)^{\frac{1}{2}}$.
If $A_{1,1}$ and $A_{2,2}$ are invertible and there exists $0<r<1$ such that 
\[\|A_{1,1}^{-1}\|_{B(X_1)}\|A_{2,2}^{-1}\|_{B(X_2)}\norm{A_{1,2}}_{B(X_1, X_2)}\norm{A_{2,1}}_{B(X_2, X_1)}\leq r ,\]
 then $A$ is invertible and 
\begin{align}\label{eq:lem:invop-1}
\|A^{-1}\|_{B(X_1 \oplus X_2 )} 
 \leq  \frac{1}{1-r}&(1+\max\{ \|A_{1,1}^{-1}\|_{B(X_1)}\norm{A_{2,1}}_{B(X_2, X_1)}, \|A_{2,2}^{-1}\|_{B(X_2)}\norm{A_{1,2}}_{B(X_1, X_2)}\}) \\
& \times \max\{ \|A_{1,1}^{-1}\|_{B(X_1)}, \|A_{2,2}^{-1}\|_{B(X_2)}\}.\notag 
\end{align}
\end{lemma}
\begin{proof}
Since 
\[
\begin{pmatrix}
0& -A_{2,1}A_{2,2}^{-1}\\
-A_{1,2}A_{1,1}^{-1} & 0
\end{pmatrix}^2=
\begin{pmatrix}
A_{2,1}A_{2,2}^{-1}A_{1,2}A_{1,1}^{-1}&0\\
0& A_{1,2}A_{1,1}^{-1}A_{2,1}A_{2,2}^{-1} 
\end{pmatrix},
\]
by the assumption $\|A_{1,1}^{-1}\|_{B(X_1)}\|A_{2,2}^{-1}\|_{B(X_2 )}\norm{A_{1,2}}_{B(X_1, X_2)}\norm{A_{2,1}}_{B(X_2, X_1)}\leq r $ we can define the operator
\[
B=
\begin{pmatrix}
A_{1,1}&0\\
0 & A_{2,2}
\end{pmatrix}^{-1}
\sum_{n=0}^\infty 
\begin{pmatrix}
0& -A_{2,1}A_{2,2}^{-1}\\
-A_{1,2}A_{1,1}^{-1} & 0
\end{pmatrix}^n.
\]
Then, $AB^{-1}=B^{-1}A=Id$ which yields $B=A^{-1}$ and estimate \eqref{eq:lem:invop-1}.
\end{proof}

By Lemmas  \ref{lem:highfreqest} and \ref{lem:lowfreqest}, we obtain the following proposition.
\begin{proposition}\label{prop:SpecofLO}
Let $a \in (0,\frac{1}{2})$.
There exist $\kappa_0, \varepsilon_\cdot''', C_*, \beta_0>0$ such that for $\kappa > \kappa_0$, $0<\varepsilon<\varepsilon_\kappa'''$, the spectrum $\sigma((1-P(\varepsilon,\eta_a))B_\varepsilon)$ of $(1-P(\varepsilon,\eta_a))B_\varepsilon$ satisfies
\begin{align*}
\sigma((1-P(\varepsilon,\eta_a))B_\varepsilon) \subset \Omega_{\varepsilon,a}
\end{align*}
and the evolution operator of $(1-P(\varepsilon,\eta_a))B_\varepsilon$ satisfies
\begin{align}\label{est:evolopofB}
\norm{e^{t B_\varepsilon}(1-P(\varepsilon,\eta_a))}_{B(L^2_{a,\varepsilon} )} \leq C_*  e^{-t\varepsilon ^3 \beta_0}
\end{align}
for $t>0$, where
\[\Omega_{\varepsilon,a}=\{ \lambda \in \C\mid \re \lambda \leq -\varepsilon^3 \min\{C_a,C_a',C_a'',C_a'''\}\}.\]
\end{proposition}
\begin{proof}
By Lemma \ref{lem:estQ}, \ref{lem:lowfreqest} and \ref{lem:estofcore}, we have 
\begin{align}\label{eq:prop:SpecofLO-1}
\sup_{\re \lambda' > -C_a'}\|(\check{\rho}_{\kappa, \varepsilon} \mathcal{Q}(\varepsilon,\lambda')\check{\rho}_{\kappa, \varepsilon} )^{-1}\|_{B(\check{\rho}_{\kappa, \varepsilon} L_{a,\varepsilon}^2)} \lesssim 1.
\end{align}
Combining estimates \eqref{lem:highfreqest-1}, \eqref{lem:highfreqest-2}, \eqref{est:lowfreq-Je} and \eqref{eq:prop:SpecofLO-1}, we obtain 
\begin{align*}
&\sup_{\re \lambda' \leq -\min\{C_a,C_a',C_a'',C_a'''\}}\norm{(\check{\rho}_{\kappa, \varepsilon} \mathcal{Q}(\varepsilon,\lambda')\check{\rho}_{\kappa, \varepsilon} )^{-1} }_{B(\check{\rho}_{\kappa, \varepsilon} L_{a,\varepsilon}^2 )}\norm{\check{\rho}_{\kappa, \varepsilon}  \mathcal{Q}(\varepsilon,\lambda')\check{\rho}_{\kappa, \varepsilon}^* }_{B(\check{\rho}_{\kappa, \varepsilon}^* L_{a,\varepsilon}^2, \check{\rho}_{\kappa, \varepsilon} L_{a,\varepsilon}^2)}\\
&\times \norm{\check{\rho}_{\kappa, \varepsilon}^* \mathcal{Q}(\varepsilon,\lambda')\check{\rho}_{\kappa, \varepsilon} }_{B(\check{\rho}_{\kappa, \varepsilon} L_{a,\varepsilon}^2, \check{\rho}_{\kappa, \varepsilon}^* L_{a,\varepsilon}^2)}\norm{(\check{\rho}_{\kappa, \varepsilon}^*  \mathcal{Q}(\varepsilon,\lambda')\check{\rho}_{\kappa, \varepsilon}^* )^{-1} }_{B(\check{\rho}_{\kappa, \varepsilon}^* L_{a,\varepsilon}^2 )}\\
\lesssim & (\varepsilon+\kappa^{-1})^2 < \frac{1}{2}
\end{align*}
for $\varepsilon, \kappa >0$ satisfying $\varepsilon<\min\{\kappa^{-1}, \varepsilon_{\kappa}', \varepsilon_{\kappa}''\}$ and $\kappa^{-2}<\frac{1}{2}$.
Therefore, by Lemma \ref{lem:invop}, we obtain $\mathcal{Q}(\varepsilon,\lambda')$ is invertible, $\sigma((1-P(\varepsilon,\eta))B_\varepsilon) \subset \Omega_{\varepsilon,a}$ and 
\begin{align*}
\sup_{\lambda' \in \C \setminus \Omega_{\vep,a}}  \norm{((1-P(\varepsilon,\eta))\varepsilon^{-3}B_\varepsilon- \lambda')^{-1}}_{B(L_{a,\varepsilon}^2) } \lesssim 1
\end{align*}
for $\varepsilon, \kappa >0$ satisfying  $\varepsilon<\min\{\kappa^{-1}, \varepsilon_{\kappa}', \varepsilon_{\kappa}''\}$ and $\kappa^{-2}<\frac{1}{2}$.
Since $P(\varepsilon,\eta_a)$ is spectral projection, by the Gearhart--Pr\"uss theorem, we have  \eqref{est:evolopofB}.

\end{proof}

\section{Estimates for solutions to the linearized equation}
In this section, we prove Theorem \ref{thm:main}.
To prove Theorem \ref{thm:main}, we decompose solutions to the linearized equation \eqref{eq:L2DFPU} into into the non-resonant and resonant parts..

\subsection{Estimates for solutions to the linearized equation \eqref{eq:L2DFPU} associated with the non-resonant modes}
In this subsection, we derive the stability condition for the linearized equation \eqref{eq:L2DFPU} corresponding to the stability condition for 1D case in \cite{FP04III} and prove the exponentially decay estimate for solutions to the linearized equation \eqref{eq:L2DFPU} associated with the non-resonant modes.

We denote the solution mapping of the Cauchy problem
\begin{align}\label{eq:CP-bbA}
\begin{cases}
\partial_\tau \vec{u}=\mathbb{A}_\varepsilon (\tau) \vec{u},\\
\vec{u}(s,\cdot,\cdot)=\vec{u}_0(\cdot,\cdot) \in (\ell^2_{a,\C})^3
\end{cases}
\end{align}
by $\Psi(\tau,s) : (\ell^2_{\varepsilon a,\C})^3 \to (\ell^2_{\varepsilon a,\C})^3$, 
where $\mathbb{A}_\varepsilon (\tau)$ is defined by \eqref{op:A:mn}.
We define $\Psi_\eta (\tau,s)( \mathcal{F}_{\RZe}\vec{u}_0)(m,\eta)=\mathcal{F}_{\RZe}(\Psi(\tau,s)\vec{u}_0)(m,\eta)$ for $\vec{u}_0 \in (\ell^2_{\varepsilon a,\C})^3$.
Then,  the semi-group $\Psi_\eta (\tau,s)$ is the solution mapping of the Cauchy problem 
\begin{align*}
\begin{cases}
\partial_\tau \vec{v}=\mathbb{A}_\varepsilon (\tau,\eta) \vec{v},\\
\vec{v}(s,\cdot,\eta)=\vec{v}_0(\cdot,\eta),
\end{cases}
\end{align*}
where
\begin{align*}
\mathbb{A}_\varepsilon(\tau,\eta)=c_\varepsilon^{-1}
\begin{pmatrix}
0&0&e^{\partial_m}-1\\
0&0& e^{i\eta}-1\\
(1-e^{-\partial_m})\mathcal{M}_{V''(r_{c_\varepsilon}(\cdot-\tau))}& 1-e^{-i\eta} & 0
\end{pmatrix}.
\end{align*}
By the relation \eqref{rel:AandbbA}, $\mathcal{T}(e^{(\partial_x+A_\varepsilon)(\tau-s)}W)(\tau,\cdot,\cdot)$ is the solution to \eqref{eq:CP-bbA} with initial data $\vec{u}_0=\mathcal{T}(W)(s,\cdot,\cdot)$.
Therefore, we have
\begin{align*}
&(\Psi(\tau,s) \mathcal{T}(W)(s,\cdot,\cdot))(m,n)=\mathcal{T}(e^{(\partial_x+A_\varepsilon)(\tau-s)}W)(\tau,m,n),\\
&(\Psi_\eta(\tau,s) \mathcal{T}(W)(s,\cdot,\eta))(m)=\mathcal{T}(e^{(\partial_x+A_\varepsilon(\eta))(\tau-s)}W)(\tau,m,\eta),
\end{align*}
where 
\begin{align*}
A_\varepsilon(\eta)=c_\varepsilon^{-1}
\begin{pmatrix}
0&0&e^{\partial_x}-1\\
0&0& e^{i\eta}-1\\
(1-e^{-\partial_x})\mathcal{M}_{ V''(r_{c_\varepsilon})}& 1-e^{-i\eta} & 0
\end{pmatrix}.
\end{align*}

Let 
\begin{align*}
&h_{\pm,j}^A(\varepsilon,\eta)(x)=\sqrt{\varepsilon} h_{\pm,j}(\varepsilon, \varepsilon^{-2}\eta)(\varepsilon x), \quad h_{\pm,j}^{A,*}(\varepsilon,\eta)(x)=\sqrt{\varepsilon} h_{\pm,j}^*(\varepsilon, \varepsilon^{-2}\eta)(\varepsilon x),\\
&h_{k,j}^A(\varepsilon,\eta)(x)=\sqrt{\varepsilon} h_{k,j}(\varepsilon, \varepsilon^{-2}\eta)(\varepsilon x), \quad h_{k,j}^{A,*}(\varepsilon,\eta)(x)=\sqrt{\varepsilon} h_{k,j}^*(\varepsilon, \varepsilon^{-2}\eta)(\varepsilon x),\\
& (P_A(\varepsilon,\eta')f)(x,n)=\frac{1}{\sqrt{2\pi}} \sum_{k=1,2}\int_{-\varepsilon^{2}\eta'}^{\varepsilon^{2}\eta'} \tbr{(\mathcal{F}_nf)(\cdot,\eta), h_{k,0}^{A,*}(\varepsilon,\eta)}_1 (x)h_{k,0}^A(\varepsilon,\eta)(x)e^{in\eta}d\eta.
\end{align*}
Then, Proposition \ref{prop:GEofBep} and \ref{prop:SpecofLO} and Lemma \ref{lem:proj-B} yield the following proposition.
\begin{proposition}\label{prop:GEofAep}
Let $a \in (0,\frac{1}{2})$.
For $0<\varepsilon<\varepsilon_{2\kappa_0}'''$, the operator $P_A(\varepsilon,\eta_a)$ satisfies $P_A(\varepsilon,\eta_a)^2=P_A(\varepsilon,\eta_a)$, $(\partial_x+A_\varepsilon )P_A(\varepsilon,\eta_a)=P_A(\varepsilon,\eta_a) (\partial_x+A_\varepsilon )$,
\begin{align*}
\sigma((1-P_A(\varepsilon,\eta_a))(\partial_x +A_\varepsilon) ) \subset \Omega_{\varepsilon,a}
\end{align*}
and 
\begin{align*}
\|e^{t(\partial_x+A_\varepsilon)}(1-P_A(\varepsilon,\eta_a))\|_{B(L^2_{\varepsilon a} )} \leq C_* e^{-t \varepsilon^3 \beta_0}
\end{align*}
for $t>0$, where $\kappa_0$, $\varepsilon'''_\cdot $, $C_*$, $\beta_0$ and $\Omega_{\varepsilon, a}$ are defined in Proposition $\ref{prop:SpecofLO}$.
Moreover, $h_{k,j}^A(\varepsilon,\eta)$ and $h_{k,j}^{A,*}(\varepsilon,\eta)$ satisfy 
\begin{align*}
&(\partial_x+A_\varepsilon(\eta))h_{\pm,j}^A(\varepsilon,\eta)=(\varepsilon^3 \lambda(\varepsilon, \pm \varepsilon^{-2}\eta)+2\pi ji) h_{\pm,j}^A(\varepsilon,\eta), \\
&(-\partial_x+A_\varepsilon(\eta)^*)h_{\pm,j}^{A,*}(\varepsilon,\eta)=(\varepsilon^3 \lambda(\varepsilon, \pm \varepsilon^{-2}\eta)+2\pi  ji) h_{\pm,j}^{A,*}(\varepsilon,\eta), \\
&(\partial_x+A_\varepsilon(\eta))h_{1,j}^A(\varepsilon,\eta)=(-\varepsilon \eta \im \Lambda_1(\varepsilon,\varepsilon^{-2}\eta)+2\pi ji) h_{1,j}^A(\varepsilon,\eta)-\frac{\eta^2}{2\varepsilon}\re \Lambda_1(\varepsilon,\varepsilon^{-2}\eta) h_{2,j}^A(\varepsilon,\eta),\\
&(\partial_x+A_\varepsilon(\eta))h_{2,j}^A(\varepsilon,\eta)=2\varepsilon^3 \re \Lambda_1(\varepsilon,\varepsilon^{-2}\eta) h_{1,j}^A(\varepsilon,\eta)+ (-\varepsilon \eta \im \Lambda_1(\varepsilon,\varepsilon^{-2}\eta)+2\pi ji )h_{2,j}^A(\varepsilon,\eta),\\
&(-\partial_x+A_\varepsilon(\eta)^*)h_{1,j}^{A,*}(\varepsilon,\eta)=(-\varepsilon \eta \im \Lambda_1(\varepsilon,\varepsilon^{-2}\eta)-2\pi ji )h_{1,j}^{A,*}(\varepsilon,\eta)+ 2\varepsilon^3 \re \Lambda_1(\varepsilon,\varepsilon^{-2}\eta) h_{2,j}^{A,*}(\varepsilon,\eta),\\
&(-\partial_x+A_\varepsilon(\eta)^*)h_{2,j}^{A,*}(\varepsilon,\eta)=-\frac{\eta^2}{2\varepsilon}\re \Lambda_1(\varepsilon,\varepsilon^{-2}\eta)h_{1,j}^{A,*}(\varepsilon,\eta)+ (-\varepsilon \eta \im \Lambda_1(\varepsilon,\varepsilon^{-2}\eta)-2\pi ji )h_{2,j}^{A,*}(\varepsilon,\eta),\\
&(h_{\pm,j_1}^A(\varepsilon,\eta), h_{\mp,j_2}^{A,*}(\varepsilon,\eta))_{L^2_{\varepsilon a},L^2_{-\varepsilon a}}=
\begin{cases}
1, & j_1=j_2,\\
0, &   j_1\neq j_2,
\end{cases}
\quad  (h_{\pm,j_1}^A(\varepsilon,\eta), h_{\pm,j_2}^{A,*}(\varepsilon,\eta))_{L^2_{\varepsilon a},L^2_{-\varepsilon a}}=0,\\
&(h_{k_1,j_1}^A(\varepsilon,\eta), h_{k_2,j_2}^{A,*}(\varepsilon,\eta))_{L^2_{\varepsilon a},L^2_{-\varepsilon a}}=
\begin{cases}
1, & (k_1,j_1)=(k_2,j_2),\\
0, &  (k_1,j_1)\neq (k_2,j_2)
\end{cases}
\end{align*}
for $(\varepsilon,\eta) \in ((-\varepsilon_a,\varepsilon_a) \setminus \{0\}) \times ((-\varepsilon_a^{2}\eta_a,\varepsilon_a^{2}\eta_a)\setminus\{0\})$, where $\varepsilon_a, \eta_a$ are defined in  Proposition $\ref{prop:GEofBep}$.
\end{proposition}

In the following lemma, we show the orthogonality of $h_{k,0}^A(\varepsilon,\eta)(\cdot-s)$ and   $h_{l,0}^{A,*}(\varepsilon,\eta)(\cdot-s)$ for $s \in \R$ and $k\neq l$.
\begin{lemma}\label{lem:orth-h}
Let $a \in (0,\frac{1}{2})$.
For $s\in \R$, $0<\varepsilon<\varepsilon_{2\kappa_0}'''$ and $\eta \in (-\vep^2 \eta_a,\vep^2 \eta_a)\setminus\{0\}$
\begin{align}
& \sum_{M \in \Z} h_{\pm,0}^A(\varepsilon,\eta)(M-s)\cdot \overline{h_{\mp,0}^{A,*}(\varepsilon,\eta)(M-s)}=1,\label{proj-Aep:eq-a} \\ 
& \sum_{M \in \Z} h_{\pm,0}^A(\varepsilon,\eta)(M-s) \cdot\overline{h_{\pm,0}^{A,*}(\varepsilon,\eta)(M-s)}=0 \label{proj-Aep:eq-b}\\
& \sum_{M \in \Z} h_{k,0}^A(\varepsilon,\eta)(M-s)\cdot \overline{h_{l,0}^{A,*}(\varepsilon,\eta)(M-s)}=
\begin{cases}
1, & k=l,\\
0, & k \neq l.
\end{cases} \label{proj-Aep:eq-c}
\end{align}
\end{lemma}
\begin{proof}
By Proposition \ref{prop:GEofAep} and \eqref{eq:conj-sym-lambda}, we have 
\begin{align*}
&\int_0^1\sum_{ M \in \Z} h_{\pm,0}^A(\varepsilon,\eta)(M-s) \cdot \overline{h_{\mp,0}^{A,*}(\varepsilon,\eta)(M-s)} ds
=\int_{\R} h_{\pm,0}^A(\varepsilon,\eta)(x) \cdot\overline{h_{\mp,0}^{A,*}(\varepsilon,\eta)(x)} dx=1,
\end{align*}
and 
\begin{align*}
&\partial_s\sum_{ M \in \Z} h_{\pm,0}^A(\varepsilon,\eta)(M-s) \cdot \overline{h_{\mp,0}^{A,*}(\varepsilon,\eta)(M-s)}\\
=&\sum_{ M \in \Z}\left( \left( (A_\varepsilon(\eta) -\varepsilon^3 \lambda (\varepsilon, \pm \varepsilon^{-2} \eta))h_{\pm,0}^A(\varepsilon,\eta)(M-s)\right)\cdot \overline{h_{\mp,0}^{A,*}(\varepsilon,\eta)(M-s)}\right. \\
&\left. +  h_{\pm,0}^A(\varepsilon,\eta)(M-s)\cdot \overline{\left( (-A_\varepsilon(\eta)^* +\varepsilon^3 \lambda (\varepsilon, \mp \varepsilon^{-2} \eta))h_{\mp,0}^{A,*}(\varepsilon,\eta)(M-s)\right)}\right)\\
=&\sum_{ M \in \Z}\left( \left(\mathbb{A}_\varepsilon(s,\eta) h_{\pm,0}^A(\varepsilon,\eta)(\cdot-s)\right)(M)\cdot \overline{h_{\mp,0}^{A,*}(\varepsilon,\eta)(M-s)}\right. \\
&\left. +  h_{\pm,0}^A(\varepsilon,\eta)(M-s) \cdot \overline{\left( -\mathbb{A}_\varepsilon(s,\eta)^* h_{\mp,0}^{A,*}(\varepsilon,\eta)(\cdot-s)\right)(M)}\right)\\
=&0.
\end{align*}
Therefore, we obtain \eqref{proj-Aep:eq-a} for $s \in \R$ and $\eta \in (-\eta_a,\eta_a) \setminus \{0\}$.
Since
\begin{align*}
&\partial_s \sum_{M \in \Z} h_{\pm,0}^A(\varepsilon,\eta)(M-s)\cdot \overline{h_{\pm,0}^{A,*}(\varepsilon,\eta)(M-s)}\\
=&-2\varepsilon^3 i \im \lambda(\varepsilon,\pm \varepsilon^{-2}\eta)\sum_{ M \in \Z} h_{\pm,0}^A(\varepsilon,\eta)(M-s) \cdot \overline{h_{\pm,0}^{A,*}(\varepsilon,\eta)(M-s)},
\end{align*}
we have
\begin{align*}
\sum_{M \in \Z} h_{\pm,0}^A(\varepsilon,\eta)(M-s) \cdot \overline{h_{\pm,0}^{A,*}(\varepsilon,\eta)(M-s)}=e^{-2\varepsilon^3 i \im \lambda(\varepsilon,\pm \varepsilon^{-2}\eta) s} \sum_{M \in \Z} h_{\pm,0}^A(\varepsilon,\eta)(M) \cdot \overline{h_{\pm,0}^{A,*}(\varepsilon,\eta)(M)}.
\end{align*}
Therefore, we obtain 
\begin{align}\label{proj-Aep:eq-1}
&\int_0^t \sum_{M \in \Z} h_{\pm,0}^A(\varepsilon,\eta)(M-s)\cdot  \overline{h_{\pm,0}^{A,*}(\varepsilon,\eta)(M-s)} ds\\
=&\frac{-1}{2\varepsilon^3 i \im \lambda(\varepsilon,\pm \varepsilon^{-2}\eta)}(e^{-2\varepsilon^3 i \im \lambda(\varepsilon,\pm \varepsilon^{-2}\eta) t}-1) \sum_{M \in \Z} h_{\pm,0}^A(\varepsilon,\eta)(M)\cdot  \overline{h_{\pm,0}^{A,*}(\varepsilon,\eta)(M)}.\notag
\end{align}
By the orthogonality of $h_{\pm,0}^A(\varepsilon,\eta)$ and $h_{\pm,0}^{A,*}(\varepsilon,\eta)$, we have
\begin{align}\label{proj-Aep:eq-2}
\int_0^1 \sum_{M \in \Z} h_{\pm,0}^A(\varepsilon,\eta)(M-s)\cdot \overline{h_{\pm,0}^{A,*}(\varepsilon,\eta)(M-s)} ds=0.
\end{align}
By equations \eqref{proj-Aep:eq-1} and \eqref{proj-Aep:eq-2}, the smallness and the positivity of $ |2\varepsilon^3 i \im \lambda(\varepsilon,\pm \varepsilon^{-2}\eta)|$ yields \eqref{proj-Aep:eq-b} for $s \in \R$ and $\eta \in (-\vep^2\eta_a, \vep^2\eta_a) \setminus \{0\}$.
Since $h_{k,0}^A(\varepsilon,\eta)$ and $h_{k,0}^{A,*}(\varepsilon,\eta)$ are linear combinations of $h_{\pm,0}^A(\varepsilon,\eta)$ and $h_{\pm,0}^{A,*}(\varepsilon,\eta)$ for $k\in \{1,2\}$, we obtain \eqref{proj-Aep:eq-c}.
\end{proof}

Let 
\begin{align*}
\mathbb{M}(\varepsilon,\eta)=
\begin{pmatrix}
-\varepsilon \eta \im \Lambda_1(\varepsilon,\varepsilon^{-2}\eta)&-\frac{\eta^2}{2\varepsilon}\re \Lambda_1(\varepsilon,\varepsilon^{-2}\eta) \\
2\varepsilon^3 \re \Lambda_1(\varepsilon,\varepsilon^{-2}\eta) & -\varepsilon \eta \im \Lambda_1(\varepsilon,\varepsilon^{-2}\eta)
\end{pmatrix}.
\end{align*}
By Proposition \ref{prop:GEofAep}, we have
\begin{align*}
(\partial_\tau-\mathbb{A}_\varepsilon(\tau,\eta))
\begin{pmatrix}
h_{1,0}^A(\varepsilon,\eta)(\cdot-\tau)\\
h_{2,0}^A(\varepsilon,\eta)(\cdot-\tau)
\end{pmatrix}
=-\mathbb{M}(\varepsilon,\eta)
\begin{pmatrix}
h_{1,0}^A(\varepsilon,\eta)(\cdot-\tau)\\
h_{2,0}^A(\varepsilon,\eta)(\cdot-\tau)
\end{pmatrix},\\
(\partial_\tau+\mathbb{A}_\varepsilon(\tau,\eta))^*
\begin{pmatrix}
h_{1,0}^{A,*}(\varepsilon,\eta)(\cdot-\tau)\\
h_{2,0}^{A,*}(\varepsilon,\eta)(\cdot-\tau)
\end{pmatrix}
={}^t \! \mathbb{M}(\varepsilon,\eta)
\begin{pmatrix}
h_{1,0}^{A,*}(\varepsilon,\eta)(\cdot-\tau)\\
h_{2,0}^{A,*}(\varepsilon,\eta)(\cdot-\tau)
\end{pmatrix}.
\end{align*}
Therefore,  we obtain
\begin{align}
&\Psi_\eta(\tau,s)
\begin{pmatrix}
h_{1,0}^A(\varepsilon,\eta)(\cdot-s)\\
h_{2,0}^A(\varepsilon,\eta)(\cdot-s)
\end{pmatrix}
=
e^{(\tau-s) \mathbb{M}(\varepsilon,\eta)}
\begin{pmatrix}
h_{1,0}^A(\varepsilon,\eta)(\cdot-\tau)\\
h_{2,0}^A(\varepsilon,\eta)(\cdot-\tau)
\end{pmatrix},\label{eq:GEofAep-1}\\
&(\Psi_\eta(\tau,s))^*
\begin{pmatrix}
h_{1,0}^{A,*}(\varepsilon,\eta)(\cdot-\tau)\\
h_{2,0}^{A,*}(\varepsilon,\eta)(\cdot-\tau)
\end{pmatrix}
=
e^{(\tau-s) {}^t\! \mathbb{M}(\varepsilon,\eta)}
\begin{pmatrix}
h_{1,0}^{A,*}(\varepsilon,\eta)(\cdot-s)\\
h_{2,0}^{A,*}(\varepsilon,\eta)(\cdot-s)
\end{pmatrix}.\label{eq:GEofAep-2}
\end{align}
Let $\chi$ be a non-negative $C^\infty$-function satisfying $\|\chi\|_{L^2}=1$ and 
\begin{align*}
\chi(x)=0, \quad |x|>1.
\end{align*}
We define the approximate function $W_{s,\delta}(\cdot)$ of functions in $(\ell_{\varepsilon a,\C}^2)^3$ as
\begin{align*}
W_{s,\delta}(\vec{u})(x,n)=\sum_{j\in \Z} \chi_{\delta}(j-s-x)(\Psi(j-x,s)\vec{u})(j,n)
\end{align*}
for $\delta>0$, $x,s\in \R$, $n \in \Z$ and $\vec{u} \in (\ell_{\varepsilon a,\C}^2)^3$, where $\chi_\delta(x)=\delta^{\frac{1}{2}}\chi(\delta^{-1}x)$.
Then, we have 
\begin{align}\label{eq:A-Psi}
&\mathcal{T}(e^{t(\partial_x+A_\varepsilon)}W_{s,\delta}(\vec{u}))(\tau,m,n)\\
=&\Psi(\tau,\tau-t)(\mathcal{T}(W_{s,\delta}(\vec{u})(\tau-t,\cdot,\cdot)))(m,n)\notag \\
=&\Psi(\tau,\tau-t)\left(\chi_{\delta}(\tau-t-s)(\Psi(\tau-t,s)\vec{u})\right)(m,n)\notag \\
=&\chi_{\delta}(\tau-t-s)(\Psi(\tau,s)\vec{u})(m,n)\notag
\end{align}
for $|\tau-t-s|<\delta<\frac{1}{2}$ and $\vec{u} \in (\ell_{\varepsilon a,\C}^2)^3$.
We define the projection $P_s^\Z : (\ell_{\varepsilon a,\C}^2)^3 \to (\ell_{\varepsilon a,\C}^2)^3$ as
\begin{align*}
(P_s^\Z(\varepsilon,\eta')\vec{u})(m,n)=\frac{1}{\sqrt{2\pi}} \sum_{k=1,2}\int_{-\varepsilon^2 \eta'}^{\varepsilon^2 \eta'} \left(\sum_{M \in \Z}(\mathcal{F}_{1,n}\vec{u})(M,\eta)\cdot\overline{h_{k,0}^{A,*}(\varepsilon,\eta)(M-s)}\right)h_{k,0}^A(\varepsilon,\eta)(m-s)e^{in\eta}d\eta
\end{align*}
for $(m,n) \in \Z^2$, $s \in \R$ and $\vec{u} \in (\ell_{\varepsilon a,\C}^2)^3$.
Then, we have the following lemma.
\begin{lemma}\label{lem:proj-Aep}
Let $a \in (0,\frac{1}{2})$.
For $s,t \in \R$, $\kappa >\kappa_0$, $0<\varepsilon<\varepsilon_\kappa'''$, $0<\delta < \frac{1}{2}$, and $\vec{u} \in (\ell_{\varepsilon a,\C}^2)^3$, 
\begin{align*}
&P_t^\Z(\varepsilon,\eta_a)\Psi(t,s)\vec{u}=\Psi(t,s)P_s^\Z(\varepsilon,\eta_a)\vec{u},\quad P_s^\Z(\varepsilon,\eta_a)^2\vec{u}=P_s^\Z(\varepsilon,\eta_a)\vec{u},\\
&P_A(\varepsilon,\eta_a)W_{s,\delta}((1-P_s^\Z(\varepsilon,\eta_a))\vec{u})=0.
\end{align*}
\end{lemma}
\begin{proof}
For $\vec{u} \in (\ell_{\varepsilon a,\C}^2)^3$, Lemma \ref{lem:orth-h} yields
\begin{align*}
(P_s^\Z(\varepsilon,\eta')^2\vec{u})(m,n)
=&\frac{1}{\sqrt{2\pi}} \sum_{k=1,2}\sum_{l=1,2}\int_{-\varepsilon^2 \eta'}^{\varepsilon^2 \eta'} \sum_{m' \in \Z} \left(\sum_{M \in \Z}(\mathcal{F}_{1,n}\vec{u})(M,\eta)\cdot \overline{h_{k,0}^{A,*}(\varepsilon,\eta)(M-s)}\right)\\
& \times \left(h_{k,0}^A(\varepsilon,\eta)(m'-s)\cdot\overline{h_{l,0}^{A,*}(\varepsilon,\eta)(m'-s)} \right) h_{l,0}^A(\varepsilon,\eta)(m-s) e^{in\eta}d\eta\\
=& (P_s^\Z(\varepsilon,\eta')\vec{u})(m,n).
\end{align*}
By equations \eqref{eq:GEofAep-1} and \eqref{eq:GEofAep-2}, we have
\begin{align*}
&(P_t^\Z(\varepsilon,\eta) \Psi(t,s) \vec{u})(m,n)\\
=&\frac{1}{\sqrt{2\pi}} \sum_{k=1,2} \int_{-\varepsilon^2 \eta_a}^{\varepsilon^2 \eta_a}\sum_{M \in \Z} \left( (\Psi_\eta(t,s) \mathcal{F}_{1,n}\vec{u})(M,\eta) \cdot \overline{h_{k,0}^{A,*}(\varepsilon,\eta)(M-t)}\right) h_{k,0}^A(\varepsilon,\eta)(m-t) e^{in\eta}d\eta\\
=&\frac{1}{\sqrt{2\pi}} \sum_{k=1,2} \int_{-\varepsilon^2 \eta_a}^{\varepsilon^2 \eta_a}\sum_{M \in \Z} \left( ( \mathcal{F}_{1,n}\vec{u})(M,\eta) \cdot \overline{(\Psi_\eta(t,s))^*(h_{k,0}^{A,*}(\varepsilon,\eta)(\cdot-t))(M)}\right) h_{k,0}^A(\varepsilon,\eta)(m-t) e^{in\eta}d\eta\\
=&\frac{1}{\sqrt{2\pi}} \int_{-\varepsilon^2 \eta_a}^{\varepsilon^2 \eta_a}\sum_{M \in \Z} \left( 
e^{(t-s){}^t\!\mathbb{M}(\varepsilon,\eta)}
\begin{pmatrix}
( \mathcal{F}_{1,n}\vec{u})(M,\eta) \cdot \overline{h_{1,0}^{A,*}(\varepsilon,\eta)(M-s)}\\
( \mathcal{F}_{1,n}\vec{u})(M,\eta) \cdot \overline{h_{2,0}^{A,*}(\varepsilon,\eta)(M-s)}
\end{pmatrix}
\right) \cdot
\begin{pmatrix}
h_{1,0}^A(\varepsilon,\eta)(m-t) \\
h_{2,0}^A(\varepsilon,\eta)(m-t) 
\end{pmatrix} 
e^{in\eta}d\eta\\
=&\frac{1}{\sqrt{2\pi}} \int_{-\varepsilon^2 \eta_a}^{\varepsilon^2 \eta_a}\sum_{M \in \Z} 
\begin{pmatrix}
( \mathcal{F}_{1,n}\vec{u})(M,\eta) \cdot \overline{h_{1,0}^{A,*}(\varepsilon,\eta)(M-s)}\\
( \mathcal{F}_{1,n}\vec{u})(M,\eta) \cdot \overline{h_{2,0}^{A,*}(\varepsilon,\eta)(M-s)}
\end{pmatrix}
\cdot \left( 
e^{(t-s)\mathbb{M}(\varepsilon,\eta)}
\begin{pmatrix}
h_{1,0}^A(\varepsilon,\eta)(m-t) \\
h_{2,0}^A(\varepsilon,\eta)(m-t) 
\end{pmatrix} \right) 
e^{in\eta}d\eta\\
=&\frac{1}{\sqrt{2\pi}} \sum_{k=1,2} \int_{-\varepsilon^2 \eta_a}^{\varepsilon^2 \eta_a}\sum_{M \in \Z} \left( (\mathcal{F}_{1,n}\vec{u})(M,\eta) \cdot \overline{h_{k,0}^{A,*}(\varepsilon,\eta)(M-s)}\right) \Psi_\eta(t,s) (h_{k,0}^A(\varepsilon,\eta)(\cdot-s))(m) e^{in\eta}d\eta\\
=&(\Psi(t,s) P_s^\Z(\varepsilon,\eta) \vec{u})(m,n).
\end{align*}
Therefore, we obtain
\begin{align}\label{eq:proj-1}
&\mathcal{F}_{1,n}(W_{s,\delta}(P_s^\Z(\varepsilon,\eta_a)\vec{u}))(x,\eta)\\
=& \sum_{j \in \Z} \sum_{k=1,2}\sum_{M \in \Z} 1_{(-\varepsilon^2 \eta_a, \varepsilon^2 \eta_a)}(\eta) \left(\mathcal{F}_{1,n}(\chi_{\delta}(j-s-x)\Psi(j-x,s)\vec{u})(M,\eta) \cdot \overline{h_{k,0}^{A,*}(\varepsilon, \eta)(M-(j-x))}\right) \notag \\
& \times h_{k,0}^A(\varepsilon,\eta)(x).\notag
\end{align}
The equations \eqref{proj-Aep:eq-c} and \eqref{eq:proj-1} yield
\begin{align*}
&P_A(\varepsilon,\eta_a)W_{s,\delta}(P_s^Z(\varepsilon,\eta_a)\vec{u})(x,n)\\
=&\frac{1}{\sqrt{2\pi}} \sum_{k=1,2}\int_{-\varepsilon^2 \eta_a}^{\varepsilon^2 \eta_a} \sum_{m, j \in \Z} \sum_{l =1,2}\sum_{M \in \Z} \left(\mathcal{F}_{1,n}((\chi_{\delta}(j-s-(x+m))\Psi(j-(x+m),s)\vec{u})(M,\eta)\right. \\
& \left. \cdot  \overline{h_{l,0}^{A,*}(\varepsilon, \eta)(M-(j-(x+m)))} \right)  \left( h_{l,0}^{A}(\varepsilon, \eta)(x+m) \cdot \overline{h_{k,0}^{A,*}(\varepsilon, \eta)(x+m)}\right)h_{k,0}^{A}(\varepsilon, \eta)(x)e^{in\eta}d\eta\\
=&\frac{1}{\sqrt{2\pi}} \sum_{k=1,2}\int_{-\varepsilon^2 \eta_a}^{\varepsilon^2 \eta_a} \sum_{j \in \Z} \sum_{M \in \Z} \left(\mathcal{F}_{1,n}(\chi_{\delta}(j-s-x)\Psi(j-x,s)\vec{u})(M,\eta)\cdot  \overline{h_{k,0}^{A,*}(\varepsilon, \eta)(M-(j-x))} \right) \\
&  \times h_{k,0}^{A}(\varepsilon, \eta)(x)e^{in\eta}d\eta\\
=&\frac{1}{\sqrt{2\pi}} \sum_{k=1,2}\int_{-\varepsilon^2 \eta_a}^{\varepsilon^2 \eta_a} \sum_{ j \in \Z} \sum_{M \in \Z} \left(\mathcal{F}_{1,n}(\chi_{\delta}(j-M-s-x)\Psi(j-M-x,s)\vec{u})(j,\eta)\cdot  \overline{h_{k,0}^{A,*}(\varepsilon, \eta)(M+x))} \right) \\
&  \times h_{k,0}^{A}(\varepsilon, \eta)(x)e^{in\eta}d\eta\\
=&(P_A(\varepsilon,\eta_a)W_{s,\delta}(\vec{u}))(x,n).
\end{align*}
\end{proof}

In the following proposition, we show the exponential decay estimate for the non-resonant parts of solutions to \eqref{eq:CP-bbA}.
\begin{proposition}\label{prop:high:EvbbA}
Let $a \in (0,\frac{1}{2})$.
For $s \in \R$, $t>0$, $\kappa >\kappa_0$, $0<\varepsilon<\varepsilon_\kappa'''$ and $\vec{u} \in (\ell_{\varepsilon a,\C}^2)^3$, 
\begin{align*}
\left\| e^{-\varepsilon a t} \Psi(t+s,s)((1-P_s^\Z(\varepsilon,\eta_a))\vec{u})\right\|_{\ell^2_{\varepsilon a}} \leq C_* e^{-t \varepsilon^3 \beta_0} \left\|(1-P_s^\Z(\varepsilon,\eta_a))\vec{u}\right\|_{\ell_{\varepsilon a}^2},
\end{align*}
where $\kappa_0$, $\varepsilon'''_\cdot $, $C_*$ and $\beta_0$ are defined in Proposition $\ref{prop:SpecofLO}$.
\end{proposition}
\begin{proof}
There exists $C>0$ such that for $|\tau -t -s|<\delta <\frac{1}{2}$ and $\vec{v} \in (\ell_{\varepsilon a,\C}^2)^3$, 
\begin{align*}
\|e^{-\varepsilon a(t+s)}\Psi(t+s,s)\vec{v}\|_{\ell_{\varepsilon a}^2} \leq & (1+C\delta)^2 \|e^{-\varepsilon a \tau}\Psi(\tau,t+s) \Psi(t+s,s) \vec{v}\|_{\ell_{\varepsilon a}^2} \\
=&  (1+C\delta)^2 \|e^{-\varepsilon a \tau}\Psi(\tau,s) \vec{v}\|_{\ell_{\varepsilon a}^2}
\end{align*}
and
\begin{align*}
\left\| W_{s,\delta}(\vec{v})\right\|_{L_{\varepsilon a}^2}^2 =\int_{|\tau -s|<\delta} \|e^{-\varepsilon a \tau}\Psi(\tau,s)\vec{v}\|_{\ell_{\varepsilon a}^2}^2 \chi_\delta(\tau-s)^2 d\tau \leq (1+C\delta) ^2 \|e^{- \varepsilon as} \vec{v}\|_{\ell_{\varepsilon a}^2}^2.
\end{align*}
Therefore, by Proposition \ref{prop:GEofAep}, Lemma \ref{lem:proj-Aep}, equations \eqref{rel:Y-L} and \eqref{eq:A-Psi}, we obtain
\begin{align*}
&\left\|e^{-\varepsilon a (t+s)} \Psi(t+s,s) ((1-P_s^\Z(\varepsilon,\eta_a))\vec{u})\right\|_{\ell_{\varepsilon a}^2}^2\\
\leq & (1+C\delta)^4 \left(\inf_{|\tau -t-s|<\delta} \left\| e^{-\varepsilon a\tau} \Psi (\tau,s)((1-P_s^\Z(\varepsilon,\eta_a))\vec{u})\right\|_{\ell_{\varepsilon a}^2}^2 \right)\int_{|\tau-t-s|<\delta} \chi_\delta (\tau -t -s)^2 d\tau\\
\leq & (1+C\delta)^4 \int_{|\tau-t-s|<\delta} \left\| e^{-\varepsilon a\tau} \Psi (\tau,s)((1-P_s^\Z(\varepsilon,\eta_a))\vec{u})\right\|_{\ell_{\varepsilon a}^2}^2\chi_\delta (\tau -t -s)^2 d\tau\\
=& (1+C\delta)^4 \int_{|\tau-t-s|<\frac{1}{2}} \left\| e^{-\varepsilon a\tau} \mathcal{T}(e^{t(\partial_x+A_\varepsilon)} W_{s,\delta}((1-P_s^\Z(\varepsilon,\eta_a))\vec{u}))(\tau, \cdot, \cdot)\right\|_{\ell_{\varepsilon a}^2}^2 d\tau\\
=& (1+C\delta)^4   \left\| e^{t(\partial_x+A_\varepsilon)} (1-P_A(\varepsilon, \eta_a)) W_{s,\delta}((1-P_s^\Z(\varepsilon,\eta_a))\vec{u}))\right\|_{L_{\varepsilon a}^2}^2 \\
\leq & (1+C\delta)^6C_*^2e^{-2t\varepsilon^3 \beta_0} \left\|e^{-\varepsilon a s}(1-P_s^\Z(\varepsilon,\eta_a))\vec{u})\right\|_{\ell_{\varepsilon a}^2}^2
\end{align*}
for $|\tau -t -s|<\delta <\frac{1}{2}$ and $\vec{u} \in (\ell_{\varepsilon a,\C}^2)^3$.
Since $0<\delta<\frac{1}{2}$ is arbitrary, the conclusion holds.
\end{proof}

Let 
\begin{align*}
E_1=
\begin{pmatrix}
(e^{\partial_m}-1)^{-1} & 0&0\\
0& 0& 1
\end{pmatrix}
,\quad 
E_2=
\begin{pmatrix}
e^{\partial_m}-1 &0\\
e^{\partial_n}-1 & 0\\
0 & 1
\end{pmatrix}.
\end{align*}
Then, by the definition \eqref{def:bbL}, we have
\begin{align}\label{eq:LandA-1}
\bbLe (t)=c_\varepsilon E_1 \mathbb{A}_\varepsilon (c_\varepsilon t)E_2,
 \quad 
E_2 \bbLe (t) =c_\varepsilon \mathbb{A}_\varepsilon (c_\varepsilon t) E_2.
\end{align}
If $\vec{u}={}^t\!(u_1,u_2,u_3)$ satisfies $(e^{\partial_m}-1)u_2=(e^{\partial_n}-1)u_1$, then 
\begin{align}\label{eq:LandA-2} 
\bbLe (t) E_1 \vec{u}=c_\varepsilon E_1 \mathbb{A}_\varepsilon (c_\varepsilon t)\vec{u}.
\end{align}
By equations \eqref{eq:LandA-1} and \eqref{eq:LandA-2}, we obtain 
\begin{align}
E_2 \Psi^{\bbLe}(t,s)=\Psi(c_\varepsilon t, c_\varepsilon s)E_2,\label{eq:E2PsiL}\\
\Psi^{\bbLe}(t,s)E_1\vec{u}=E_1\Psi(c_\varepsilon t, c_\varepsilon s)\vec{u}, \label{eq:E1PsiL}
\end{align}
for $\vec{u}={}^t\!(u_1,u_2,u_3)$ with $(e^{\partial_m}-1)u_2=(e^{\partial_n}-1)u_1$.
Let
\begin{align*}
E_2(\eta)=
\begin{pmatrix}
e^{\partial_m}-1 &0\\
e^{i\eta}-1 & 0\\
0 & 1
\end{pmatrix}.
\end{align*}
For $\vec{u}(m,\eta)={}^t\!(u_1(m,\eta),u_2(m,\eta), u_3(m,\eta))$ with $(e^{\partial_m}-1)u_2(m,\eta)=(e^{i\eta}-1)u_1(m,\eta)$, we have $E_2(\eta)E_1 \vec{u}=\vec{u}$ which yields $E_2(\eta)E_1( h_{k,0}^A(\varepsilon,\eta)(\cdot -s))= h_{k,0}^A(\varepsilon,\eta)(\cdot -s)$ for $k \in \{1,2\}$.
Therefore, we have
\begin{align*}
E_2E_1 P_s^Z(\varepsilon,\eta_a)=P_s^Z(\varepsilon,\eta_a), \quad (E_1P_s^Z(\varepsilon,\eta_a)E_2)^2=E_1P_s^Z(\varepsilon,\eta_a)E_2.
\end{align*}
Since the condition $(e^{\partial_m}-1)u_2(m,\eta)=(e^{i\eta}-1)u_1(m,\eta)$ is invariant by the flow map $\Psi(t,s)$, equations \eqref{eq:E2PsiL} and \eqref{eq:E1PsiL} yields
\begin{align*}
E_1P_t^\Z (\varepsilon, \eta_a) E_2 \Psi^{\bbLe}(t,s)= \Psi^{\bbLe}(t,s)E_1P_s^\Z (\varepsilon, \eta_a) E_2 .
\end{align*}

In the following Theorem, we prove the exponential decay estimate for the non-resonant part of solutions to the linearized equation \eqref{eq:L2DFPU}.
\begin{theorem}\label{thm:est:high}
Let $a \in (0,\frac{1}{2})$. For $s \in \R$, $t>0$,  $0<\varepsilon<\varepsilon_{2\kappa_0}'''$ and $\vec{q}_0 \in X_{\varepsilon a}$,
\begin{align*}
\norm{e^{-\varepsilon a c_\varepsilon t} \Psi^{\bbLe}(t+s,s)(1-E_1P_{c_\varepsilon s}^\Z(\varepsilon,\eta_a)E_2) \vec{q}_0}_{X_{\varepsilon a}}\leq C_* e^{-c_\varepsilon t\varepsilon^3 \beta_0}\norm{(1-E_1P_{c_\varepsilon s}^\Z(\varepsilon,\eta_a)E_2) \vec{q}_0}_{X_{\varepsilon a}},
\end{align*}
where  $\kappa_0$, $\varepsilon'''_\cdot $, $C_*$ and $\beta_0$ are defined in Proposition $\ref{prop:SpecofLO}$.
\end{theorem}
\begin{proof}
Since $E_1E_2$ is the identity matrix, 
by Proposition \ref{prop:high:EvbbA}, equation \eqref{eq:E2PsiL} and 
\begin{align*}
\norm{E_1}_{(\ell^2_{\varepsilon a,\C})^3 \to X_{\varepsilon a}}=\norm{E_2}_{X_{\varepsilon a} \to (\ell^2_{\varepsilon a,\C})^3}=1,
\end{align*}
 we obtain
\begin{align*}
&\norm{e^{-\varepsilon a c_\varepsilon t} \Psi^{\bbLe}(t+s,s)(1-E_1P_{c_\varepsilon s}^\Z(\varepsilon,\eta_a)E_2) \vec{q}_0}_{X_{\varepsilon a}}\\
=& \norm{E_1 e^{-\varepsilon a c_\varepsilon t} \Psi(c_\varepsilon(t+s),c_\varepsilon s)E_2 (1-E_1P_{c_\varepsilon s}^\Z(\varepsilon,\eta_a)E_2) \vec{q}_0}_{X_{\varepsilon a}}\\
\leq &C_*  e^{-c_\varepsilon t \varepsilon^3 \beta_0} \norm{(1-E_1P_{c_\varepsilon s}^\Z(\varepsilon,\eta_a)E_2) \vec{q}_0}_{X_{\varepsilon a}}.
\end{align*}

\end{proof}

\begin{remark}
If initial data $\vec{q}_0$ satisfies $E_1P_{c_\varepsilon s}^\Z(\varepsilon,\eta_a)E_2\vec{q}_0=0$, then the solution of the linearized equation \eqref{eq:L2DFPU} decays exponentially.
Therefore, $E_1P_{c_\varepsilon s}^\Z(\varepsilon,\eta_a)E_2\vec{q}_0=0$ is the stability condition of \eqref{eq:L2DFPU} corresponding to the stability condition of 1D linearized FPU lattice in \cite{FP04III}.
\end{remark}

\subsection{Asymptotic profile of the resonant modes of solutions to the linearized equation \eqref{eq:L2DFPU}}
In this subsection, we show the asymptotic profile of the resonant modes of solutions to the linearized equation \eqref{eq:L2DFPU}.

Let
\begin{align*}
f_k(\varepsilon,\eta)(x)=E_1 h_{k,0}^A(\varepsilon,\eta)(x), \quad 
f_k^*(\varepsilon,\eta)(x)=E_2(\eta)^* h_{k,0}^{A,*}(\varepsilon,\eta)(x)
\end{align*}
for $x \in \R$ and $\Psi^{\bbLe}_\eta(t,s)$ be the solution mapping of 
\begin{align*}
\begin{cases}
\partial_t \vec{q}=\bbLe(t,\eta) \vec{q},\\
\vec{q}(s, \cdot)={}^t\!(q_{0}(\cdot),p_{0}(\cdot)),
\end{cases}
\end{align*}
where $k \in \{1,2\}$ and
\begin{align*}
\bbLe(t,\eta) = c_\varepsilon  E_1\mathbb{A}_\varepsilon(c_\varepsilon t,\eta)E_2.
\end{align*}
Then, by equations \eqref{eq:GEofAep-1} and \eqref{eq:LandA-1}, we have
\begin{align*}
&\Psi^{\bbLe}_\eta(t,s)
\vec{f}(\varepsilon,\eta)(\cdot-c_\varepsilon s)
=
e^{(t-s) c_\varepsilon \mathbb{M}(\varepsilon, \eta)} 
\vec{f}(\varepsilon,\eta)(\cdot-c_\varepsilon t),\\
&\Psi^{\bbLe}_\eta(t,s)^*
\vec{f}^*(\varepsilon,\eta)(\cdot-c_\varepsilon s)
=
e^{(t-s) c_\varepsilon \mathbb{M}(\varepsilon, \eta)^*} 
\vec{f}^*(\varepsilon,\eta)(\cdot-c_\varepsilon t),
\end{align*}
where 
\begin{align*}
\vec{f}(\vep,\eta)(x)=
\begin{pmatrix}
f_1(\varepsilon,\eta)(x)\\
f_2(\varepsilon,\eta)(x)
\end{pmatrix}, \quad 
\vec{f}^*(\vep,\eta)(x)=
\begin{pmatrix}
f_1^*(\varepsilon,\eta)(x)\\
f_2^*(\varepsilon,\eta)(x)
\end{pmatrix}
\end{align*}
for $x \in \R$.
Then, we have the following lemma.
\begin{lemma}\label{lem:evenf}
Let $a \in (0,\frac{1}{2})$.  There exists $C>0$ such that for $0<\varepsilon < \varepsilon_{2\kappa_0}'''$, $s\in \R$ and $k \in \{1,2\}$, 
\begin{align}
&\sup_{\eta \in (-\vep ^2 \eta_a, \vep^2 \eta_a)} (\|e^{-\vep a s} f_k(\vep,\eta)(\cdot -s)\|_{X_{\varepsilon a}^\eta}+\|e^{\vep a s} f_k^*(\vep,\eta)(\cdot -s)\|_{(X_{\varepsilon a}^\eta)^*})<C,\label{eq:evenf-1}\\
&\lim_{\eta \to 0} \vep^4 \eta^{-2}\norm{e^{-\vep a c_\vep s} \left(f_k(\varepsilon,\eta)(\cdot-c_\varepsilon s)-
f_k(\varepsilon,0)(\cdot-c_\varepsilon s)
\right)}_{X_{\varepsilon a}^\eta}<C,\label{eq:evenf-2}\\
&\lim_{\eta \to 0} \vep^4 \eta^{-2}\norm{e^{\vep a c_\vep s} \left(f_k^*(\varepsilon,\eta)(\cdot-c_\varepsilon s)-f_k^*(\varepsilon,0)(\cdot-c_\varepsilon s)
\right)}_{(X_{\varepsilon a}^\eta)^*}<C,\label{eq:evenf-3}
\end{align}
where $\kappa_0$, $\varepsilon'''_\cdot $, $C_*$ and $\beta_0$ are defined in Proposition $\ref{prop:SpecofLO}$, 
\begin{align*}
&f_1(\varepsilon,0)(\cdot-c_\varepsilon s)
=\vep^{-\frac{5}{2}} \partial_x \vec{r}_{c_\vep}(\cdot - c_\vep t),\\
&f_2(\varepsilon,0)(\cdot-c_\varepsilon s)
=-2\varepsilon^{\frac{1}{2}} \Lambda_1(\varepsilon,0)c_\varepsilon \partial_c \vec{r}_{c_\vep}(\cdot - c_\vep t),\\
&f_1^*(\varepsilon,0)(\cdot-c_\varepsilon s)=\iota_\vep^{-1} 
\begin{pmatrix}
c_\vep^{-2} \vep^{\frac{3}{2}} (e^{\partial_x}-1) \partial_x^{-1}(V'(r_{c_\vep})-c_\vep V''(r_{c_\vep})\partial_cr_{c_{\vep}})(\cdot -c_\vep s)\\
\vep^{\frac{3}{2}}  \partial_cr_{c_\vep}(\cdot-c_\vep s)
\end{pmatrix},\\
&f_2^*(\varepsilon,0)(\cdot-c_\varepsilon s)=(2 c_\vep \Lambda(\vep,0) \iota_\vep)^{-1}
\begin{pmatrix}
-c_\vep^{-1}\vep^{-\frac{3}{2}} (e^{\partial_x}-1)V'(r_{c_\vep})(\cdot -c_\vep s)\\
\vep^{-\frac{3}{2}} \partial_x r_{c_\vep}(\cdot-c_\vep s)
\end{pmatrix},\\
&\norm{{}^t\!(u,v)}_{X_{\varepsilon a}^\eta}=\left( \norm{(e^{\partial_m}-1)u}_{\ell_{\varepsilon a}^2}^2 +\norm{(e^{i\eta}-1)u}_{\ell_{\varepsilon a}^2}^2+\norm{v}_{\ell_{\varepsilon a}^2}^2 \right)^\frac{1}{2},\\
&\norm{{}^t\!(u,v)}_{(X_{\varepsilon a}^\eta)^*}=\left( \inf \left\{ \left. \norm{(e^{\partial_m}-1)^{-1}u_1}_{\ell_{-\varepsilon a}^2}^2 +\norm{(e^{i\eta}-1)^{-1}u_2}_{\ell_{-\varepsilon a}^2}^2  \right| u=u_1+u_2\right\}+\norm{v}_{\ell_{-\varepsilon a}^2}^2 \right)^\frac{1}{2}.\\
\end{align*}
\end{lemma}
\begin{proof}
Inequality \eqref{est:Linftyl2} and the definition $f_k$ and $f_k^*$ yields inequality \eqref{eq:evenf-1}.
By Proposition \ref{prop:GEofBep}, the regularity of $h_{k,0}(\varepsilon,\eta)$ and $h_{k,0}^{*}(\varepsilon,\eta)$ around $\eta=0$ and the evenness of $f_k(\varepsilon,\eta)$ and $f_k(\varepsilon,\eta)^*$ with respect to $\eta$, we obtain inequalities \eqref{eq:evenf-2} and \eqref{eq:evenf-3}.
\end{proof}

We define $\vec{\gamma}_\varepsilon={}^t\!(\gamma_{1,\varepsilon} ,\gamma_{2,\varepsilon} )$ and
\begin{align*}
\gamma_{k,\varepsilon} (t,s,\eta,\vec{q}_0)= \sum_{M \in \Z}( \Psi^{\bbLe}_\eta(t,s) (\mathcal{F}_{1,n}\vec{q}_0))(M,\eta) \cdot  \overline{f_k^*(\varepsilon,\eta)(M-c_\varepsilon t)}
\end{align*}
for $k \in \{1,2\}$ and $\vec{q}_0 \in X_{\varepsilon a}$. Then, we have
\begin{align}\label{eq:gammaM}
\partial_t \vec{\gamma}_\varepsilon(t,s,\eta,\vec{q}_0)
=
c_\varepsilon \mathbb{M}(\varepsilon,\eta)^*
\vec{\gamma}_\varepsilon(t,s,\eta,\vec{q}_0)
\end{align}
and
\begin{align*}
\vec{\gamma}_\varepsilon(t,s,\eta,\vec{q}_0)
=e^{c_\varepsilon (t-s) \mathbb{M}(\varepsilon,\eta)^*}
\vec{\gamma}_\varepsilon(s,s,\eta,\vec{q}_0).
\end{align*}

Let $\nu_{1,\varepsilon}=\Lambda_1(\varepsilon,0)$, $\nu_{2,\varepsilon}=\im (\partial_\eta \Lambda_1)(\varepsilon,0)$, $\nu_{3,\varepsilon}=\partial_\eta^2 \Lambda_1(\varepsilon,0)$, 
\begin{align*}
\mathbb{M}_0(\varepsilon,\eta)=
\begin{pmatrix}
-\varepsilon^{-1} \eta^2  \nu_{2,\varepsilon} & -\frac{\eta^2}{2\varepsilon} \nu_{1,\varepsilon}-\frac{\eta^4}{4\varepsilon^5} \nu_{3,\varepsilon}\\
2\varepsilon^3 \nu_{1,\varepsilon} +\varepsilon^{-1}\eta^2 \nu_{3,\varepsilon} & -\varepsilon^{-1} \eta^2 \nu_{2,\varepsilon}
\end{pmatrix}
\end{align*}
and
\begin{align}\label{eq:coef_g}
\vec{\gamma}^0_\varepsilon(t,s,\eta,\vec{q}_0)=
\begin{pmatrix}
\vec{\gamma}^0_{1,\varepsilon}(t,s,\eta,\vec{q}_0)\\
\vec{\gamma}^0_{2,\varepsilon}(t,s,\eta,\vec{q}_0)
\end{pmatrix}
=e^{c_\varepsilon (t-s) \mathbb{M}_0(\varepsilon,\eta)^*}
\begin{pmatrix}
\sum_{M \in \Z}(\mathcal{F}_{1,n}\vec{q}_0)(M,\eta) \cdot  \overline{f_1^*(\varepsilon,0)(M-c_\varepsilon s)}\\
\sum_{M \in \Z}(\mathcal{F}_{1,n}\vec{q}_0)(M,\eta) \cdot  \overline{f_2^*(\varepsilon,0)(M-c_\varepsilon s)}
\end{pmatrix}.
\end{align}
Then, by Lemma \ref{lem:expan-lambda}, we have $\nu_{1,\vep},\nu_{2,\vep}>0$ and $\nu_{3,\vep} \in \R$ for small $\vep>0$.

We define 
\begin{align*}
\norm{\vec{\gamma}}_{E}=\left(\norm{\frac{\eta}{2\varepsilon^2}\gamma_1(\eta)}_{L^2_\eta(-\varepsilon^2 \eta_a,\varepsilon^2 \eta_a)}^2+\norm{\gamma_2(\eta)}_{L^2_\eta(-\varepsilon^2 \eta_a,\varepsilon^2 \eta_a)}^2\right)^{\frac{1}{2}}
\end{align*}
for $\vec{\gamma}={}^t\!(\gamma_1,\gamma_2) \in (L^2_\eta(-\varepsilon^2 \eta_a,\varepsilon^2 \eta_a))^2$.

In the following lemma, we show the decay of $\vec{\gamma}_\varepsilon$ and $\vec{\gamma}_\varepsilon^0$.
\begin{lemma}\label{lem:decayofga}
Let $a \in (0,\frac{1}{2})$.  There exists $\vep^{(4)}>0$ such that for $0<\varepsilon < \vep^{(4)}$ and $k \geq 0$, there exists $C_k>0$ such that for $s<t$ and $\vec{q}_0 \in X_{\varepsilon a}$, 
\begin{align*}
\norm{|\vep^{-2}\eta|^k\vec{\gamma}_{\varepsilon}(t,s,\eta,\vec{q}_0)}_{E} \leq C_k (1+\varepsilon^3 (t-s))^{-\frac{k}{2}}\norm{\vec{\gamma}_{\varepsilon}(s,s,\eta,\vec{q}_0)}_{E},\\
\norm{|\vep^{-2}\eta|^k\vec{\gamma}_{\varepsilon}^0(t,s,\eta,\vec{q}_0)}_{E} \leq C_k (1+\varepsilon^3 (t-s))^{-\frac{k}{2}}\norm{\vec{\gamma}_{\varepsilon}^0(s,s,\eta,\vec{q}_0)}_{E}.
\end{align*}
\end{lemma}
\begin{proof}
Let 
\begin{align*}
e(t,s,\eta)=\left| \frac{\eta}{2\varepsilon^2} \gamma_{1,\varepsilon}(t,s,\eta,\vec{q}_0)\right|^2+\left| \gamma_{2,\varepsilon}(t,s,\eta,\vec{q}_0)\right|^2.
\end{align*}
By \eqref{eq:gammaM}, we have
\begin{align*}
\partial_t e(t,s,\eta)=-2\vep c_\vep\eta  \im \Lambda_1(\vep,\vep^{-2}\eta) e(t,s,\eta)
\end{align*}
which yields 
\begin{align*}
e(t,s,\eta)=e^{-2(t-s)\vep c_\vep \eta \im \Lambda_1(\vep,\vep^{-2}\eta)}e(s,s,\eta).
\end{align*}
Therefore, by the inequality
\begin{align*}
\eta \im \Lambda_1(\vep,\vep^{-2}\eta) \geq \frac{\nu_{2,\vep}}{2} \vep^{-2}\eta^2 
\end{align*}
for $|\eta|\leq \vep ^2 \eta_a$, we obtain
\begin{align*}
\norm{|\vep^{-2}\eta|^k\vec{\gamma}_{\varepsilon}(t,s,\eta,\vec{q}_0)}_{E}^2
\lesssim & \int_{-\vep^2 \eta_a}^{\vep^2 \eta_a}|\vep^{-2}\eta|^{2k}e^{-2(t-s)\vep c_\vep \eta \im \Lambda_1(\vep,\vep^{-2}\eta)}e(s,s,\eta) d\eta\\
\lesssim  & \left| \eta_a^{-2} +\vep^3 c_\vep (t-s) \nu_{2,\vep} \right|^{-k}\norm{\vec{\gamma}_\varepsilon(s,s,\eta,\vec{q}_0)}_{E}^2.
\end{align*}
By the same argument, we obtain the estimate for $\vec{\gamma}_\varepsilon^0$.
\end{proof}

In the following lemma, we show $\vec{\gamma}_\varepsilon^0$ is a top term of $\vec{\gamma}_\vep$.
\begin{lemma}\label{lem:TTofga}
Let $a \in (0,\frac{1}{2})$.  For $0<\varepsilon < \vep^{(4)}$ and $0\leq k \leq 1$, there exists $C_k'>0$ such that for $s<t$ and $\vec{q}_0 \in X_{\varepsilon a}$, 
\begin{align*}
&\norm{\norm{e^{-\vep a c_\vep (t-s)} |\vep^{-2}\eta|^k\left(\vec{\gamma}_\vep(t,s,\eta,\vec{q}_0)\cdot \vec{f}(\vep,\eta)(\cdot-c_\vep t)-\vec{\gamma}_\vep^0(t,s,\eta,\vec{q}_0)\cdot \vec{f}(\vep,0)(\cdot-c_\vep t)\right)}_{X_{\vep a}^\eta}}_{L^2_\eta(-\varepsilon^2 \eta_a,\varepsilon^2 \eta_a)} \\
\leq &C_k' (1+\varepsilon^3 (t-s))^{-\frac{k}{2}-\frac{1}{4}}\norm{\vec{q}_0}_{X_{\vep a}}.
\end{align*}
\end{lemma}

\begin{proof}
The definition of $\mathbb{M}_0(\vep,\eta)$ yields
\begin{align}\label{eq:lem:TTofga-1}
e^{c_\vep t \mathbb{M}_0(\vep,\eta)^*}=e^{-\vep^{-1}c_\vep t \eta^2 \nu_{2,\vep}} 
\begin{pmatrix}
\cos ((\eta \vep \nu_{1,\vep} + \frac{\eta^3}{2 \vep^3} \nu_{3,\vep})c_\vep t) &  \frac{2 \vep^2}{\eta} \sin ((\eta \vep \nu_{1,\vep} + \frac{\eta^3}{2 \vep^3} \nu_{3,\vep})c_\vep t) \\
- \frac{\eta}{2 \vep^2} \sin ((\eta \vep \nu_{1,\vep} + \frac{\eta^3}{2 \vep^3} \nu_{3,\vep})c_\vep t)  & \cos ((\eta \vep \nu_{1,\vep} + \frac{\eta^3}{2 \vep^3} \nu_{3,\vep}) c_\vep t)
\end{pmatrix}
\end{align}
By the evenness of $\mathbb{M}(\varepsilon,\eta)$, we have
\begin{align}\label{eq:lem:TTofga-2}
\mathbb{M}(\varepsilon,\eta)=\mathbb{M}_0(\varepsilon,\eta)+
\begin{pmatrix}
\varepsilon^3 O((\varepsilon^{-2} \eta)^4) & \varepsilon^3 O((\varepsilon^{-2} \eta)^6)\\
\varepsilon^3 O((\varepsilon^{-2} \eta)^4) & \varepsilon^3 O((\varepsilon^{-2} \eta)^4)
\end{pmatrix}.
\end{align}
By the variation of constants formula, Lemma \ref{lem:evenf} and \ref{lem:decayofga} and  equations \eqref{eq:lem:TTofga-1} and \eqref{eq:lem:TTofga-2}, we obtain 
\begin{align*}
&\norm{\norm{e^{-\vep a c_\vep (t-s)} |\vep^{-2}\eta|^k\left(\vec{\gamma}_\vep(t,s,\eta,\vec{q}_0)\cdot \vec{f}(\vep,\eta)(\cdot-c_\vep t)-\vec{\gamma}_\vep^0(t,s,\eta,\vec{q}_0)\cdot \vec{f}(\vep,0)(\cdot-c_\vep t)\right)}_{X_{\vep a}^\eta}}_{L^2_\eta(-\varepsilon^2 \eta_a,\varepsilon^2 \eta_a)}\\
 \lesssim & \norm{e^{\vep a c_\vep s}|\vep^{-2}\eta|^{k+2}\vec{\gamma}_\vep(t,s,\eta,\vec{q}_0)}_{L^2_\eta(-\varepsilon^2 \eta_a,\varepsilon^2 \eta_a)}\\
& +\norm{e^{\vep a c_\vep s}|\vep^{-2}\eta|^k e^{c_\vep (t-s) \mathbb{M}_0(\vep,\eta)^*}(\vec{\gamma}_\vep(s,s,\eta,\vec{q}_0)-\vec{\gamma}_\vep^0(s,s,\eta,\vec{q}_0))}_{L^2_\eta(-\varepsilon^2 \eta_a,\varepsilon^2 \eta_a)}\\
& +\int_s^t \norm{e^{\vep a c_\vep s}|\vep^{-2}\eta|^k e^{c_\vep (t-\tau)\mathbb{M}_0(\varepsilon,\eta)^*} (\mathbb{M}(\varepsilon,\eta)^*-\mathbb{M}_0(\varepsilon,\eta)^*)\vec{\gamma}_\vep(\tau,s,\eta,\vec{q}_0)}_{L^2_\eta(-\varepsilon^2 \eta_a,\varepsilon^2 \eta_a)} d\tau\\
\lesssim & (1+\varepsilon^3 (t-s))^{-\frac{k}{2}-\frac{1}{2}}  \norm{e^{\vep a c_\vep s}(|\vep^{-2}\eta|+1)\vec{\gamma}_\vep(s,s,\eta,\vec{q}_0)}_{E}\\
&+ (1+\varepsilon^3 (t-s))^{-\frac{k}{2}-\frac{1}{2}}\norm{e^{\vep a c_\vep s}(|\vep^{-2}\eta|^{-1}+|\vep^{-2}\eta|^{-2})(\vec{\gamma}_\vep(s,s,\eta,\vec{q}_0)-\vec{\gamma}_\vep^0(s,s,\eta,\vec{q}_0)) }_{E}\\
&+ \vep^3 \int_s^t  (1+\varepsilon^3 (t-\tau))^{-\frac{k}{2}-\frac{3}{8}} (1+\varepsilon^3(\tau-s))^{-\frac{7}{8}}\norm{e^{\vep a c_\vep s}\vec{\gamma}_\vep(s,s,\eta,\vec{q}_0)}_Ed\tau\\
\lesssim & (1+\varepsilon^3 (t-s))^{-\frac{k}{2}-\frac{1}{4}}\norm{\vec{q}_0}_{X_{\vep a}}.
\end{align*}

\end{proof}
In the following proposition, we prove the first-order term of solutions to \eqref{eq:L2DFPU} is described by solutions to a linearized damped Boussinesq equation with a higher-order dispersive term.
\begin{proposition}\label{prop:aroundzero}
Let $a \in (0,\frac{1}{2})$.  For $0<\varepsilon < \vep^{(4)}$, $s<t$ and $\vec{q}_0 \in X_{\varepsilon a}$, 
\begin{align}
\norm{e^{-\vep a c_\vep (t-s)} \left(\Psi^{\mathbb{L}_\vep}(t,s)(E_1P_{c_\vep s}(\vep,\eta_a)E_2\vec{q}_0)-(U(t,s)\vec{q}_0)\cdot \vec{f}(\vep,0)(\cdot-c_\vep t)\right)}_{X_{\vep a}}\lesssim (1+\varepsilon^3 (t-s))^{-\frac{1}{4}}\norm{\vec{q}_0}_{X_{\vep a}},\label{eq:aroundzero-1}\\
\norm{e^{-\vep a c_\vep (t-s)} \left(\Psi^{\mathbb{L}_\vep}(t,s)(E_1P_{c_\vep s}(\vep,\eta_a)E_2\vec{q}_0)-(U(t,s)\vec{q}_0)\cdot \vec{f}(\vep,0)(\cdot-c_\vep t)\right)}_{X_{\vep a, \infty}}\lesssim (1+\varepsilon^3 (t-s))^{-\frac{1}{2}}\norm{\vec{q}_0}_{X_{\vep a}},\label{eq:aroundzero-2}
\end{align}
where $(U(t,s)\vec{q}_0)(n)={}^t\!(u_1,u_2)(t,s,n)$ and ${}^t\!(u_1,u_2)(t,s,y)$ is the solution to 
\begin{align}
&\begin{cases}
c_\vep^{-1} \partial_t u_1=\vep^{-1} \nu_{2,\vep}\partial_y^2u_1+2\vep^3 \nu_{1,\vep}u_2-\vep^{-1}\nu_{3,\vep}\partial_y^2u_2,\\
c_\vep^{-1} \partial_t u_2=\frac{\nu_{1,\vep}}{2\vep} \partial_y^2 u_1- \frac{\nu_{3,\vep}}{4\vep^5}\partial_y^4u_1+\vep^{-1}\nu_{2,\vep}\partial_y^2 u_2\\
u_k(s,s,y)=\frac{1}{\sqrt{2\pi}} \int_{-\vep^2 \eta_a}^{\vep^2 \eta_a} \gamma_{k,\vep}^0(s,s,\eta,\vec{q}_0)e^{iy\eta}d\eta, \quad (k \in \{1,2\}),
\end{cases}\label{eq:l.o.t.}.
\end{align}
\end{proposition}
\begin{proof}
For $\vec{q}_0 \in X_{\varepsilon a}$ and positive integer $N$, $u_k(s,y) \in H^N(\R)$.
The symbol of the right hand side of equation \eqref{eq:l.o.t.} is $\mathbb{M}_0(\vep,\eta)^*$ and the real parts of the eigenvalues of $\mathbb{M}_0(\vep,\eta)^*$ are non-positive.
Therefore, there exists a unique solution ${}^t\!(u_1,u_2) \in C([s,\infty), H^N(\R))$ to  \eqref{eq:l.o.t.} and 
\begin{align*}
{}^t\!(u_1,u_2)(t,s,y) = \frac{1}{\sqrt{2\pi}} \int_{-\vep^2 \eta_a}^{\vep^2 \eta_a} \vec{\gamma}_\vep^0(t,s,\eta,\vec{q}_0) e^{iy\eta}d\eta.
\end{align*}
Since
\begin{align}
&\Psi^{\mathbb{L}_\vep}(t,s)(E_1P_{c_\vep s}(\vep,\eta_a)E_2\vec{q}_0)(m,n)-(U(t,s)\vec{q}_0)(n)\cdot \vec{f}(\vep,0)(m-c_\vep t)\label{eq:aroundzero-3}\\
=&\frac{1}{\sqrt{2\pi}} \int_{-\vep^2 \eta_a}^{\vep^2 \eta_a} \left( \vec{\gamma}_\vep(t,s,\eta,\vec{q}_0)\cdot \vec{f}(\vep,\eta)(m-c_\vep t)-  \vec{\gamma}_\vep^0(t,s,\eta,\vec{q}_0)\cdot \vec{f}(\vep,0)(m-c_\vep t)\right)e^{in\eta}d\eta,\notag
\end{align}
by Lemma \ref{lem:TTofga} with $k=0$, we have estimate \eqref{eq:aroundzero-1}.
Applying Lemma \ref{lem:TTofga} with $k=0, 1$ and the Gagliardo--Nirenberg--Sobolev inequality to equation \eqref{eq:aroundzero-3}, we obtain  \eqref{eq:aroundzero-2}.
\end{proof}

We define 
\begin{align*}
&Z_{l}=\{{}^t\!(u,v): \Z \to \C^2 \mid \norm{{}^t\!(u,v) }_{Z_{l}}<\infty\},\\
&\norm{{}^t\!(u,v) }_{Z_{ l}}=\left( \sum_{n \in\Z} (1+|n|^2)^l(|u(n)|^2+ |v(n)|^2)\right)^{\frac{1}{2}}.
\end{align*}
In the following lemma, we derive the leading-order term for solutions to a linearized damped Boussinesq equation with a higher-order dispersive term.
\begin{lemma}\label{lem:ttoinf}
Let $a \in (0,\frac{1}{2})$.  For $0<\varepsilon < \vep^{(4)}$, there exists $C_\vep'>0$ such that $\vec{q}_0 \in Z_{\vep a, 3}$ and $t>s$, 
\begin{align*}
 \norm{e^{\vep a c_\vep s}\left( U(t,s)\vec{q}_0-
\begin{pmatrix}
\sqrt{2\pi}\vep^2 \gamma_{2,\vep}^0(s,s,0,\vec{q}_0)\\
0
\end{pmatrix} 
\right)}_{Z_{-3}}\leq C_\vep' (1+t-s)^{-\frac{1}{4}} \norm{\vec{q}_0}_{Z_{\vep a, 3}} ,
\end{align*}
where $U(t,s)\vec{q}_0$ is defined by Proposition \ref{prop:aroundzero}.
\end{lemma}
\begin{proof}
We note that for each $k\geq 0$, $\vec{q}_0 \in Z_{\vep a, k} $ implies $\gamma(s,s,\cdot, \vec{q}_0) \in H^k(\mathbb{T})$.
Since
\begin{align*}
(U(t,s)\vec{q}_0)(n)=\frac{1}{\sqrt{2\pi}}\int_{-\vep^2 \eta_a}^{\vep^2 \eta_a} e^{c_\vep (t-s) \mathbb{M}_0(\vep,\eta)^*} \vec{\gamma}_\vep^0(s,s,\eta,\vec{q}_0) e^{in\eta}d\eta,
\end{align*}
by \eqref{eq:lem:TTofga-1}, we obtain
\begin{align}
&\int_{-\vep^2 \eta_a}^{\vep^2 \eta_a} \left| e^{c_\vep (t-s) \mathbb{M}_0(\vep,\eta)^*} \vec{\gamma}_\vep^0(s,s,\eta,\vec{q}_0)\right. \label{eq:ttoinf-1}\\
 &-\left.
\begin{pmatrix}
e^{-\vep^{-1} c_\vep (t-s) \eta^2 \nu_{2,\vep}}\frac{2\vep^2}{\eta}\sin((\eta \vep \nu_{1,\vep}+\frac{\eta^3}{2\vep^3} \nu_{3,\vep})c_\vep (t-s)) \gamma_{2,\vep}^0(s,s,\eta,\vec{q}_0)\\
0
\end{pmatrix}\right|^2 d\eta\notag \\
\lesssim & \int_{-\vep^2 \eta_a}^{\vep^2 \eta_a} e^{-\vep^{-1} c_\vep (t-s) \eta^2 \nu_{2,\vep}} d\eta \norm{e^{-\vep a c_\vep s} \vec{q}_0}_{Z_{\vep a, 1}}^2 \lesssim (\vep^2 \eta_a+\sqrt{\vep}(t-s)^{\frac{1}{2}} )e^{-2\vep a c_\vep s}\norm{\vec{q}_0}_{Z_{\vep a,1}}^2 .\notag 
\end{align}
The $C^2$-regularity of $\gamma_{2,\vep}^0(s,s,\eta,\vec{q}_0)$ with respect to $\eta$ follows $\vec{q}_0 \in Z_{\vep a,3}$.
Let $F(\eta)=\gamma_{2,\vep}^0(s,s,\eta,\vec{q}_0)e^{in \eta}$.
Applying the method of stationary phase, we obtain there exists $C_\vep>0$ such that 
\begin{align}
&\left| \int_{-\vep^2 \eta_a}^{\vep^2 \eta_a}e^{-\vep^{-1} c_\vep (t-s) \eta^2 \nu_{2,\vep}}\sin\left(\left(\eta \vep \nu_{1,\vep}+\frac{\eta^3}{2\vep^3} \nu_{3,\vep}\right)c_\vep (t-s)\right)\frac{2\vep^2}{\eta}(F(\eta)-F(0)) d\eta \right| \label{eq:ttoinf-2}\\
\leq &\left| \int_{-\vep^2 \eta_a}^{\vep^2 \eta_a}e^{(\vep^{-2}\eta \nu_{1,\vep}-(\vep^{-2}  \eta)^2 \nu_{2,\vep}+(\vep^{-2}\eta)^3\nu_{3,\vep})\vep^3 c_\vep(t-s)}\frac{2\vep^2}{\eta}(F(\eta)-F(0)) d\eta \right| \notag\\
+&\left| \int_{-\vep^2 \eta_a}^{\vep^2 \eta_a}e^{(-\vep^{-2}\eta \nu_{1,\vep}-(\vep^{-2}  \eta)^2 \nu_{2,\vep}-(\vep^{-2}\eta)^3\nu_{3,\vep})\vep^3 c_\vep(t-s)}\frac{2\vep^2}{\eta}(F(\eta)-F(0)) d\eta \right| \notag\\
\leq & C_\vep (1+n^2)(1+t-s)^{-1}e^{-\vep a c_\vep s}\norm{\vec{q}_0}_{Z_{\vep a,3}}.\notag 
\end{align}
If a function $g(t,\eta)$ satisfies there exists $C>0$ such that
\begin{align}
\sup_{t\geq 1} \frac{1}{t} \int_0^{\vep^2\eta_a} |\partial_\eta^2 g(t,\eta)|d\eta+\max_{ k=0,1}\sup_{t\geq 1}(|t^{-k}\partial_\eta^k g(t,\vep^2\eta_a)|+|t^{-k}\partial_\eta^k g(t,0)|)\leq C, \label{eq:tto-1}
\end{align}
then 
\begin{align}
&\int_0^{\vep^2 \eta_a} g(t,\eta) e^{\alpha \eta t i} d\eta \label{eq:tto-3}\\
=&\frac{1}{\alpha ti}[e^{\alpha \eta t i}g(\eta,t)]_0^{\vep^2 \eta_a}+\frac{1}{(\alpha t)^2}[ e^{\alpha \eta t i} \partial_\eta g(t,\eta)]_0^{\vep^2 \eta_a} -\frac{1}{(\alpha t)^2} \int_0^{\vep^2 \eta_a} e^{\alpha \eta t i}\partial_\eta^2 g(t,\eta) d\eta\notag \\
=&O(C(|\alpha|^{-1}+\alpha^{-2})t^{-1})\notag
\end{align}
for $t \geq 1$ and $\alpha \in \R \setminus\{0\}$.
Since 
\[
\frac{1}{\eta}e^{-\vep^{-1} c_\vep (t-s) \eta^2 \nu_{2,\vep}}\sin\left(\frac{\eta^3}{2\vep^3} \nu_{3,\vep}c_\vep (t-s)\right) \mbox{ and } \frac{1}{\eta} \left(e^{-\vep^{-1} c_\vep (t-s) \eta^2 \nu_{2,\vep}}\cos\left(\frac{\eta^3}{2\vep^3} \nu_{3,\vep}c_\vep (t-s)\right)- 1\right) 
\]
satisfy inequality \eqref{eq:tto-1},  by \eqref{eq:tto-3}, we obtain there exists $C_\vep'>0$ such that 
\begin{align}
&\left|\int_{-\vep^2 \eta_a}^{\vep^2 \eta_a}\left( e^{-\vep^{-1} c_\vep (t-s) \eta^2 \nu_{2,\vep}}\frac{1}{\eta}\sin\left(\left(\eta \vep \nu_{1,\vep}+\frac{\eta^3}{2\vep^3} \nu_{3,\vep}\right)c_\vep (t-s)\right)- \frac{1}{\eta}\sin\left(\eta \vep \nu_{1,\vep}c_\vep (t-s)\right)\right) d\eta \right| \label{eq:ttoinf-3}\\
\leq & \left|\int_{-\vep^2 \eta_a}^{\vep^2 \eta_a}\frac{1}{\eta}e^{-\vep^{-1} c_\vep (t-s) \eta^2 \nu_{2,\vep}}\sin\left(\frac{\eta^3}{2\vep^3} \nu_{3,\vep}c_\vep (t-s)\right) \cos (\eta \vep \nu_{1,\vep}c_\vep (t-s))  d\eta \right|  \notag \\
&+\left|\int_{-\vep^2 \eta_a}^{\vep^2 \eta_a}\frac{1}{\eta} \left(e^{-\vep^{-1} c_\vep (t-s) \eta^2 \nu_{2,\vep}}\cos\left(\frac{\eta^3}{2\vep^3} \nu_{3,\vep}c_\vep (t-s)\right)- 1\right) \sin (\eta \vep \nu_{1,\vep}c_\vep(t-s)) d\eta \right|  \notag \\
\leq & C_\vep' (1+t-s)^{-1}\notag
\end{align}
for $t>s$.
Combining  estimates 
\begin{align*}
\left| \int_{-\vep^2 \eta_a}^{\vep^2 \eta_a}\frac{1}{\eta}\sin\left(\eta \vep \nu_{1,\vep}c_\vep (t-s)\right) d\eta -\pi \right| \leq C\vep^{-3} (1+t-s)^{-1}
\end{align*}
and \eqref{eq:ttoinf-1}--\eqref{eq:ttoinf-3} for $t>s$ and small $\vep>0$,  we obtain the conclusion.
\end{proof}

\subsection{Proof of Theorem \ref{thm:main}}
By the definition, we have for $\vec{q} \in X_{\vep a}$, $\norm{\vec{q}  }_{X_{\vep a, \infty}} \leq \norm{\vec{q} }_{X_{\vep a}}$.
Therefore, combining Theorem \ref{thm:est:high} and Proposition \ref{prop:aroundzero}, we obtain estimates \eqref{eq:main-1} and \eqref{eq:main-2}.
The equation \eqref{eq:main-3} follows from Lemma \ref{lem:ttoinf}.

\appendix

\section{Proofs of Lemmas}
In this appendix, we prove Lemmas \ref{lem:Hn-cmp} and \ref{lem:sym:lem}.

\subsection{Proof of Lemma \ref{lem:Hn-cmp}}

\begin{proof}
The compactness of $1-(\mathcal{L}_{0,0})^{-1}\mathcal{L}_0$ on $H_a^n(\R)$ follows from the compact Sobolev embedding from $H^{n+2}([-R,R])$ to $H^n([-R,R])$ for any $R>0$, the invertibility of $1-\partial_x^2$ on $L_a^2(\R)$ and the decay of $n$th and $n+1$th derivative of $\phi_1$.
For $\lambda \in \C$ and $|b|<1$, $(1-(\mathcal{L}_{0,0})^{-1}\mathcal{L}_0)u=\lambda u$ for some $u \in L_b^2(\R) \setminus \{0\}$ if and only if 
\[
\lambda e^{bx}u=24(1-(\partial_x-b)^2)^{-1}(\phi_1 e^{bx}u)
\]
for some $e^{bx}u \in L^2(\R)\setminus \{0\}$. 
Therefore, for $\lambda \in \C \setminus \{0\}$ if $(1-(\mathcal{L}_{0,0})^{-1}\mathcal{L}_0)u=\lambda u$ for some $u \in L^2(\R)\setminus \{0\}$, then $e^{ax}u=\frac{24}{\lambda}(1-(\partial_x-a)^2)^{-1}(\phi_1 e^{ax}u) \in L^2(\R)\setminus \{0\}$ which follows from $\phi_1e^{ax}u \in L^2(\R)\setminus \{0\}$.
In a similar way, we obtain that for $\lambda \in \C \setminus \{0\}$ if $(1-(\mathcal{L}_{0,0})^{-1}\mathcal{L}_0)u=\lambda u$ for some $u \in L_a^2(\R)\setminus \{0\}$, then $u=\frac{24}{\lambda}(1-\partial_x^2)^{-1}(\phi_1e^{-ax}e^{ax}u) \in L^2(\R)\setminus \{0\}$.
On the other hand, by the bootstrap argument, we obtain that for any positive integer $n$, $b \in \R$ and $u \in L_b^2(\R)$ satisfying $(1-(\mathcal{L}_{0,0})^{-1}\mathcal{L}_0)u=\lambda u$, $u \in H_b^n(\R)$.
Moreover, the kernel of $1-(\mathcal{L}_{0,0})^{-1}\mathcal{L}_0$ on $L_b^2(\R)$ for $|b|<1$ is trivial.
Thus, eigenvalues and the simplicity of eigenvalues of $1-(\mathcal{L}_{0,0})^{-1}\mathcal{L}_0$ on $H_a^n(\R)$ corresponds to eigenvalues and the simplicity of eigenvalues of $1-(\mathcal{L}_{0,0})^{-1}\mathcal{L}_0$ on $H^1(\R)$.
Therefore, the conclusion follows from Proposition \ref{lem:FP99:lem4.2}.

\end{proof}

\subsection{Proof of Lemma \ref{lem:sym:lem}}

\begin{proof}
We define $\delta_1$ satisfying $0<\delta_1<\frac{1}{24}$ and 
\[
\sqrt{1+x}\geq 1+\frac{x}{4}
\]
for $0\leq x \leq 24\delta_1$.

{\bf Case 1.} If $x=0$ and $z \leq y$, then $G(x,y,z)=2y-2z$.

{\bf Case 2.} If $x=0$ and $z \geq y$, then $G(x,y,z)=0$.

{\bf Case 3.} We consider the case $z\leq y$, $x+y-z \neq 0$ and $6\delta_1(x+y-z)^2 \leq xz$.
We obtain
\begin{align*}
G(x,y,z)=& \frac{xy(2-x)(2+y)}{((x+y-z)^2+4xz+2xyz )^\frac{1}{2}+x-y+xy+z}\\
\leq &  \frac{xy(2-x)(2+y)}{(1+24\delta_1)^\frac{1}{2}(x+y-z)+x-y+xy+z}\\
=& \frac{xy(2-x)(2+y)}{((1+24\delta_1)^\frac{1}{2}-1)(x+y-z)+(2+y)x}\\
\leq & \frac{2y}{1+\delta_1}
\end{align*}

{\bf Case 4.} We consider the case $z\leq y$, $x \neq 0$ and $6\delta_1(x+y-z)^2 \geq xz$.
Then, we have $6\delta_1(x+y-z) \geq z$. Therefore, 
\begin{align*}
G(x,y,z)\leq & \frac{xy(2-x)(2+y)}{(x+y-z)(1+\frac{xz}{(x+y-z)^2})+x-y+xy+z}\\
\leq &  \frac{y(2-x)(2+y)}{\frac{z}{x+y-z}+2+y}\\
\leq &  \frac{2y}{1+\frac{z}{3(x+y-z)}}\\
\leq & 2y-\frac{yz}{3(x+y-z)}.
\end{align*}

{\bf Case 5.} We consider the case $z\geq y$, $x \neq 0$ and $6\delta_1(x+z-y)^2 \leq xy$.
We obtain
\begin{align*}
G(x,y,z)=& \frac{xy(2-x)(2+y)}{((x+z-y)^2+4xy+2xyz )^\frac{1}{2}+x-y+xy+z}\\
\leq &  \frac{xy(2-x)(2+y)}{(1+24\delta_1)^\frac{1}{2}(x+z-y)+x-y+xy+z}\\
=& \frac{xy(2-x)(2+y)}{((1+24\delta_1)^\frac{1}{2}-1)(x+z-y)+(2+y)x}\\
\leq & \frac{2y}{1+\delta_1}.
\end{align*}

{\bf Case 6.} We consider the case $z\geq y$, $x \neq 0$,  $6\delta_1(x+z-y)^2 \geq xy$ and $z\geq6 \delta_1  (x+z-y)$. We have
\begin{align*}
G(x,y,z)\leq & \frac{xy(2-x)(2+y)}{(x+z-y)(1+\frac{xy}{(x+z-y)^2})+x-y+xy+z}\\
\leq &  \frac{y(2-x)(2+y)}{\frac{y}{x+z-y}+2+y+\frac{2(z-y)}{x}}\\
\leq &  \frac{2y}{1+\frac{z}{3(x+z-y)}}\\
\leq & \frac{2y}{1+\delta_1}.
\end{align*}

{\bf Case 7.} We consider the case $z\geq y$, $x \neq 0$,  $6\delta_1(x+z-y)^2 \geq xy$ and $z\leq6 \delta_1  (x+z-y)$. We have
\begin{align*}
G(x,y,z)\leq  \frac{2y}{1+\frac{z}{3(x+z-y)}}
\leq  2y-\frac{yz}{3(x+z-y)}.
\end{align*}
\end{proof}

\section*{acknowledgements}
The author would like to express his great appreciation to Professor Dmity E.Pelinovsky for helpful comments.
The author would like to express his great appreciation to Professor Tetsu Mizumachi for a lot to helpful advices and encouragements.
This work was supported by JSPS KAKENHI Grant Number JP21K03328 and JP24K00529.

\end{document}